\documentclass[11pt,a4paper,fleqn,reqno]{amsart}            
\usepackage[T1]{fontenc}                   
\usepackage[utf8]{inputenc}                 
\usepackage[english]{babel}       
\usepackage{graphicx}                    
\usepackage[font=small]{quoting}           
\usepackage{caption}  
\usepackage{float}
\usepackage{mathrsfs}

\usepackage[top=1.0in,bottom=1.5in,left=1.in,right=1.in]{geometry}  
\usepackage{csquotes}
\usepackage[url=false,doi=false,isbn=false, giveninits=true,
style=numeric,
maxbibnames=99]{biblatex}
\usepackage{mathtools}
\usepackage{verbatim}
\usepackage{color} 
\usepackage{graphicx}
 \usepackage{microtype}
 
\usepackage{amsmath,amsthm,amsfonts,amssymb}
\usepackage{comment}

\usepackage{enumitem}

\usepackage{xurl}
\usepackage{hyperref}
\hypersetup{colorlinks,linkcolor={black},citecolor={black},urlcolor={black},draft}  

\newtheorem{thm}{Theorem}[section] 
\newtheorem{lem}[thm]{Lemma}
\newtheorem{cor}[thm]{Corollary} 
\newtheorem{prop}[thm]{Proposition}

\newtheorem{defn}{Definition} 
\theoremstyle{definition} 
\newtheorem{rem}[thm]{Remark} 
\theoremstyle{remark}

\theoremstyle{definition}

\def\S{\Sigma} 
\def\n{\nabla}

\def\p{\partial}

\def\a{\alpha}

\def\p{\partial}

\def\a{\alpha}

\def\g{\gamma}

\def\k{\kappa}

\def\s{\sigma}
\def\t{\theta}

\def\ov{\overline}

\def\<{\langle}
\def\>{\rangle}
\def\div{{\rm div}}

\def\RR{\mathbb{R}}

\def\ff{\mathcal{F}}

 \def\cK{\mathcal{K}}
 \def\cI{\mathcal{I}}
  \def\cV{\mathcal{V}}
\def\C{\mathcal{C}}
\def\SS{\mathbb{S}}
\def\Sph{\mathbb{S}}

\def\O{\Omega}
\def\p{\partial}

\def\a{\alpha}

\def\ve{\varepsilon}

\def\ov{\overline}

\def\wh{\widehat}

\def\W{\mathcal W}

\def\wt{\widetilde}

\def\R{\mathbb{R}}

\def\I{\mathcal{I}}
 \def\T{\mathcal{T}}
  \def\L{\mathcal{L}}

\def\K{\mathcal{K}}
\def\V{\mathcal{V}}
\def\ol{\overline}

\def\bt{\mathbf{b}_\t}

\newcommand{\btheta}{\mathbf b_\t}

{\left\{\begin{array}{@{}l@{}}}{\end{array}\right.}
\patchcmd{\abstract}{\scshape\abstractname}{\textbf{\abstractname}}{}{}
\makeatletter 
\def\@makefnmark{} 
\makeatother

\numberwithin{equation}{section}
\numberwithin{defn}{section}
  
\begin{document}
\title[quermassintegral preserving nonlocal flow]{Curvature measure rigidity and quermassintegral preserving nonlocal capillary flows}

\author[C. Sinestrari]{Carlo Sinestrari}
\address[C. Sinestrari]{Dipartimento di Matematica, Universit\`a degli Studi di Roma "Tor Vergata", Via della Ricerca Scientifica, 00133,  Roma, Italy}
\email{\href{mailto:sinestra@mat.uniroma2.it}{sinestra@mat.uniroma2.it}}

\author[L. Weng]{Liangjun Weng}
\address[L. Weng]{Centro di Ricerca Matematica Ennio De Giorgi, Scuola Normale Superiore, Pisa, 56126, Italy}
\email{\href{mailto:liangjun.weng@sns.it}  {liangjun.weng@sns.it}}

  

\begin{abstract}
We study nonlocal curvature flows of capillary hypersurfaces in the Euclidean half space. For any integer \(1\leq k\leq n\), the flow is driven by a power of the normalized \(k\)-th mean curvature \(H_k\), plus a global term chosen to preserve the capillary $k$-th quermassintegral. We prove that, for any smooth strictly convex initial hypersurface with contact angle \(\theta \in(0,\pi/2)\), the solution remains strictly convex, exists for all time, and converges smoothly to a spherical cap.

To identify possibly nonsmooth limits arising in our study, we extend to the capillary setting some tools and results from convex analysis. In particular, we define capillary curvature measures on the class of nondegenerate Hausdorff limits of smooth capillary hypersurfaces. These measures are weakly continuous and account for possible curvature concentration at the contact edge due to a loss of contact angle. For every $\theta \in(0,\pi)$, we establish a nonsmooth capillary Heintze--Karcher inequality and a Schneider-type rigidity theorem: proportionality of a lower order capillary curvature measure to the capillary area measure forces the body to be a spherical cap with the prescribed contact angle. This result allows us to prove Hausdorff convergence of our flow to a spherical cap, before obtaining the uniform curvature estimates needed for smooth convergence.
\end{abstract}

\maketitle

\section{Introduction}
Let $\S$ be a compact, embedded, smooth hypersurface in the Euclidean closed half space $ \ol{\RR^{n+1}_+}\coloneqq  \left\{x\in \RR^{n+1}   |  \<x, E_{n+1}\>\ge 0 \right\}$, ($n\geq 1$), where $E_{n+1}=(0,\ldots, 0,1)$, 
with boundary $\p\S\neq \varnothing$ lying in $\p \RR^{n+1}_+$.
Then $\S$ is called a
\textit{capillary hypersurface} if it meets $\p {{\R}}_+^{n+1}$ at a constant contact angle $\t\in (0,\pi)$ along $\p\S$, namely, 
\begin{eqnarray}\label{eq-defn-contact angle}
\<\nu,E_{n+1}\>=\cos\t  ~\qquad~ \text{ on } \p \S,
\end{eqnarray}where $\nu$ is the unit outward normal of $\S$ in $\ol{\RR^{n+1}_+}$. In the case $\t= \pi/ 2$, i.e. if $\S$ intersects the boundary orthogonally, it is called a hypersurface with \textit{free boundary}. A simple example of a capillary hypersurface is the spherical cap
\begin{eqnarray}\label{spher cap}
\C_{r,\t}(x_0)\coloneqq  \left\{x\in \ol{ \RR^{n+1}_+}~\mid~|x-(x_0-\cos\t r E_{n+1})|=r \right\},\end{eqnarray}
for given $x_0 \in \p \RR^{n+1}_+$ and $r>0$.
 
In this paper we study the evolution of a capillary hypersurface driven by curvature. More precisely, let $M$  be a $n$-dimensional smooth compact reference manifold with boundary $\p M$ and let $\S_0\coloneqq  X_0(M) \subset \ol{\RR^{n+1}_+}$ be a capillary hypersurface with contact angle $\t\in(0,\pi)$. We consider a family of smooth  capillary hypersurfaces $\S_t$ in $\ol{\RR^{n+1}_+}$ starting from $\S_0$, given by the embeddings $X:M\times [0, T)\to \ol{\RR^{n+1}_+}$, and satisfying an equation of the form
\begin{eqnarray}\label{flow-H_k}
\left\{
\begin{array}{llll}
\p_t X&=& \left(\phi(t)-F(\W) \right)  \wt\nu, \quad &
\hbox{ in } M\times [0,T),\\
\< \nu ,E_{n+1} \> &=& \cos\t 
\quad  & \hbox{ on }\partial M\times [0,T),\\
X(\cdot,0)&=& X_0(\cdot) & \hbox{ on } M.
\end{array} \right.
\end{eqnarray}
Here,  $F(\W)$ is a given function of $\W$,  the matrix of the Weingarten map of $\S_t$ at the point $X$, while $\phi(t)$ is a non-local term depending on $\S_t$, chosen in order to satisfy some geometric constraint. In addition  
$$\wt \nu\coloneqq  \nu-\cos\t E_{n+1}$$ is the \textit{capillary outward normal} of $\S_t\subset \ol{\RR^{n+1}_+}$, see, e.g., \cite[Section 1]{SW24} and \cite[Eq. (2.2)]{MWWX}. The choice of $\wt \nu$ ensures that, along the flow \eqref{flow-H_k}, the boundary $\partial \S_t$ evolves within $\partial {\mathbb{R}^{n+1}_+}$.

In this paper, we assume that $\Sigma_0$ is convex and we consider the speed given by 
\begin{eqnarray}\label{eq-speed F=H-k}
    F(\W)=H_k^{\frac \a k}, ~~~1\leq k\leq n,
\end{eqnarray} where $\a>0$ and $H_k$ is the $k$-th mean curvature of $\S_t$, i.e. the $k$-th elementary symmetric polynomial of the principal curvatures of $\Sigma_t$ up to a normalization, see Section \ref{subsect-elementary}.
The non-local term $\phi$ in \eqref{flow-H_k} is chosen as  
\begin{eqnarray}\label{phi-area pres}
    \phi(t)\coloneqq  \frac{  \int_{\S_t} \g_\t(\nu)   H_{k}^{1+\frac \a k} dA_t}{\int_{\S_t} \g_\t(\nu)  H_{k} dA_t } ,
\end{eqnarray} where $dA_t$ is the area element of $\S_t$ and the anisotropic weight is 
\begin{eqnarray}\label{def-gammatheta}
     \g_\t(\nu)\coloneqq \<\wt \nu, \nu\>=1-\cos\t\langle\nu,E_{n+1}\rangle.
\end{eqnarray}
For $k=1$, our flow coincides with the capillary area preserving power mean curvature flow studied in \cite{SW24}. 
For a general $k \geq 1$, the choice of $\phi$ in \eqref{phi-area pres} ensures the constancy along the flow
of the $k$-th quermassintegral associated to $\S_t$, whose definition we now recall.

In classical convex analysis, the quermassintegrals, or intrinsic volumes, are quantities associated to a convex body in $\RR^{n+1}$, which can be regarded as a higher order counterpart of the volume and the surface area; see, e.g., \cite[Chapter 4]{Sch} or \cite[Chapter 5]{BRF}. More precisely, up to a normalization, quermassintegrals can be defined as the coefficients of the Steiner formula for the outer parallel bodies, or equivalently, in the smooth case, as the surface integrals of the higher order mean curvatures. Quermassintegrals satisfy various remarkable inequalities, which can be regarded as higher order counterparts of the classical isoperimetric one between volume and surface area, and have been further generalized by the Alexandrov-Fenchel inequalities for mixed volumes.

Very recently, natural analogues of these quantities have been introduced in the capillary setting. Let us first introduce some notation. Given a capillary hypersurface $\S$, we indicate by $\widehat \S$  the bounded region in $\ol{\RR^{n+1}_+}$ enclosed between $\S\subset \ol{\RR^{n+1}_+}$ and $\p \RR^{n+1}_+$. 
The boundary of $\widehat{\S}$  consists of two parts: one is $\S$ and the other, which will be denoted by $\widehat{\p \S}$, is the planar region which lies on  $\p \RR^{n+1}_+$. We call $\S$ and $\wh{\p\S}$ respectively the {\em free} and the {\em wetting} part of the boundary of the capillary body $\widehat \S$. Then $\S$ and $\wh{\p\S}$ have a common boundary, contained in $\p\RR^{n+1}_+$, which we denote by $\p\S$. In the following, we consider geometric quantities associated with the enclosed region $\widehat{\S}$; clearly, they can be equivalently considered as functions of the hypersurface $\S$.

For $k=0,1,\dots,n+1$, we define the $k$-th capillary quermassintegral $\V_{k,\t}(\wh\S)$ as follows. For $k=0$, we simply take the (Euclidean) volume
\begin{eqnarray*}
    \V_{0,\t}(\wh\S)\coloneqq  |\wh\S|.
\end{eqnarray*}
For $k=1$ we take the well-known \textit{capillary area} functional for $\S$, see, e.g., Finn \cite[Section 1.4]{Finn},  defined as  \begin{eqnarray}\label{wetting}
\V_{1,\t}(\widehat{\S})\coloneqq \frac 1 {n+1} \left( |\S|-\cos\t |\widehat{\p\S}|\right).\end{eqnarray} 
For $k \geq 2$, following the definition in \cite[Section 2.2]{WWX22} from a variational viewpoint, we set 
\begin{eqnarray}\label{quermassintegrals}
	\V_{k+1,\t}(\widehat{\S}) \coloneqq  
	\frac{1}{n+1}\left(\int_\S H_kdA - \frac{\cos\t \sin^k\t  }{n}\int_{\p\S} H_{k-1}^{\p\S}ds \right)
	, ~\qquad~1\leq k\leq n, 
\end{eqnarray}
where $H_{k-1}^{\p\S}$ denotes the $(k-1)$-th mean curvature on $\p\S$. 
This definition agrees with the one based on the Steiner formula from the convex analysis viewpoint, see \cite[Proposition 2.16]{MWWX}. Besides, it was shown that (cf. \cite[Lemma 2.14]{MWWX})
\begin{eqnarray}\label{second}
    \V_{k+1,\t}(\wh\S)=\frac 1 {n+1} \int_\S (1-\cos\t \<\nu,E_{n+1}\> )H_kdA,~\qquad~0\leq k\leq n.
\end{eqnarray}

As mentioned above, our choice of $\phi$ in \eqref{phi-area pres} is such that $ \V_{k,\t}(\wh\S_t)$ is constant along the flow \eqref{flow-H_k}. On the other hand, we can prove that the enclosed volume $ \V_{0,\t}(\wh\S_t)$ is nondecreasing, with strict monotonicity unless $\S_t$ is a spherical cap. It follows in particular the monotonicity of the $k$-th order capillary isoperimetric ratio \eqref{cap iso ratio} between the appropriate powers of $ \V_{k,\t}(\wh\S_t)$ and $ \V_{0,\t}(\wh\S_t)$. 
This is in accordance with the variational formula for the quermassintegrals derived in \cite{WWX22}, which shows that the local component of our speed \eqref{eq-speed F=H-k} acts as a gradient flow for $ \V_{k,\t}(\wh\S_t)$. This monotonicity property is well known for the corresponding flow of closed hypersurfaces \cite{AW21,BS2018} and in the capillary case for $k=1$ \cite{SW24}, and provides the main motivation for our choice of speed.

The monotonicity property also gives a powerful tool to control the geometry of the evolving hypersurface and suggests that the flow should converge to a spherical cap, since the round profile minimizes the $k$-th isoperimetric ratio and is the unique stationary solution of the flow. On the other hand, the nonlinear character of the speed and the presence of the boundary capillary condition create various significant challenges in estimating the curvatures and controlling the regularity for large times, as we explain in the following.

\subsection{Main results}\

Our first main result in this paper is the long time existence and convergence of the solution of the flow \eqref{flow-H_k}.
 \begin{thm}\label{thm1} 
 Let $\S_0$ be a smooth strictly convex capillary hypersurface in $\ol{\R^{n+1}_+}$ with contact angle $\t\in(0, \pi/ 2)$. Then the flow \eqref{flow-H_k},  with \eqref{eq-speed F=H-k} and \eqref{phi-area pres}, has a unique, smooth solution $\S_t$, which is a strictly convex capillary hypersurface for all $t\in(0,+\infty)$. Moreover, the hypersurfaces $\S_t$  converge smoothly as $t\to +\infty$ to a spherical cap $\C_{R,\t}(p)$, for some $p\in \p \RR^{n+1}_+$, and for the radius $R$ determined by the quermassintegral constraint.
\end{thm}

Observe that in our theorem we require $\t\in(0,  \pi /2)$. For $\t=\pi/2$, the reflection across the supporting hyperplane allows us to transform \eqref{flow-H_k} into a closed hypersurface flow belonging to the class studied in \cite{AW21}; therefore, the case $\t=\pi/2$ of Theorem \ref{thm1} follows from the convergence result of that paper. For $\t \in (\pi/2,\pi)$, we conjecture that the theorem is no longer valid. In fact, in that case one expects intuitively that for certain initial data the wetting part of the boundary may disappear in finite time, so that the solution does not exist globally as a capillary hypersurface. 

The case $k =1$ of our theorem was obtained in our previous paper \cite{SW24}. When considering a general $k>1$, a major new difficulty arises. The techniques from \cite{SW24} allow us to obtain the long time existence of the flow and a uniform upper bound on the speed $H_k^\alpha$. If $k=1$, this gives a bound on the mean curvature, which in turn controls the second fundamental form thanks to convexity. This is no longer true for the higher order curvatures $H_k$ when $k>1$, and in this case we cannot obtain directly the curvature bounds required for the smooth convergence. To overcome this difficulty, we follow an approach developed in the closed hypersurface case by Andrews--Wei \cite{AW21}, see also \cite{ALWX,BS2018}
and we divide the convergence proof into the following steps
\begin{itemize}
    \item we prove global existence of the flow and weak Hausdorff convergence of $\Sigma_{t_j}$ along a sequence of times $t_j \to \infty$ to some limit $\Sigma_\infty$;
    \item we show that $\Sigma_\infty$ is a spherical cap;
    \item we obtain curvature estimates and prove smooth convergence to $\Sigma_\infty$ of the whole flow.
\end{itemize}

In the closed case considered in \cite{ALWX,AW21}, the identification of the weak limit as a sphere follows from a rigidity result for the curvature measures associated with a convex body. Such a result is a weak form of the classical Alexandrov soap bubble theorem, stating that an embedded hypersurface with constant $H_k$ must be round. Since $H_k$ is not well defined on a nonsmooth convex body, the hypothesis is rephrased in terms of the corresponding curvature measure.

The corresponding step presents substantial additional difficulties in our case. While the capillary setting presents some analogies with the anisotropic geometry, the definitions and results cannot be directly recovered from the corresponding ones for full convex bodies, since we need to restate them in a way that only takes into account the free boundary and not the wetting facet of the capillary body. One further difficulty comes from the fact that the contact angle, in general, is not preserved under Hausdorff convergence and may decrease in the limit. Intuitively speaking, under weak convergence there can be concentration of curvature which creates corners in the limiting profile: if this occurs along a part of the boundary, it induces a change of the contact angle in the limit. We give an explicit example of this behaviour in Remark \ref{rem-naive-curvature-counterexample}.
We therefore need a rigidity result for a relaxed class of capillary bodies, which we denote by $\mathcal H_\t$, and which includes the possible Hausdorff limit of smooth capillary convex bodies with contact angle $\t$, see Definition \ref{def-relaxed-capillary}. In addition to being nonsmooth, sets in this class may meet the horizontal hyperplane at an angle smaller than $\t$. For a set $K\in\mathcal{H}_\t$, we define the support curvature measures $C_{k,\t}(K,\cdot)$, which generalize to the capillary setting the analogous notion from convex analysis; see Definition \ref{def-capillary-support-measures}. After a detailed study of the support measures, including a Steiner formula and a Heintze--Karcher inequality in our weak capillary setting, we are able to prove the following rigidity statement, which holds for all $\t \in (0,\pi)$. This result is motivated by the analysis of the flow, but it is of independent interest and is the second main contribution of our paper.

\begin{thm}\label{thm2}
Let $K\in\mathcal H_\t$, $\t\in(0,\pi)$,  $1\leq k\leq n$. Suppose that, for some $\lambda>0$, we have
\begin{eqnarray}\label{curv-measure-const}
 C_{n-k,\t}(K,\cdot)=\lambda C_{n,\t}(K,\cdot),  \qquad \text{ as measures on } \ol{\RR^{n+1}_+}.
\end{eqnarray}
Then $K$ is a (full) spherical cap with radius $R=\lambda^{-1/k}$, that is,
\begin{equation}\label{eq-rigidity-cap-conclusion}
K=\widehat{\C_{R,\t}(p)} \coloneqq  \left\{x\in \ol{ \RR^{n+1}_+}~\mid~|x-(p-\cos\t R E_{n+1})| \leq R \right\},
\end{equation}
for some point $p\in\partial\RR^{n+1}_+$.   
\end{thm}

We remark that, for a smooth capillary hypersurface, the curvature measures are absolutely continuous with respect to the standard area measure $dA$ and satisfy  $dC_{n-k,\t}(\widehat{\S})=\g_\t H_k dA$. So, in this case, 
\eqref{curv-measure-const} reduces to $H_k\equiv \lambda$ and the statement becomes the standard Alexandrov soap bubble theorem for the $k$-th mean curvature in the capillary setting, see \cite{JWXZ, JWXZ-ARMA}. As explained above, the key point of Theorem \ref{thm2} is that the same conclusion remains true after nonsmooth Hausdorff convergence.

\subsection{Comparison with the previous literature}\

The convergence of convex hypersurfaces to a round profile has been widely investigated since the early studies on extrinsic curvature flows, and we only give a partial account of the results in the constrained case. The first studies are due to Gage \cite{Gage-1986}  for the area preserving curve shortening flow and to Huisken \cite{Huisken87} for the volume preserving mean curvature flow. A wider study of different constrained flows was later done by McCoy \cite{Mc2004, Mc2017}; in particular, the flow with speed $H_k^\alpha$ was first treated by McCoy \cite{Mc2005} in the $\alpha=1/k$ case and then by Cabezas Rivas--Sinestrari \cite{CS10} for a general $\alpha \geq 1/k$ and strongly pinched initial data. All these results used curvature pinching techniques inspired by the corresponding studies for the unconstrained flows. In other recent works, different techniques were developed, which exploit the monotonicity properties of the constrained case and allow for new convergence results, see Andrews \cite{A01} and Bertini--Sinestrari \cite{Sinestrari15,BertiniSinestrari18-AMPA,BS2018}. The most general results for constrained $H_k^\alpha$-flow of closed hypersurfaces are due to Andrews--Wei \cite{AW21}, who prove convergence to a sphere for any $\alpha>0$ and convex initial profile, while Andrews--Lei--Wei--Xiong \cite{ALWX} extend this analysis to the anisotropic setting. Let us also mention a different kind of flows, where the speed is of inverse-curvature type and the constraint is local, which were considered by Guan--Li \cite{GL2009, GL2015}; see also \cite{GL2021}. These flows also exhibit monotonicity of suitable isoperimetric ratios and were used to generalize Alexandrov-Fenchel type inequalities to certain classes of non-convex hypersurfaces.

In recent years, there has also been substantial progress on constrained hypersurface curvature flows for free boundary and general capillary hypersurfaces in the unit ball and Euclidean half space. In the unit ball, Scheuer--Wang--Xia introduced the notion of quermassintegrals for free boundary hypersurfaces in \cite{SWX} and constructed a locally constrained inverse harmonic mean curvature flow to derive the Alexandrov-Fenchel inequalities. Later, Weng--Xia \cite{WeX21} extended the analysis of \cite{SWX} to the capillary hypersurface setting for $\t\in(0,\pi/2)$. Very recently, Pan--Scheuer established convergence for a broad class of locally constrained flows under strict $\t$-horocap convexity in \cite{Pan-shujing-scheuer-2026}, and as a consequence, they derived a full family of quermassintegral inequalities in the $\t$-horocap convex class for $\t\in(0,\pi/2]$. Other related mean curvature type constrained flows and geometric application results have been investigated in \cite{WangXia2022, WangWeng2020, Hu-wei-yang-zhou-cvpde, Pan-shujing-Yang-bo2025inverseflow}, among others. In the half space, Wang--Weng--Xia \cite{WWX22} introduced the capillary quermassintegrals and studied a family of locally constrained inverse curvature flows similar to the ones in \cite{GL2009}. For strictly convex initial data and $\t\in(0,\pi/2)$, they proved long time existence and smooth
convergence for $k=n$, while Hu--Wei--Yang--Zhou \cite{HWYZ} extended these conclusions to every $1\leq k\leq n$,
thereby obtaining the full family of Alexandrov--Fenchel
inequalities for the contact angle  $\t\in(0,\pi/2)$. For $k=1$, the result was extended to
star-shaped, strictly mean-convex initial data and all
$\t\in(0,\pi)$ in \cite{WWXJFA}. Further mean curvature type, fully nonlinear, and anisotropic variants appear in \cite{MWW, MeiWeng2025, Ding-Gao-Li2026-jga, MWW-GCF} and the references therein.
In contrast to these locally constrained flows, \eqref{flow-H_k} contains the
spatially constant non-local term \eqref{phi-area pres}, allows for an arbitrary homogeneity degree of the speed and preserves the capillary quermassintegral $\mathcal V_{k,\t}$.

Our second main result, Theorem \ref{thm2}, is an extension to the capillary setting of the weak
curvature measure formulation of the soap-bubble theorem. The first result of this kind, in the Euclidean boundaryless setting, is due to Schneider \cite{Sch1979}, see also \cite[Theorem 8.5.7]{Sch}, who first proved that proportionality of one curvature measure to the boundary measure characterizes balls among arbitrary convex bodies. Kohlmann \cite{Koh98b} extended this result to nonnegative linear combinations of curvature measures, by using a simpler method of proof, based on the Heintze--Karcher inequality. Later, Hug established the corresponding anisotropic characterization for convex bodies, including nonnegative linear combinations of relative curvature measures \cite[Theorem 2.43]{Hug}. Hug--Santilli subsequently proved anisotropic proportional curvature measure rigidity for sets of positive reach under appropriate mean convexity hypotheses in \cite[Theorems 6.15 and 6.16]{HS2022}. 

In the smooth capillary setting, the classical Alexandrov theorem for constant mean curvature was proved by Wente \cite{Wente}. More recently, the corresponding statement for higher order curvatures $H_k$ was obtained by Jia--Wang--Xia--Zhang \cite{JWXZ, JWXZ-ARMA} both in the Euclidean case and in the general anisotropic setting. Our Theorem \ref{thm2} gives the first result of this kind for nonsmooth capillary surfaces in terms of curvature measures, and provides a natural capillary counterpart of Schneider's result. 

\subsection{Organization of the paper and sketch of the proof}\

\medskip

\noindent\emph{Preliminaries.} In Section \ref{sec2}, we collect the geometric conventions and the algebraic properties of the normalized $k$-th mean curvatures. We then introduce the smooth and relaxed classes of capillary convex bodies and recall the definitions of the support functions, inverse Gauss map parametrization, mixed volumes, and other geometric quantities used in the rest of the paper.

\medskip
\noindent\emph{Capillary curvature measures}
In Section \ref{sec3} we define the support measures and the curvature measures for the extended class of capillary convex bodies ${\mathcal H}_\t$. We follow the theory of support measures in Minkowski spaces, see \cite[Section 2.2]{Hug}, choosing the gauge given by the translated ball $W_\t=B_1(-\cos\t E_{n+1})$. The main difference in our capillary definition is that, in order to exclude the wetting facet, we restrict the contribution of the normal bundle to a tagged sector, which only takes into account the contributions of the free boundary and of the possible decrease of the contact angle at the edge. We then prove that the support measures satisfy a capillary Steiner type formula for sets in ${\mathcal H}_\t$, see Theorem \ref{thm-local-capillary-steiner}, and this shows that they keep track of the possible contact angle defect at the edge. Then we prove continuity of the curvature measures under Hausdorff convergence in Proposition \ref{prop-cap-curv-weak-continuity}, which is crucial for our application: it does not follow directly from the corresponding property in the standard full-space setting, and its proof requires again to analyze the possible singular behaviour on the contact edge.

\medskip
\noindent\emph{Weak capillary Alexandrov theorem and rigidity.} 
In subsection \ref{subsec3.3-mixed-volume} we use an approximation argument to obtain the weak capillary Minkowski formulas, while in \ref{sec3.4-Heintze--Karcher} a one sided inward covering by normal segments provides the weak capillary Heintze--Karcher inequality. In the latter construction, we extend the support inequalities below the supporting plane and localize the resulting convex set, reducing the inward reach calculation to a full space problem whose relevant first contacts lie on the free boundary. For the weak capillary Heintze--Karcher inequality, we show in particular that the equality case can only be attained when all principal curvatures coincide almost everywhere. By using the total mass of $C_{0,\t}$, we obtain the equality case in Minkowski's first inequality
\eqref{eq-capillary-Minkowski-first}. Hence, this allows us to reproduce the strategy of \cite{Koh98b} to prove the weak Alexandrov-type rigidity characterization in Theorem \ref{thm2}. We further provide an analogue of Kohlmann's rigidity statement in Theorem \ref{thm-capillary-linear-combination-rigidity}, where we consider linear combinations of capillary curvature measures.

\medskip
\noindent\emph{Geometric control for the flow and upper bound for the speed.} In Section \ref{sec4} we start the analysis of our flow \eqref{flow-H_k}. By a direct computation, we show that our choice of speed preserves $\mathcal V_{k,\t}$, while non-decreases the enclosed volume; see Proposition \ref{montonicity-prop}. Then the capillary Alexandrov--Fenchel inequalities \cite{HWYZ,MWWX}, together with the inner to outer radius estimate of \cite{SW24}, yield uniform bounds for the enclosed volume, capillary area, and capillary radii; see Proposition \ref{bound outer-inner radius}. This allows an adaptation of Tso's trick \cite{Tso}, which ensures a uniform upper bound for $H_k$ and two-sided bounds for $\phi(t)$, see Propositions \ref{H-k upper bdd prop} and \ref{phi bounds}.

\medskip
\noindent\emph{Principal curvature radii estimate and long time existence.}
To obtain curvature estimates, we reparameterize our hypersurfaces via the inverse Gauss map, with domain on the spherical cap corresponding to the angle condition. We then estimate the principal radii of curvature by a maximum principle argument, which requires a careful treatment of the boundary behaviour. This leads to a bound from above on the principal radii on any compact time interval; see Lemma \ref{principal-radius-estimate}. Together with the boundedness of $H_k$, this yields uniform convexity and bounded curvature of our solution on any finite time interval, which in turn implies existence for all times by standard regularity theory. Since the bounds possibly deteriorate as $t \to +\infty$, they are not enough at this stage to prove smooth convergence of the flow. This will be achieved in the following section thanks to the rigidity result for curvature measures proved previously.

\medskip
\noindent\emph{Hausdorff convergence to a spherical cap.}
In Section \ref{sec-convergence} we study the convergence of the flow. First we observe that the formula for the time derivative of the $k$-th order isoperimetric ratio gives a dissipation integral identity, which implies the existence of a sequence of times $t_j \to \infty$ such that $H_k$ tends to a constant in an integral sense on $\Sigma_{t_j}$. Furthermore, the bounds on the radius give Hausdorff compactness of our hypersurfaces up to translations. Then we can check that any subsequential limit of $\Sigma_{t_j}$ satisfies the hypothesis of weak constant $H_k$ curvature in Theorem \ref{thm2}, so that it has to be a spherical cap, with radius uniquely determined by the quermassintegral constraint. 
The volume monotonicity along the flow and the equality case of the capillary
Alexandrov--Fenchel inequality improve this subsequential result to
convergence of the whole family modulo horizontal translations.
Finally, an Alexandrov reflection argument across vertical hyperplanes as in  \cite[Section 3.2]{SW24} allows us to prove convergence of the centre, showing Hausdorff convergence to a given spherical cap with no need to include translations.

\medskip
\noindent\emph{Hausdorff convergence improves to smooth convergence.}
Once Hausdorff convergence to a given spherical cap is proved, a capillary adaptation of the argument by Smoczyk \cite{smoczyk1998} and Andrews-Wei \cite{AW21} provides a uniform positive lower bound for the speed $F$. Together with the previous estimates, this ensures uniform two-sided bounds for all the principal curvatures. Then, standard parabolic regularity theory allows us to show that the weak convergence to the spherical cap is in fact smooth, concluding the proof of Theorem \ref{thm1}.

\medskip
\noindent\textbf{Acknowledgments:} 
Part of this work was carried out while L. Weng was visiting the University of Rome Tor Vergata during January 2024 and November 2025. He wishes to thank the Department of Mathematics for its hospitality.

\medskip
\noindent\textbf{Funding:} C.S. was partially funded by MUR (Ministero dell'Universit\`a e della Ricerca) Excellence Department Project ``MatMod@TOV'',  CUP E83C23000330006 and by the MUR Prin 2022 Project  ``Contemporary perspectives on geometry and gravity'', CUP E53D23005750006. C.S. is a member of the group GNAMPA of INdAM (Istituto Nazionale di Alta Matematica).

\medskip
\noindent\textbf{AI declaration:}
By November 2025, the authors had established the results in Section \ref{sec4} and parts of Section \ref{sec-convergence} without using any AI tools. During the Summer of 2026, the authors used AI tools to assist with the formulation and organization of the arguments presented in Section \ref{sec3} and with Lemma \ref*{lem-capillary-reflection-comparison}. The authors independently verified all mathematical arguments, proofs, and references, and revised and finalized the manuscript. The authors take full responsibility for the content of the final manuscript. 

\section{Preliminaries}\label{sec2}
\subsection{Notation and conventions}\ 

Let $P\coloneqq \partial\RR^{n+1}_+$ and  $E_{n+1}$ be the $(n+1)$-th unit coordinate vector. Let $B_r(a)$ and $\overline B_r(a)$ denote the open and closed Euclidean balls, respectively, and $\mathcal H^m$ and $\mathcal L^m$ the Hausdorff and Lebesgue measures, respectively. We use the symbols $\partial_P$ and $\text{int}_P$ for the boundary and the interior of a set in the relative topology of $P$.

A \textit{capillary hypersurface} with contact angle $\t\in(0,\pi)$ is a smooth, compact, properly embedded hypersurface $\S\subset\ov{\RR^{n+1}_+}$ satisfying $\mathrm{int}(\S)\subset\RR^{n+1}_+$, $\p\S\subset P$, and
\begin{eqnarray}\label{eqn:capillary-bdry-defn} \<\nu, E_{n+1}\>=\cos\t
 \qquad\text{ on }\p\S \subset P.
\end{eqnarray}
Here $ \nu$ is the unit outward normal of $\Sigma$. Unless otherwise stated, we assume that $0<\t<\pi$. Let $\mu$ be the unit outward conormal to $\partial\S\subset \S$. Then \eqref{eqn:capillary-bdry-defn} implies 
\begin{eqnarray}\label{co-normal}
 E_{n+1}=\cos\t \nu-\sin\t \mu
 \qquad\text{on }\partial\S.
\end{eqnarray}

Let $g$ be the induced metric on $\S$.
We denote by $D$ and $\n $ the Euclidean and induced Levi-Civita
connections, and by $\div$, $\Delta$ and $\n ^2$ the divergence,
Laplacian and Hessian on $\S$, respectively. Our convention for the second
fundamental form $h$ and the Weingarten map $\mathcal W$ is  
$$D_X Y=\n_X Y- h(X,Y)\nu,\qquad
g(\mathcal W(X),Y)=h(X,Y).$$
We use Einstein summation and raise and lower hypersurface indices with $g$. In a local frame $\{e_i\}_{i=1}^n$ with dual co-frame $\{\epsilon^i\}_{i=1}^n$,
\begin{eqnarray*}
 T^{i_1\dots i_k}_{j_1\dots j_l} =T(e_{j_1},\dots,e_{j_l},\epsilon^{i_1},\dots,\epsilon^{i_k}),
 \qquad
 \n ^mT=\left(T^{i_1\dots i_k}_{j_1\dots j_l; j_{l+1}\dots j_{l+m}}\right).
\end{eqnarray*}
Indices after a semicolon denote covariant derivatives. We write
$h^i_j=g^{i\ell}h_{\ell j}$,
$(h^2)_{ij}=h_{i\ell}h^\ell_j$ and
$|\mathcal W|^2=h^i_jh^j_i$.
Indices $i,j,p,q$ range from $1$ to $n$, while $a,b$ range from $1$ to
$n-1$ in boundary-adapted frames with $e_n=\mu$.
We do not distinguish upper and lower indices in an orthonormal frame.

Finally, for a function $f:(t_0,t_1) \to \R$, we denote its upper right Dini derivative by
\begin{eqnarray*}
 D^+f(t)\coloneqq  \limsup_{h\downarrow0}\frac{f(t+h)-f(t)}h.
\end{eqnarray*}

\subsection{Elementary symmetric polynomial functions}
\label{subsect-elementary}\ 

Let $\k =(\k _1,\dots,\k _n)$ be the principal curvatures of
$\S$, namely the eigenvalues of $\mathcal W$. The elementary
symmetric polynomials of $\k$ are
\begin{eqnarray*}
 \s_k(\k )\coloneqq
 \sum_{1\le i_1<\cdots<i_k\le n}
 \k _{i_1}\cdots\k _{i_k},\qquad 1\le k\le n,
\end{eqnarray*}
and the normalized $k$-th mean curvature is
$$H_k\coloneqq\binom nk^{-1}\s_k(\k ),\qquad 1\le k\le n.$$
We use the conventions $H_0=\s _0=1$ and
$H_{n+1}=\s _{n+1}=0$. The notation $\s_k(\k |i)$ means that
$\k _i$ is replaced by zero.

For the speed in \eqref{flow-H_k} and \eqref{eq-speed F=H-k}, we write
\begin{eqnarray*}
 \Psi\coloneqq H_k^{1/k},\qquad F=\Psi^\alpha=H_k^{\alpha/k},
 \qquad\alpha>0,
\end{eqnarray*} 
and 
\begin{eqnarray*}
 H_k^{ij}\coloneqq \frac{\partial H_k}{\partial h_{ij}},\qquad
 \Psi^{ij}\coloneqq \frac{\partial\Psi}{\partial h_{ij}},\qquad
 F^{ij}\coloneqq \alpha\Psi^{\alpha-1}\Psi^{ij}
       =\frac{\alpha}{k}H_k^{\alpha/k-1}H_k^{ij}.
\end{eqnarray*}

\begin{prop}\label{prop-elementary property}
For $1\le k\le n$, there hold:
\begin{enumerate}[label=(\arabic*), leftmargin=*, labelindent=0pt]
\item $\s_k(\k )=\s_k(\k |i)
       +\k _i\s _{k-1}(\k |i)$ for $1\le i\le n$.
\item $ \sum_{i=1}^n\s_k(\k |i)
       =(n-k)\s_k(\k )$.
\item $ \sum_{i=1}^n\k _i\s _{k-1}(\k |i)
       =k\s_k(\k )$.
\item $ \sum_{i=1}^n\k _i^2\s _{k-1}(\k |i)
       =\s _1(\k )\s_k(\k )
        -(k+1)\s _{k+1}(\k )$.
\end{enumerate}
\end{prop}

\begin{prop}\label{prop-newton-macl}
Let
\begin{eqnarray*}
    \k \in\Gamma_+\coloneqq
 \big\{\k \in\RR^n:\k _i>0,\ 1\le i\le n \big\}.
\end{eqnarray*}
Then
\begin{eqnarray*}
 H_kH_l\ge H_{k-1}H_{l+1},\qquad 1\le k \leq l\le n-1,
 \end{eqnarray*}
 and 
 \begin{eqnarray*}
 H_k^{1/k} \ge H_l^{1/l},\qquad 1\le k<l\le n.
\end{eqnarray*}
Moreover, equality holds in one of the inequalities if and only if
$\k_1=\cdots=\k _n$. 
\end{prop}

\begin{prop} \label{prop:concave-quotient}
For $1\le k\le n$, the function $\Psi=H_k^{1/k}$ is concave on $\Gamma_+$.
\end{prop}

For the proofs of Propositions \ref{prop-elementary property} to \ref{prop:concave-quotient}, one can refer, for instance, to \cite[Chapter XV, Section 4]{Lie} or \cite[Lemma 2.14, Lemma 2.10, Theorem 2.11]{Spruck}.

\subsection{Capillary convex bodies and  Hausdorff closure}
\ 

We collect here some notation and properties of the capillary convex bodies. In the smooth case, these are the regions $\widehat \S \subset \RR^{n+1}_+$ enclosed by smooth capillary hypersurfaces $\S$ with a given contact angle. Since the Hausdorff limit of these bodies may not retain smoothness or the prescribed contact angle, we will introduce a larger class, consisting of the nondegenerate Hausdorff closure of the smooth bodies.

We recall the notation for the spherical cap $\C_{r,\t}(x_0)$ from \eqref{spher cap}. For simplicity, when $x_0$ is the origin, we just write $\C_{r,\t}$ instead of $\C_{r,\t}(0)$ and $\C_\t$ to represent $\C_{1,\t}(0)$. Then
$\C_\t$ and the enclosed region $\widehat{\mathcal C_\t}$ can be written as
\begin{eqnarray*}
 \mathcal C_\t=
 \partial B_1(-\cos\t E_{n+1})\cap\ol{\RR^{n+1}_+},\qquad
 \widehat{\mathcal C_\t}\coloneqq
 \overline B_1(-\cos\t E_{n+1})\cap\ol{\RR^{n+1}_+}.
\end{eqnarray*}
Let us set $\btheta\coloneqq \mathcal L^{n+1}(\widehat{\mathcal C_\t}).$   
For compact convex bodies $K,L \subset \RR^{n+1}$, we denote the support function and the Hausdorff distance by
\begin{eqnarray}\label{eqn:defn-support function-haudorff-distance}
 h_K(u)\coloneqq \max_{x\in K}\langle x,u\rangle,\qquad
 d_{\mathrm H}(K,L)\coloneqq \|h_K-h_L\|_{C^0(\SS^n)}.
\end{eqnarray} 
We consider the full translated unit ball
\begin{eqnarray*}  
 W_\t\coloneqq \ov B_1(-\cos\t E_{n+1}) ,  
\end{eqnarray*}
which has the support function
\begin{eqnarray*}
 \g_\t(u)\coloneqq h_{W_\t}(u)
 =1-\cos\t\langle u,E_{n+1}\rangle,
 \qquad u\in\SS^n,
\end{eqnarray*}
Such a function, already introduced in \eqref{def-gammatheta}, appears naturally in many geometric quantities associated with the capillary convex bodies. We observe that $\g_\t\ge1-|\cos\t|>0$, and
\begin{eqnarray*}
 D\g_\t(u)=u-\cos\t E_{n+1},
\end{eqnarray*}
where $D\g_\t$ denotes the gradient of the positively
one-homogeneous extension. The origin lies in the interior of
$W_\t$, which defines the gauge used below; by contrast,
$\widehat{\mathcal C_\t}$ has the origin on its boundary and is
the reference body for Minkowski addition in the half space.

For a convex body $K\subset\ol{\RR^{n+1}_+}$ with $P\coloneqq\p \RR^{n+1}_+$,  we denote 
\begin{eqnarray}\label{eqn:defn-free-wetting-part-K}
 \partial_fK=\partial K\cap\RR^{n+1}_+,
 \qquad D_K=K\cap P,\qquad
 \S_K=\overline{\partial_fK}.
\end{eqnarray}
Here $\partial_fK$ and $D_K$ are the free and wetting parts of the boundary. 

The standard spherical normal cone and unit normal bundle are defined by 
\begin{eqnarray*}
 && N_K(x)\coloneqq
 \{u\in\SS^n:\langle u,y-x\rangle\le0\text{ for all }y\in K\},\\&&
 \operatorname{Nor}(K)\coloneqq
 \{(x,u):x\in\partial K,\ u\in N_K(x)\}.
\end{eqnarray*}
We define \begin{eqnarray}\label{eqn:defn-projection-pi}
    \pi_x(x,u)=x,
\end{eqnarray} and the capillary support function by
\begin{eqnarray}\label{eq:defn-general-support function}
 s_K(x,u)\coloneqq\frac{\langle x,u\rangle}{\g_\t(u)}.
\end{eqnarray}
\begin{defn}\label{def-relaxed-capillary}
{\rm (i)} We call $\mathcal K_\t$ the class of convex bodies $K\subset\ol{\RR^{n+1}_+}$ such that
$\text{int}_P D_K\ne\varnothing$,
$\S_K$ is smooth with nonempty boundary
$\partial\S_K=\partial_PD_K$, the second fundamental form of $\S_K$ is
positive definite up to the boundary, and
\begin{eqnarray*} 
 \langle\nu,E_{n+1}\rangle=\cos\t
 \qquad\text{ on }\partial\S_K.
\end{eqnarray*}
{\rm (ii)} We call $\mathcal H_\t$ the class of convex bodies $K\subset\ol{\RR^{n+1}_+}$ that are Hausdorff limits of sequences in $\mathcal K_\t$, are full-dimensional and satisfy $\text{int}_P D_K\ne\varnothing$. Elements of $\mathcal H_\t$ are called $\t$-capillary convex bodies.
\end{defn}

\begin{rem} 
We use $\mathcal H_\theta$ to distinguish our Hausdorff closure from the class $\mathcal G_\theta$ in \cite[Definition 6.3]{MWW-GCF}, consisting of the capillary convex sets for which the generalized contact angle is at most $\theta$ for all contact points $\p D_K$. By \cite[Proposition 6.5]{MWW-GCF}, we know 
\begin{eqnarray*}
\mathcal K_\theta \subseteq \mathcal H_\theta
\subseteq\mathcal G_\theta,  \qquad    0<\theta<\pi.
\end{eqnarray*}
For $0<\theta\leq\pi/2$, an approximation argument preserving the prescribed contact angle yields
$\mathcal H_\theta=\mathcal G_\theta$.
However, for $n\geq2$ and $\pi/2<\theta<\pi$, the latter inclusion is strict. 
Indeed, the following example  
\begin{eqnarray*}
\left\{ (x,z)\in\mathbb R^n\times\mathbb R:\quad 
0\leq z\leq1,\quad
|x_i|\leq1-z\cot\theta,\quad i=1,\cdots,n \right\}, 
\end{eqnarray*}
lies in the set $\mathcal G_\theta$,
but it admits unit outer normals with vertical component smaller than $\cos\theta$ at positive height. Such normals cannot occur for convex bodies in $\mathcal H_\theta$, by Lemma \ref{lem-relaxed-capillary-class} and \eqref{eq-relaxed-normal-condition} below.
\end{rem}

Denote
\begin{eqnarray}\label{normal-Gauss-domain}
 \O_\t\coloneqq
 \{\zeta\in\SS^n:\langle\zeta,E_{n+1}\rangle\ge\cos\t\}
 =\mathcal C_\t+\cos\t E_{n+1}.
\end{eqnarray}

\begin{lem}\label{lem-relaxed-capillary-class}
Let $K\in\mathcal H_\t$. Then
\begin{eqnarray}\label{eq-capillary-support-representation}
 K=\ol{\RR^{n+1}_+}\cap
 \bigcap_{u\in\O_\t} \left\{z\in\RR^{n+1}:\langle z,u\rangle\le h_K(u) \right\},
\end{eqnarray}
and every $(x,u)\in \operatorname{Nor}(K)$ satisfies
\begin{eqnarray}\label{eq-relaxed-normal-condition}
 x_{n+1}=0\quad\hbox{ or }\quad u_{n+1}\ge\cos\t.
\end{eqnarray}
Moreover, $\mathcal H_\t$ is closed under Hausdorff convergence
provided that the limit is full dimensional and its wetting part
has nonempty relative interior.
\end{lem}

\begin{proof}
Choose $K_i\in\mathcal K_\t$ with $K_i\to K$.
The Gauss map image of $\S_{K_i}$ is $\O_\t$, see
\cite[Lemma 2.2]{MWWX}. Hence
\begin{eqnarray}\label{eqn:K-i-rewrite}
K_i=\overline{\mathbb R^{n+1}_+}\cap
\bigcap_{u\in\Omega_\theta}
\left\{z\in\mathbb R^{n+1}:
\langle z,u\rangle\leq h_{K_i}(u)\right\}.
\end{eqnarray}
Let $L$ denote the right-hand side of
\eqref{eq-capillary-support-representation}. Clearly,
$K\subseteq L$ by definition. To show the reverse inclusion, let $\overline{B_\delta(a)}
\subset\operatorname{int}K$ for some small fixed $\delta>0$. For $z\in L$ and
$0<\varepsilon<1$, denote $$z_\varepsilon\coloneqq (1-\varepsilon)z+\varepsilon a.$$
Then \begin{eqnarray}\label{eqn:z-epsilon-vertical-coordinate}
    (z_\varepsilon)_{n+1}>0, 
\end{eqnarray} and
\begin{eqnarray}\label{eqn:z-epsilon-u-small-than-h-K}
\langle z_\varepsilon,u\rangle
 \leq (1-\varepsilon)h_K(u)
      +\varepsilon\bigl(h_K(u)-\delta\bigr)=h_K(u)-\varepsilon\delta,
\qquad \forall  u\in\Omega_\theta.
\end{eqnarray}
Since $h_{K_i}\to h_K$ uniformly
on $\mathbb S^n$, for all sufficiently large $i$, there holds 
\begin{eqnarray*}
\|h_{K_i}-h_K\|_{C^0(\Omega_\t)}
<\frac{\varepsilon\delta}{2}.
\end{eqnarray*}
In view of \eqref{eqn:z-epsilon-u-small-than-h-K}, it follows 
\begin{eqnarray*}
\langle z_\varepsilon,u\rangle
 \leq  h_K(u)-\varepsilon\delta \leq h_{K_i}(u)
+\|h_{K_i}-h_K\|_{C^0(\Omega_\t)}
-\varepsilon\delta < h_{K_i}(u)-\frac{\varepsilon\delta}{2}, \qquad \forall u\in \Omega_\theta.
\end{eqnarray*}
Together with \eqref{eqn:K-i-rewrite} and \eqref{eqn:z-epsilon-vertical-coordinate}, we deduce that $z_\varepsilon\in K_i$.
It follows that
\begin{eqnarray*}
\operatorname{dist}(z_\varepsilon,K)
\leq d_{\mathrm H}(K_i,K)\to 0,\qquad \text{ as }~ i\to +\infty. 
\end{eqnarray*}
Since $K$ is closed, we obtain $z_\varepsilon\in K$.
In view of $z_\varepsilon\to z$ as $\varepsilon\to0$,
we conclude that $z\in K$. Hence $L\subseteq K$, which in turn implies \eqref{eq-capillary-support-representation}.

\medskip
We next prove \eqref{eq-relaxed-normal-condition}. 
For any $(x,u)\in\operatorname{Nor}(K)$ with $x_{n+1}>0$, we only need to show that \begin{eqnarray}\label{eq-relaxed-normal-condition-claim}
    u_{n+1}\geq \cos\theta. 
\end{eqnarray} Let $y=x+u$. Due to $|u|=1$ and
$\langle u,z-x\rangle\leq0$ for all $z\in K$, we derive 
\begin{eqnarray*}
|y-z|^2
=1+|x-z|^2-2\langle u,z-x\rangle
\geq1+|x-z|^2.
\end{eqnarray*}
Then $x$ is the unique Euclidean projection of $y$
onto $K$ and $\operatorname{dist}(y,K)=1$.

Let $x_i$ be the Euclidean projection of $y$ onto $K_i$.
The Hausdorff convergence gives
\begin{eqnarray}\label{eq-capillary-projection-distance}
\left||y-x_i|-1\right| = \left|\operatorname{dist}(y,K_i)
        -\operatorname{dist}(y,K)\right| 
 \leq d_{\mathrm H}(K_i,K)\to 0.
\end{eqnarray}
In particular, $\{x_i\}_{i\geq 1}$ is bounded. Every accumulation point
belongs to $K$, since
$\operatorname{dist}(x_i,K)\leq d_{\mathrm H}(K_i,K)\to0$,
and has distance $1$ from $y$ by
\eqref{eq-capillary-projection-distance}.
Together with the uniqueness of the projection onto $K$, it yields 
$x_i\to x$ as $i\to+\infty.$

Since $|y-x_i|=\operatorname{dist}(y,K_i)\to1$ and $x_i\to x$
with $x_{n+1}>0$, then for all sufficiently large $i$, there holds 
\begin{eqnarray*}
\operatorname{dist}(y,K_i)>\frac12,
\qquad  \quad 
(x_i)_{n+1}>0.
\end{eqnarray*}
In particular, $y\notin K_i$ and $x_i\in\partial_f K_i$.
For all $z\in K_i$, the convexity implies 
$x_i+t(z-x_i)\in K_i$ for $0\leq t\leq1$.
Since $x_i$ is the Euclidean projection of $y$ onto $K_i$, then  
\begin{eqnarray*}
0 \leq |y-x_i-t(z-x_i)|^2-|y-x_i|^2= -2t\langle y-x_i,z-x_i\rangle+t^2|z-x_i|^2.
\end{eqnarray*}
Dividing by $2t$ and letting $t\to 0$ yield 
\begin{eqnarray*}
\langle y-x_i,z-x_i\rangle\leq0,
\qquad \forall z\in K_i.
\end{eqnarray*}
Denote $u_i:=\frac{y-x_i}{|y-x_i|}$. It follows from the above properties that 
\begin{eqnarray}\label{eq-capillary-normal-approximation}
(x_i,u_i)\in\operatorname{Nor}(K_i) 
\qquad \text{ and }\quad 
u_i\to  u \quad\text{ as } i\to +\infty. 
\end{eqnarray}
In particular, $u_i$ is the unit outward normal to  $x_i\in\p_f K_i$. Consequently, 
\begin{eqnarray}\label{eqn:u-i-normal-cos-theta}
(u_i)_{n+1}\geq\cos\theta.
\end{eqnarray}
Using \eqref{eq-capillary-normal-approximation}, and passing to the limit in \eqref{eqn:u-i-normal-cos-theta}  
yields the assertion \eqref{eq-relaxed-normal-condition-claim}.
Since $(x,u)$ is arbitrary, this holds for all the unit outer normals at all positive height boundary points of $K$.

\medskip 
Finally, if $K_m\in\mathcal H_\t$ converges to a nondegenerate convex body limit $K$, choose $L_m\in\mathcal K_\t$ with
$$d_{\mathrm H}(L_m,K_m)<1/m.$$  Then $L_m\to K$ as $m\to+\infty$, and Definition~
\ref{def-relaxed-capillary} implies $K\in\mathcal H_\t$.This completes the proof.
\end{proof}
\begin{rem}
Assume that the free boundary normal extends continuously to a contact point $x\in\partial_P D_K$, so that the contact angle at $x$, which we denote by $\vartheta(x)$, is well defined. Then applying
\eqref{eq-relaxed-normal-condition} at nearby points of $\partial_fK$
and passing to the limit yields 
\begin{eqnarray*}
\cos\vartheta(x)=\langle\nu(x),E_{n+1}\rangle\ge\cos\t.
\end{eqnarray*}
It follows that $\vartheta(x)\le\t$. Namely, the limiting normal cone may contain an additional sector between the actual contact angle $\vartheta$ and prescribed contact
angle $\t$. Hence the curvature contribution concentrated in the resulting contact normal sector must not be discarded, and this is the key reason for the tagged normal bundle that will be introduced in
Section \ref{subsec-capillary-support-measures}.
\end{rem}

\subsection{Support functions and inverse Gauss map parametrization} \label{subsec-support-Gauss}\ 

Let $K\in\mathcal K_\t$ and let $X$ parametrize $\S_K$, defined in \eqref{eqn:defn-free-wetting-part-K}.
For $z\in P\coloneqq\p\RR^{n+1}_+$, we define the usual support function and the capillary support function with respect to $z$ (see, e.g., \cite[Eq. (2.7)]{SW24})
\begin{eqnarray}\label{eq-q-capillary-support}
 u_z\coloneqq\langle X-z,\nu\rangle,\qquad  \quad 
 \bar u_z\coloneqq\frac{u_z}{\g_\t(\nu)}.
\end{eqnarray}
If it is clear from the context, we will suppress the subscript when the centre is fixed.

By definition of $\mathcal K_\t$, the free boundary $\S_K$ is smooth and has positive second fundamental form. Then the Gauss map $\nu: \S_K \to \O_\t$ is a diffeomorphism,  see
\cite[Lemma 2.2]{MWWX}. We use the same symbols for the support
functions in these coordinates by the inverse Gauss map parametrization $\nu^{-1}$, such that
\begin{eqnarray}\label{normal-cap-support}
 u_z(\zeta)=h_K(\zeta)-\langle z,\zeta\rangle,\qquad
  \bar u_z (\zeta)=\frac{u_z}{\ell(\zeta) }, \qquad \zeta\in \O_\t,
\end{eqnarray}
where $h_K$ is given by \eqref{eqn:defn-support function-haudorff-distance} and 
\begin{eqnarray}\label{def-ell}
     \ell(\zeta)\coloneqq1-\cos\t\langle\zeta,E_{n+1}\rangle.
\end{eqnarray}
On $\O_\t$, we write its spherical metric and Levi-Civita connection as $\bar g$ and 
$\bar\n $, respectively. Its unit outward conormal satisfies 
\begin{eqnarray}\label{eqn:defn-eta-boundary}
 \eta=\frac{\cos\t \zeta-E_{n+1}}{\sin\t}
 \qquad\text{on } \quad \partial\O_\t.
\end{eqnarray}
The translation $\xi=\zeta-\cos\t E_{n+1}$ identifies this geometry with that of $\mathcal C_\t$; spherical objects are transported by such identification when used on $\mathcal C_\t$.
In spherical boundary adapted orthonormal frame $\{e_i\}_{i=1}^n$, we always use the convention that $e_n=\eta$.

\begin{lem} 
For every  $z\in P$, the support functions satisfy
\begin{eqnarray}\label{support-boundary-and-ell}
 \bar\n _\eta u_z=\cot\t u_z, \qquad
 \bar\n _\eta\bar u_z=0 \qquad\text{ on } \p \O_\t.
\end{eqnarray}
In particular, 
\begin{eqnarray}\label{eqn:ell-bdary-interior}
 \bar\n ^2\ell+\ell\bar g=\bar g \qquad      \text{ in } \O_\t, \qquad \bar\n _\eta\ell=\cot\t \ell\qquad  \text{ on } \partial\O_\t.
\end{eqnarray}
 
On $\partial\S_K$, there holds 
\begin{eqnarray}\label{neumann of u}
 \n _\mu u_z= \cot\t  h(\mu,\mu)u_z, \qquad  \n _\mu\bar u_z=0, 
\end{eqnarray}
and
\begin{eqnarray}\label{neumann of bar gamma-theta} 
\n _\mu\g_\t(\nu)
=\cot\t h(\mu,\mu)\g_\t(\nu).
\end{eqnarray} 
\end{lem}
\begin{proof} 
 Eq. \eqref{support-boundary-and-ell} follows from \cite[Lemma 2.4 (2)]{MWWX}, while Eq. \eqref{neumann of u} has been derived in 
\cite[Propositions 3.1 and 3.3]{MWW}. As a consequence, \eqref{eqn:ell-bdary-interior} and \eqref{neumann of bar gamma-theta} follow from \eqref{support-boundary-and-ell} and \eqref{neumann of u}, respectively. 
\end{proof}
For $w\in C^2(\O_\t)$, we denote
\begin{eqnarray*}
 \mathfrak R[w]\coloneqq \bar\n ^2(\ell w)+\ell w\bar g.
\end{eqnarray*}
The principal curvature radii tensor is
\begin{eqnarray}\label{principal-radius-tensor}
 \tau_{ij}\coloneqq
 \bar\n _i\bar\n _j(\ell\bar u_z)
 +\ell\bar u_z\bar g_{ij}
 =\mathfrak R[\bar u_z]_{ij}.
\end{eqnarray}
It is independent of $z$, since the spherical linear function satisfies 
$\bar\n ^2\langle z,\zeta\rangle
+\langle z,\zeta\rangle\bar g=0$.
Its eigenvalues are $\tau_i=\k _i^{-1}$.
For $K=\widehat{\mathcal C_{r,\t}(z)}$, one has
$\bar u_z\equiv r$ and $\tau=r\bar g$. 

For the positive definite tensor $\tau\coloneqq (\tau_{ij})$, we define
\begin{eqnarray*}
 Q(\tau)\coloneqq H_k(\tau^{-1})^{-1/k} 
 =\left(\frac{H_n(\tau)}{H_{n-k}(\tau)}\right)^{1/k}
 =\left(\binom nk\frac{\s _n(\tau)}
                         {\s _{n-k}(\tau)}\right)^{1/k}.
\end{eqnarray*}
The function $Q$ is smooth, positive, strictly increasing, one-homogeneous and concave on the positive cone $\Gamma_+$, see
\cite[Section 2.2]{AW21}. In particular,
\begin{eqnarray}\label{dual-Q-properties}
 Q^{ij}\tau_{ij}=Q,\qquad Q(I)=1,\qquad
 (Q^{ij})>0,\qquad Q^{ij,rs}\xi_{ij}\xi_{rs}\le0,
\end{eqnarray}
where the last inequality holds for every symmetric tensor $\xi\in \RR^{n\times n}$. As a result, $$F=Q(\tau)^{-\alpha}.$$
In summary, fix $z\in P$, the solution of our flow \eqref{flow-H_k} is then given, up to a tangential diffeomorphism, by solving the scalar parabolic equation on $\O_\t$ for the capillary support function $\bar u_z(\cdot,t)$ with initial-boundary value condition:
\begin{eqnarray}\label{eqn:scalar-flow-H-k-intro}
\left\{
\begin{array}{llll}
\partial_t \bar u_z(\cdot,t) &=&  \phi(t)-
 \left[Q\left(\bar\n ^2(\ell \bar u_z)+\ell \bar u_z\bar g\right)\right]^{-\alpha}   \quad &
\hbox{ in } \quad  \O_\t\times [0,T),\\
 \bar\n _\eta \bar u_z  &=& 0
\quad  & \hbox{ on } 
\quad \partial \O_\t \times [0,T),\\
  \bar u_z (\cdot,0)  &=&  u_z(\cdot,0) /\ell 
\quad  & \hbox{ in } \quad   \O_\t .
\end{array} \right.
\end{eqnarray} Here $u_z(\cdot,0)$ is given by \eqref{normal-cap-support} with $K=\wh{\S}_0$, and $\phi$ is given by \eqref{phi-area pres}.   

The principal coefficients used on the evolving hypersurface $\S_t$ are
\begin{eqnarray*}
 A^{ij}\coloneqq\g_\t(\nu)F^{ij},
\end{eqnarray*}
whereas those used on the inverse Gauss map reparametrized domain $\O_\t$ are
\begin{eqnarray}\label{principal-radius-linearization}
 (a^{ij})\coloneqq
 \left(\alpha\ell Q^{-\alpha-1}Q^{ij}\right)>0.
\end{eqnarray}

\subsection{Mixed volumes and geometric notions}\ 
\label{subsec-geometric-functionals}\ 

Let $V(K_1,\dots,K_{n+1})$ denote the classical mixed volume for convex bodies $K_1,\ldots, K_{n+1}$ in $\RR^{n+1}$, normalized by $V(K[n+1])=\mathcal L^{n+1}(K)$, where $K[m]$ means
that $K$ is repeated $m$ times. For $K\in\mathcal H_\t$, we define
\begin{eqnarray}\label{eq-relative-quermassintegrals-mixed volume}
 \mathcal V_{j,\t}(K)\coloneqq
 V(K[n+1-j],\widehat{\mathcal C_\t}[j]),
 \qquad 0\le j\le n+1.
\end{eqnarray}
It follows from \eqref{eq-relative-quermassintegrals-mixed volume} that $\mathcal V_{0,\t}(K)=\mathcal L^{n+1}(K)$ and
$\mathcal V_{n+1,\t}(K)=\btheta$, where $\btheta\coloneqq \mathcal L^{n+1}(\widehat{\mathcal C_\t})$.
For a smooth set $K \in \cK_\t$ and a general $1 \leq j \leq n$,
this definition of $\mathcal V_{j,\t}(K)$
agrees with the  smooth capillary hypersurface notions in \eqref{wetting}--\eqref{quermassintegrals}, see \cite[Proposition 2.15]{MWWX}.
 In the nonsmooth case, definition \eqref{eq-relative-quermassintegrals-mixed volume} is connected with the capillary curvature measures, as shown in Section \ref{subsec3.3-mixed-volume}.

The high-order capillary isoperimetric ratio for $K\in \mathcal H_\t$ is
\begin{eqnarray}\label{cap iso ratio}
 \mathcal I_{k,\t}(K)\coloneqq
 \frac{\mathcal V_{k,\t}(K)^{n+1}}
      {\mathcal V_{0,\t}(K)^{n+1-k}},
 \qquad 1\le k\le n.
\end{eqnarray}
For the smooth solution $\S_t$ of flow \eqref{flow-H_k}, we denote 
\begin{eqnarray}\label{eq-qk-convergence-section}
 q_k(t)\coloneqq
\frac{ \int_{\S_t}\g_\t(\nu)H_k dA_t}
{ \int_{\S_t}\g_\t(\nu) dA_t}
 =\frac{\mathcal V_{k+1,\t}(\widehat\S_t)}
       {\mathcal V_{1,\t}(\widehat\S_t)},
\end{eqnarray}
where the second equality uses the representation formula in \eqref{second}.

Finally, for $K\in\mathcal K_\t$, we recall that the capillary inner and outer radii of $K$ \cite[Section 2.2]{SW24} are defined respectively by
\begin{eqnarray*}
 \rho_-(K,\t)\coloneqq 
 \sup \left\{r>0:\widehat{\mathcal C_{r,\t}(z)}\subset K
                 \quad \text{ for some } z\in P \right\},
\end{eqnarray*}
and
\begin{eqnarray*}
 \rho_+(K,\t)\coloneqq
 \inf \left\{r>0:K\subset\widehat{\mathcal C_{r,\t}(z)}
                \quad  \text{ for some }z\in P \right\}.
\end{eqnarray*}

\medskip 
At the end of this section, we note that in Sections \ref{sec4} and \ref{sec-convergence}, the constant $C$ may vary from line to line; however, it depends only on $n, k, \alpha, \cos\theta$, and the initial data $\Sigma_0$, but not on time $t$ or the terminal time $T_c$ (cf. \eqref{maximal-convex-time}), unless explicitly stated otherwise.

\section{Capillary curvature measures and rigidity}\label{sec3}

\subsection{Capillary support measures and local Steiner formula}
\label{subsec-capillary-support-measures}\ 

To extend the identities for the principal curvatures from smooth sets to Hausdorff limits, we need to introduce measures that account for both the contribution of the free boundary and the curvature concentrated along the contact edge. We construct these measures on the standard normal bundle by selecting a ``capillary normal sector''. A corresponding one-sided Steiner type formula for parallel sets justifies this definition.

The unrestricted gauge construction, upon which the following definition is based, is a special case of relative support measures in Minkowski space \cite[Section 2.2, Theorems 2.5 and 2.9]{Hug}, see also \cite{HugLast2000}. Indeed, for
\begin{eqnarray*}
   W_\t=\overline B_1(-\cos\t E_{n+1}), 
\end{eqnarray*}
one has
\begin{eqnarray*}
   h_{W_\t}=\g_\t,\qquad
  D h_{W_\t}(u)=u-\cos\t E_{n+1},\qquad
   D^2h_{W_\t}|_{u^\perp}=I.
\end{eqnarray*}
The new feature introduced here is the restriction to the tagged sector $\mathcal A_\t$, given in \eqref{eqn:defn-tagged-sector}.  This restriction discards the planar wetting facet but retains the contact normal sector.  

We recall the standard normal bundle description of the generalized principal curvatures for a convex body $K$; see \cite[Section 2.6]{Sch}. At $\mathcal H^n$-almost every $(x,u)\in\operatorname{Nor}(K)$,  there are generalized principal curvatures
\begin{eqnarray*}
 \k _i(x,u)\in[0,+\infty],\qquad 1\leq i\leq n,
\end{eqnarray*}
and an orthonormal basis $\{e_1,e_2,\ldots,e_n\}$ of $u^\perp$ such that the approximate tangent space to $\operatorname{Nor}(K)$ is generated by the unit vectors 
\begin{eqnarray}\label{eq-normal-tangent-basis}
V_i \coloneqq  \left(\frac{e_i}{\sqrt{1+\k _i^2}},
 \frac{\k _i e_i}{\sqrt{1+\k _i^2}}\right),
 \qquad 1\leq i\leq n.
\end{eqnarray}
We use the convention that $(1+\k _i^2)^{-1/2}=0$ and
$\k _i(1+\k _i^2)^{-1/2}=1$ when $\k _i=+\infty$. We fix a Borel set $R_K\subset \operatorname{Nor}(K) $ of full $\mathcal H^n$-measure on which the above approximate tangent space  \eqref{eq-normal-tangent-basis} holds, and the ordered generalized principal curvatures $\k_1\leq\cdots\leq\k_n$ are Borel measurable.
We extend each $\k_i$ to $\operatorname{Nor}(K)$
by setting $\k_i=+\infty$ on $\operatorname{Nor}(K)\setminus R_K$.   Define  
\begin{eqnarray*}
 \psi(\k )\coloneqq \prod_{i=1}^n(1+\k _i^2)^{-1/2}.
\end{eqnarray*}
Rather than assigning a value to a polynomial containing $+\infty$, one defines
the bounded product $\psi H_j$ by
\begin{eqnarray}\label{eq-generalized-Hj-density}
 [\psi H_j](\k )\coloneqq \binom nj^{-1}
 \sum_{|I|=j} 
 \prod_{i\in I}\frac{\k _i}{\sqrt{1+\k _i^2}}
 \prod_{i\notin I}\frac{1}{\sqrt{1+\k _i^2}}.
\end{eqnarray}

Define the tagged sector $\mathcal A_\t$ and the closed set $\mathcal S_\t^+$ by
\begin{eqnarray}\label{eqn:defn-tagged-sector}
\mathcal A_\t\coloneqq \left \{(x,u) \in \RR^{n+1} \times \Sph^n \ : \ x_{n+1}>0\quad  \hbox{or} \quad u_{n+1}>\cos\t \right\},
\end{eqnarray} and 
\begin{eqnarray*}
\mathcal S_\t^+ & \coloneqq & \{(x,u) :x_{n+1}=0 \}\cup  \{(x,u): x_{n+1}>0  \text{ and }  u_{n+1}\geq \cos\t\} \\ &=&(P\times\Sph^n) \cup \left(\ol{\RR^{n+1}_+}\times\Omega_\t \right). 
\end{eqnarray*}
By Lemma \ref{lem-relaxed-capillary-class},  
$$\operatorname{Nor}(K)\subset\mathcal S_\t^+, \qquad \text{ for every } K\in\mathcal H_\t.$$

\begin{defn}
\label{def-capillary-support-measures}
For $K\in\mathcal H_\t$, $0\leq r\leq n$, and a Borel set
$\eta\subset\RR^{n+1}\times\Sph^n$, define
\begin{eqnarray}\label{eq-capillary-support-measure-definition}
 \Theta_{r,\t}(K,\eta)
 \coloneqq \int_{\eta\cap\operatorname{Nor}(K)\cap\mathcal A_\t}
 \g_\t(u)[\psi H_{n-r}](\k (x,u))
  d\mathcal H^n(x,u).
\end{eqnarray}
The $r$-th capillary curvature measure is its position marginal
\begin{eqnarray}\label{eq:defn-capillary-curvature measure}
 C_{r,\t}(K,\beta)
 \coloneqq \Theta_{r,\t}(K,\beta\times\Sph^n),
 \end{eqnarray}
for every Borel set $ \beta\subset\RR^{n+1}_{+}$.
We write $C_{r,\t}(K)$ for its total mass and denote 
\begin{eqnarray}\label{eq-C-n-plus-one}
 C_{n+1,\t}(K)\coloneqq (n+1)\mathcal L^{n+1}(K).
\end{eqnarray}
\end{defn}

We next provide the local construction from which
\eqref{eq-capillary-support-measure-definition} naturally arises, namely, Theorem \ref{thm-local-capillary-steiner}.  Let
\begin{eqnarray*}
 d_{W_\t}(x,y)\coloneqq \inf \left\{t>0:y-x\in tW_\t \right \},\qquad
 d_{W_\t}(K,y)\coloneqq \inf_{x\in K}d_{W_\t}(x,y).
\end{eqnarray*}
We start by recalling the following gauge projection; see, e.g., Hug \cite[Page 67]{Hug}. 

\begin{lem}\label{lem:capillary-gauge-projection}
Let $K\subset\RR^{n+1}$ be a convex body. Then, 
for every $y\in\RR^{n+1}\setminus K$, we have
$0<d_{W_\t}(K,y)<\infty$, and this infimum is attained at a
unique point, say $p_K^\t(y)\in\partial K$.
Moreover, there is a unique $u_K^\t(y)\in\Sph^n$ such that
$(p_K^\t(y),u_K^\t(y))\in\operatorname{Nor}(K)$ and
\begin{eqnarray}\label{eq-anisotropic-projection-representation}
 y=p_K^\t(y)+d_{W_\t}(K,y)
 \left(u_K^\t(y)-\cos\t E_{n+1}\right).
\end{eqnarray}
Conversely, if $(p,u)\in\operatorname{Nor}(K)$ and $t>0$,
then  $y\coloneqq p+t(u-\cos\t E_{n+1})$ lies outside $K$ and satisfies
\begin{eqnarray*}
 d_{W_\t}(K,y)=t,\qquad p_K^\t(y)=p, \quad \text{ and } \qquad u_K^\t(y)=u.
\end{eqnarray*}
\end{lem}
\begin{proof}
We include a proof here for the reader's convenience. 
Existence follows from compactness.  If two distinct points $p_1,\neq p_2$ were minimizers with the same value $t=d_{W_\t}(K,y)$, then we would have  $(y-p_i)/t\in\partial W_\t$ by the definition.  The strict convexity of $W_\t$ would imply that their
midpoint is in $\text{int} (W_\t) $, while
$(p_1+p_2)/2\in K$, in contradiction with the minimality. This proves that the projection is unique.

At the first contact, we know that $(y-p_K^\t(y))/t$ is the unique point of $\partial W_\t$ with an outer supporting unit normal $u$, since
$\partial W_\t=\{u-\cos\t E_{n+1}:u\in\Sph^n\}$, this yields the assertion \eqref{eq-anisotropic-projection-representation}. Besides, the first contact supporting hyperplane separates $K$ from
$y$, and hence $u\in N_K(p_K^\t(y))$.

Conversely, if $(p,u)\in\operatorname{Nor}(K)$ and
$y=p+t(u-\cos\t E_{n+1})$, then any relation $y\in q+sW_\t$ with
$q\in K$ will imply  
\begin{eqnarray*}
 t\g_\t(u)=\langle y-p,u\rangle
 \leq s h_{W_\t}(u)=s\g_\t(u).
\end{eqnarray*}
Since $\g_\t(u)>0$, one has $t\leq s$.  Therefore, $p$ is precisely the gauge projection whenever the displayed normal ray is outside $K$.
\end{proof}
For any $\rho>0$ and Borel set $\eta\subset\RR^{n+1}\times\Sph^n$, we introduce the tagged local parallel set
\begin{eqnarray}\label{eq-local-capillary-tube}
 M^c_\rho(K,\eta)\coloneqq  \left\{y\in\ol{\RR^{n+1}_{+}}\setminus K:
  0<d_{W_\t}(K,y)\leq\rho, \quad (p_K^\t(y),u_K^\t(y))
 \in\eta\cap\mathcal A_\t \right\}.
\end{eqnarray}
We establish the following local and global capillary Steiner type formulas for $K\in\mathcal H_\t$.
\begin{thm}\label{thm-local-capillary-steiner}
For $K\in\mathcal H_\t$, every Borel set
$\eta\subset\RR^{n+1}\times\Sph^n$ and $\rho>0$, there holds 
\begin{eqnarray}\label{eq-local-steiner-formula}
 \mathcal L^{n+1}(M^c_\rho(K,\eta))
 =\frac1{n+1}\sum_{r=0}^{n}\binom{n+1}{r}
 \rho^{n+1-r}\Theta_{r,\t}(K,\eta).
\end{eqnarray}
Moreover,
\begin{eqnarray}\label{eq-halfspace-parallel-identity}
 (K+\rho W_\t)\cap\ol{\RR^{n+1}_{+}}  =K+\rho\widehat{\C_\t}. 
\end{eqnarray}
Consequently,
\begin{eqnarray}\label{eq-global-capillary-steiner}
 \mathcal L^{n+1}( K+\rho\widehat{\C_\t}) =\frac1{n+1}\sum_{r=0}^{n+1}\binom{n+1}{r}
 \rho^{n+1-r}C_{r,\t}(K).
\end{eqnarray}
\end{thm}
\begin{proof}
Define the map 
\begin{eqnarray*}
  F:  & \bigl(\operatorname{Nor}(K)\cap\mathcal A_\t\bigr)
 \times(0,+\infty)
& \to \RR^{n+1}_+\setminus K,
 \\& (x,u,t) &\mapsto x+t(u-\cos\t E_{n+1}).
\end{eqnarray*}
At a regular normal pair $(x,u)$, for the tangent vectors in \eqref{eq-normal-tangent-basis}, we have
\begin{eqnarray*}
    DF(V_i)= \frac{e_i}{\sqrt{1+\k _i^2}}+t \frac{\k _i e_i}{\sqrt{1+\k _i^2}}=\frac{(1+t\k _i )}{\sqrt{1+\k _i^2}} e_i,
\end{eqnarray*}  and 
\begin{eqnarray*}
    \<\partial_t F, u\>=\< u-\cos\t E_{n+1}, u\>=\g_\t(u).
\end{eqnarray*} 
Consequently, 
the $(n+1)$-Jacobian of $F$ along the basis $\{V_1, V_2, \ldots, V_n,\partial_t\}$ is
\begin{eqnarray}\label{eq:F-outer-normal-Jacobian}
 J_{n+1}F(x,u,t)=\g_\t(u)
 \prod_{i=1}^n\frac{1+t\k _i}{\sqrt{1+\k _i^2}}=\g_\t(u) \sum_{j=0}^n \binom{n}{j}t^j [\psi H_j](\k ).
 \end{eqnarray}
 
 For $(x,u)\in\operatorname{Nor}(K)\cap\mathcal A_\t$ and $t>0$, we \textbf{claim} that
\begin{eqnarray*}
 F_{n+1}(x,u,t)=x_{n+1}+t(u_{n+1}-\cos\t)>0.
\end{eqnarray*}
Indeed, if $x_{n+1}>0$, the normal condition in \eqref{eq-relaxed-normal-condition} implies 
$u_{n+1}\ge\cos\t$, while if $x_{n+1}=0$, the definition of
$\mathcal A_\t$ in \eqref{eqn:defn-tagged-sector} yields a strict inequality and this proves the claim.

Moreover, $\langle F(x,u,t)-x,u\rangle=t\g_\t(u)>0$, thus $F(x,u,t)\notin K$.
For $(x,u)\in\operatorname{Nor}(K)\cap\eta\cap\mathcal A_\t$ and $0<t\leq\rho$, it follows from  Lemma \ref{lem:capillary-gauge-projection} that 
\begin{eqnarray*}
 d_{W_\t}(K,F(x,u,t))=t,\qquad 
 p_K^\t(F(x,u,t))=x,\qquad
 u_K^\t(F(x,u,t))=u.
\end{eqnarray*}
Therefore, the image point uniquely determines $(x,u,t)$, and
$F$ is one-to-one map on
$\big(\operatorname{Nor}(K)\cap\eta\cap\mathcal A_\t \big)
\times(0,\rho]$.
Conversely, by \eqref{eq-anisotropic-projection-representation}, any point of $M^c_\rho(K,\eta)$ admits such a representation. Thus, using \eqref{eq-local-capillary-tube}, we obtain
\begin{eqnarray*}
M^c_\rho(K,\eta)= F\left((\operatorname{Nor}(K)\cap\eta\cap\mathcal A_\t)\times(0,\rho]\right).
\end{eqnarray*}

The normal bundle $\operatorname{Nor}(K)$ is countably
$n$-rectifiable (cf. \cite[Section 2.6]{Sch}), and so  
$(\operatorname{Nor}(K)\cap\eta\cap\mathcal A_\t)
\times(0,\rho]$ is countably $(n+1)$-rectifiable. 
Since $F$ is a Lipschitz and one-to-one map on this parameter set, we can apply the area formula
\cite[Theorem 3.2.22]{Fed} and  \eqref{eq:F-outer-normal-Jacobian} to conclude that 
\begin{eqnarray*}
 \mathcal L^{n+1} (M^c_\rho(K,\eta))
 &=& \int_{\eta\cap\operatorname{Nor}(K)\cap\mathcal A_\t}
 \int_0^\rho J_{n+1}F(x,u,t)\,dt\,
 d\mathcal H^n(x,u)\\
 &=&  \sum_{j=0}^n\binom nj
 \int_{\eta\cap\operatorname{Nor}(K)\cap\mathcal A_\t}
 \g_\t(u)[\psi H_j](\kappa(x,u))
 \left(\int_0^\rho t^j\,dt\right)
 d\mathcal H^n(x,u)\\
 &=& \sum_{j=0}^n\frac{\rho^{j+1}}{j+1}\binom nj
 \int_{\eta\cap\operatorname{Nor}(K)\cap\mathcal A_\t}
 \g_\t(u)[\psi H_j](\kappa(x,u))
 d\mathcal H^n(x,u).
\end{eqnarray*}
Together with \eqref{eq-capillary-support-measure-definition}, it follows  
\begin{eqnarray}\label{eqn:steiner-formula-proof-step}
 \mathcal L^{n+1}(M^c_\rho(K,\eta)) = \sum_{j=0}^n\frac{\rho^{j+1}}{j+1}\binom nj \Theta_{n-j,\t}(K,\eta).
\end{eqnarray}
Inserting $r=n-j$, and using $ \frac1{j+1}\binom nj=\frac1{n+1}\binom{n+1}{r}$ in \eqref{eqn:steiner-formula-proof-step}, we prove the assertion \eqref{eq-local-steiner-formula}.

\medskip 
Next we proceed to prove \eqref{eq-halfspace-parallel-identity}. The inclusion  $K+\rho\widehat{\C_\t}\subset  (K+\rho W_\t)\cap\ol{\RR^{n+1}_{+}}$ is immediate, due to  $\widehat{\C_\t}\subset W_\t$, $K\subset \ol{\RR^{n+1}_{+}}$ and $\widehat{\C_\t}\subset \ol{\RR^{n+1}_{+}}$. To prove the converse inclusion, let
$y\in(K+\rho W_\t)\cap\ol{\RR^{n+1}_{+}}\setminus K$. By \eqref{eq-anisotropic-projection-representation}, there exists $p_K^\t(y)\in \partial K$ and $u\in \mathbb{S}^n$ with $(p_K^\t(y), u)\in \operatorname{Nor}(K)$ satisfying 
\begin{eqnarray}\label{eqn:formula-proof-middle-1}
    y=p_K^\t(y)+t(u-\cos\t E_{n+1}),
\end{eqnarray}where $0<t\leq\rho$.  If
$p_K^\t(y)_{n+1}>0$, then Lemma \ref{lem-relaxed-capillary-class} implies 
$u_{n+1}\geq \cos\t$.  If $p_K^\t(y)_{n+1}=0$, then  
$y_{n+1}\geq0$ implies  
$t(u_{n+1}-\cos\t)\geq0$ by \eqref{eqn:formula-proof-middle-1}, hence the same conclusion.  Therefore
$u-\cos\t E_{n+1}\in\widehat{\C_\t}$.  Since this spherical cap body is convex and contains the origin point, then $t(u-\cos\t E_{n+1})\in \rho\widehat{\C_\t}$ for all $t\leq \rho$, which in turn implies 
$$   (K+\rho W_\t)\cap\ol{\RR^{n+1}_{+}}\subset K+\rho\widehat{\C_\t}.$$ Hence we prove \eqref{eq-halfspace-parallel-identity}.

We finally turn to the last assertion \eqref{eq-global-capillary-steiner}. By choosing $\eta$ to be the whole normal bundle, the set 
$ M^c_\rho(K,\eta)$ in \eqref{eq-local-capillary-tube} coincides with 
 the whole parallel shell $(K+\rho\widehat{\C_\t}) \setminus K$ except for the
rays with $x_{n+1}=0$ and $u_{n+1}= \cos\t$.  Since these rays lie within $P$, their $(n+1)$-dimensional Lebesgue measure is zero. By adding $\mathcal L^{n+1}(K)$ to formula \eqref{eq-local-steiner-formula} and recalling \eqref{eq-C-n-plus-one} we obtain \eqref{eq-global-capillary-steiner}.  
\end{proof}
\begin{rem}
For $K\in\mathcal K_\t$, which implies that  $\partial K \cap \mathbb{R}^{n+1}_+$ is a smooth capillary hypersurface with exact contact angle $\t$, formula \eqref{eq-global-capillary-steiner} has been established previously in \cite[Proposition 2.16]{MWWX}.
\end{rem}
\subsection{Weak continuity and contact angle defect}\ 

Restricting an unconstrained support measure to $\mathcal A_\t$ is equivalent to multiplying it by the indicator function $\chi_{\mathcal A_\t}(x,u)$.
Since this function is discontinuous, weak convergence does not automatically carry over to these restricted measures.
We first demonstrate that the limiting unconstrained measure assigns zero mass to the relative boundary of $\mathcal A_\t \cap \mathcal S_\t^+$ within $\mathcal S_\t^+$,  which allows us to establish weak continuity of the capillary support measures. Subsequently, for cases where the limiting angle is less than the prescribed contact angle, we determine the additional contribution arising from the contact boundary, see Proposition \ref{prop:capillary-edge-defect}.

\begin{lem}\label{lem-critical-normal-zero-mass}
For every $K\in\mathcal H_\t$, the set
\begin{eqnarray*}
 Z_\t(K)\coloneqq \operatorname{Nor}(K)\cap
\left \{x_{n+1}=0,\ u_{n+1}=\cos\t \right \}
\end{eqnarray*}
has $\mathcal H^n$-measure zero.
\end{lem}

\begin{proof}
If $(x,u)\in Z_\t(K)$, write
$u=\cos\t E_{n+1}+\sin\t v$ with
$v\in\Sph^{n-1}\subset P$.  The point $x$ cannot lie in the relative interior of $D_K\coloneqq K\cap \partial \mathbb{R}^{n+1}_+$, denoted by $\text{int}_P D_K$. In fact, suppose it does; then there exists a sufficiently small $t>0$ such that $x+t B^n\subset D_K$, where $B^n\subset \partial \mathbb{R}^{n+1}_+$ is the $n$-dimensional ball. In particular, $x+\frac t 2 v\in D_K \subset K$, together with $u\in N_K(x)$, implies
\begin{eqnarray*}
0\geq      \left\langle u, \left(x+\frac t 2 v \right)-x \right\rangle= \left\langle \cos\t E_{n+1}+\sin\t v, \frac t 2 v \right\rangle=\frac t 2 \sin\t>0,
\end{eqnarray*} which gives a contradiction. Hence $x\notin \text{int}_P D_K$.  The supporting inequality
restricted to $D_K=K\cap P$ therefore shows that
$(x,v)\in\operatorname{Nor}_P(D_K)$.  Indeed, for any $y\in D_K\subset K$, from $u\in N_K(x)$, we have
\begin{eqnarray*}
0\geq     \langle u,y-x \rangle = \langle \cos\t E_{n+1}+\sin\t v , y-x\rangle = \sin\t \langle v,y-x\rangle.
\end{eqnarray*}Then $v\in N_{D_K}^P(x)$, and consequently $(x,v)\in \operatorname{Nor}_P(D_K)$.

Therefore,  $Z_\t(K)$ is contained in the Lipschitz image of the Euclidean normal
bundle of the $n$-dimensional convex body $D_K\subset P$, where the Lipschitz map is given by $\Phi(x,v)=(x, \cos\t E_{n+1}+\sin\t v)=(x,u)$.  That normal bundle
is countably $(n-1)$-rectifiable, and therefore
$\mathcal H^n(Z_\t(K))=0$.
\end{proof}
We now prove the weak continuity of the capillary curvature measures in terms of the Hausdorff convergence, providing a natural capillary analogue of the result in \cite[Theorem 4.2.1]{Sch}.
\begin{prop}\label{prop-cap-curv-weak-continuity}
If $K_i,K\in\mathcal H_\t$ and $K_i\to K$ in Hausdorff distance as $i\to \infty$, then, for
every $0\leq r\leq n$,
\begin{eqnarray}\label{eq-capillary-support-weak-convergence}
 \Theta_{r,\t}(K_i,\cdot)\rightharpoonup
 \Theta_{r,\t}(K,\cdot)
 \quad\hbox{on }\RR^{n+1}\times\Sph^n,
\end{eqnarray}
and consequently, 
\begin{eqnarray}\label{eq-capillary-curvature-weak-convergence}
 C_{r,\t}(K_i,\cdot)\rightharpoonup C_{r,\t}(K,\cdot)
 \quad\hbox{on }\ol{\RR^{n+1}_{+}}.
\end{eqnarray}
\end{prop}

\begin{proof}
Let $\Lambda_r(K,\cdot)$ denote the classical support measure in the
normalization of \cite[Section 4.2]{Sch}, and let $\omega_m$ be the
volume of the unit ball in $\mathbb R^m$. Define the unrestricted measure $\wt \Theta_{r,\t}(K,\cdot)$ by
\begin{eqnarray*}
 d\wt \Theta_{r,\t}(K)
 \coloneqq
 \g_\t(u)[\psi H_{n-r}](\k (x,u))\,
 d\bigl(\mathcal H^n\llcorner\operatorname{Nor}(K)\bigr).
\end{eqnarray*}
For the Euclidean normal map $\Phi(x,u,t)=x+tu$,
\eqref{eq-normal-tangent-basis} and
\eqref{eq-generalized-Hj-density} yield
\begin{eqnarray*}
 J_{n+1}\Phi(x,u,t)
 =\sum_{j=0}^{n}\binom nj t^j[\psi H_j](\k (x,u)).
\end{eqnarray*}
Integrating in $t\in(0,\rho)$ and comparing the coefficients of
$\rho^{n+1-r}$ with the classical local Steiner formula
\cite[Section 4.2, Eq. (4.28)]{Sch}, we obtain
\begin{eqnarray*}
 d\Lambda_r(K)
 =
 \frac{\binom nr}{(n+1-r)\omega_{n+1-r}}
 [\psi H_{n-r}](\k (x,u))\,
 d\bigl(\mathcal H^n\llcorner\operatorname{Nor}(K)\bigr).
\end{eqnarray*}
Multiplying by $\g_\t(u)$ and using
$\binom{n+1}{r}=\frac{n+1}{n+1-r}\binom nr$, we conclude that
\begin{eqnarray*}
 d\wt \Theta_{r,\t}(K)
 &=&
 \frac{(n+1-r)\omega_{n+1-r}}{\binom nr}
 \g_\t(u)\,d\Lambda_r(K)\\
 &=&
 \frac{(n+1)\omega_{n+1-r}}{\binom{n+1}{r}}
 \g_\t(u)\,d\Lambda_r(K).
\end{eqnarray*}
Since classical support measures are weakly continuous \cite[Theorem 4.2.1]{Sch}, and the weight function $\g_\t$ is bounded and continuous, we conclude that the unrestricted measures $\wt \Theta_{r,\t}(K_i,\cdot)$ converge weakly to $\wt \Theta_{r,\t}(K,\cdot)$.

All these unrestricted measures for $K_i$ and $K$ are supported on the fixed closed set $\mathcal S_\t^+$.  In the relative topology of this set, the  boundary of $\mathcal A_\t\cap\mathcal S_\t^+$ is exactly
\begin{eqnarray*}
 \partial_{\mathcal S_\t^+}
   (\mathcal A_\t\cap\mathcal S_\t^+)
 =\mathcal S_\t^+\cap
  \left \{(x,u):x_{n+1}=0,\ u_{n+1}=\cos\t \right\}.
\end{eqnarray*}
By Lemma \ref{lem-critical-normal-zero-mass} and the boundedness of every density $[\psi H_j]$ in \eqref{eq-generalized-Hj-density}, this boundary has zero mass in the limiting unrestricted support measure. The restriction form of the Portmanteau theorem now yields \eqref{eq-capillary-support-weak-convergence}.
Finally, in view of \eqref{eqn:defn-projection-pi} and \eqref{eq:defn-capillary-curvature measure}, we have
\begin{eqnarray*}
    C_{r,\t}(K,\cdot)
=(\pi_x)_\#\Theta_{r,\t}(K,\cdot).
\end{eqnarray*}
Thus \eqref{eq-capillary-curvature-weak-convergence} follows directly from \eqref{eq-capillary-support-weak-convergence}.
\end{proof}
We next study the density of the measures $dC_{n-k,\t}(K,\cdot)$ in the smooth case and show that their total masses
recover the definition of quermassintegrals in \eqref{quermassintegrals} for smooth capillary hypersurfaces, which were previously introduced in \cite[Section 2.2]{WWX22}.
\begin{prop}
\label{prop-smooth-capillary-curvature measures}
Suppose $K\in\cK_\t$ has a smooth strictly convex capillary boundary $\partial K\cap \RR^{n+1}_+ \eqqcolon \S$.  Then,
for $0\leq k\leq n$,
\begin{eqnarray}\label{eq-cap-curv-smooth-density}
 dC_{n-k,\t}(K,\cdot)
 =\left(1-\cos\t\langle\nu,E_{n+1}\rangle\right)H_k
 d\mathcal H^n\llcorner\S.
\end{eqnarray}
Consequently,
\begin{eqnarray*}
 C_{n-k,\t}(K)=(n+1)\cV_{k+1,\t}(K).
\end{eqnarray*}
\end{prop}

\begin{proof}
On the normal graph of a smooth hypersurface, we know 
\begin{eqnarray*}
 d\mathcal H^n(x,\nu)=\prod_{i=1}^n\sqrt{1+\k _i^2}
d\mathcal H^n\llcorner\S, 
\end{eqnarray*}and 
\begin{eqnarray*}
    [\psi H_k](\k ) =\prod_{i} (1+\k _i^2)^{-1/2} H_k(\k ). 
\end{eqnarray*}
Thus the term in \eqref{eq-generalized-Hj-density} cancels the graph Jacobian. Plugging the two above identities into 
\eqref{eq-capillary-support-measure-definition} we obtain 
\eqref{eq-cap-curv-smooth-density}. Observe that the wetting facet is excluded by $\mathcal A_\t$ and does not contribute to the integral in \eqref{eq-capillary-support-measure-definition}. In addition, for a set $K\in\cK_\t$ the prescribed contact angle is assumed, so there is no additional contribution to the measure along the edge.

For $k=0$, the divergence theorem implies  
$$\int_\S\langle\nu,E_{n+1}\rangle dA=\mathcal L^{n}(D_K),$$ where $D_K$ is given by \eqref{eqn:defn-free-wetting-part-K}.  For $1\le k\le n$, from \cite[Lemma 2.14]{MWWX}, we know 
\begin{eqnarray*}
 \int_\S\langle\nu,E_{n+1}\rangle H_k dA
 =\frac{\sin^k\t}{n}\int_{\partial\S}
 H_{k-1}^{\partial\S} ds.
\end{eqnarray*}
Substitution into \eqref{eq-cap-curv-smooth-density} yields
\begin{eqnarray*}
 \frac{C_{n-k,\t}(K)}{n+1}
 =\frac1{n+1}\left(\int_\S H_k dA
 -\frac{\cos\t\sin^k\t}{n}
 \int_{\partial\S}H_{k-1}^{\partial\S} ds\right),
\end{eqnarray*}
with the already stated $k=0$ interpretation.  This is precisely
$\cV_{k+1,\t}$ in \eqref{quermassintegrals}.
\end{proof}
The next formula describes explicitly the contribution of the edge to the measure $dC_{n-k,\t}(K,\cdot)$ for a piecewise smooth set $K \in \mathcal H_\t$ when the contact angle is smaller than the prescribed one. 

\begin{prop}\label{prop:capillary-edge-defect}
Assume that the free boundary part of $K\in\mathcal H_\t$ is piecewise $C^2$ up to
the $C^2$ contact edge $\Gamma\coloneqq \partial_P D_K\subset \partial \mathbb{R}^{n+1}_+$, and that its normal
extends continuously to $\Gamma$.  Let $\bar\nu$ be the unit outer normal of
$D_K\subset P$.  Suppose the actual contact angle $\vartheta\coloneqq \vartheta(x)\leq\t$  such that
$\nu=\sin\vartheta \bar\nu+\cos\vartheta E_{n+1}$ along $\Gamma$. Let 
$H_j^\Gamma\coloneqq \binom{n-1}{j}^{-1}\s _j(\lambda)$ for $0\leq j\leq n-1$, with the convention 
$H_0^\Gamma\coloneqq 1$. Then  $$C_{n,\t}(K,\Gamma)=0.$$ Moreover, for
$1\leq k\leq n$,
\begin{eqnarray}\label{eq-edge-defect-density}
 dC_{n-k,\t}(K,\cdot) \llcorner \Gamma
 =\frac{k}{n}H_{k-1}^{\Gamma}
 \left(\int_{\vartheta(x)}^\t
 (1-\cos\t\cos\varphi)\sin^{k-1}\varphi d\varphi\right)
 d\mathcal H^{n-1}\llcorner\Gamma.
\end{eqnarray}
\end{prop}

\begin{proof}
At $x\in\Gamma$, the two boundary pieces have outer normals
$\nu(x)$ and $-E_{n+1}$. Since $0<\vartheta(x)<\pi$, their tangent half spaces meet transversely, and convexity implies 
\begin{eqnarray*}
 N_K(x)=\mathbb S^n\cap
 \left \{a \nu(x)-bE_{n+1}:a,b\ge0 \right\}.
\end{eqnarray*}
Intersecting this cone with $\{u_{n+1}>\cos\t\}$ gives the set
\begin{eqnarray*}
 u(\varphi)=\sin\varphi \bar\nu+\cos\varphi E_{n+1},
 \qquad \vartheta(x)\leq\varphi<\t.
\end{eqnarray*} See Figure \ref{figure-contact normal-sector}.
\begin{center}	\begin{figure}[H] 	\includegraphics[width=0.72\linewidth]{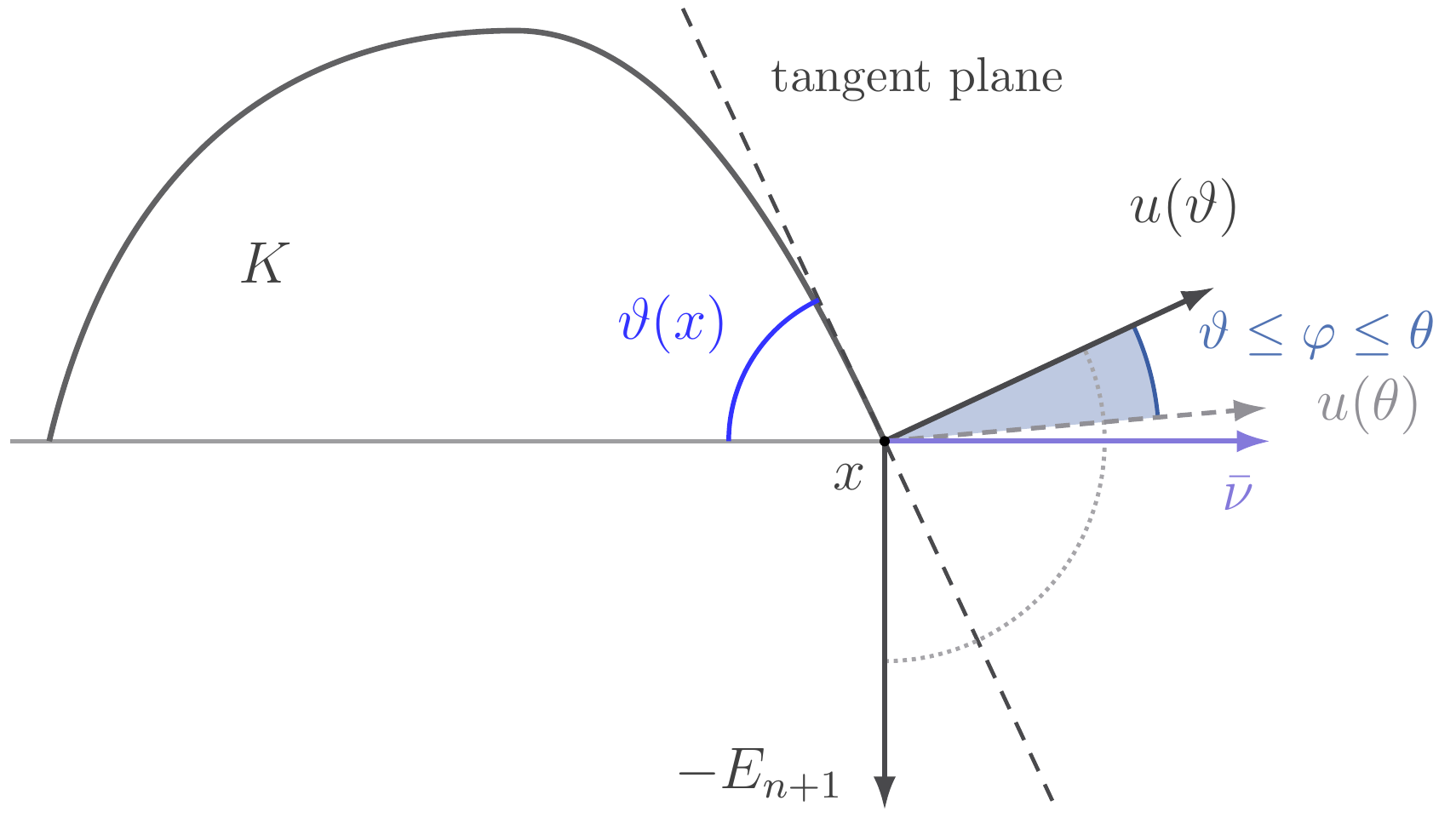}  \caption{Contact normal sector at $x\in\Gamma$ with contact angle loss: $\vartheta(x)<\t$}
    \label{figure-contact normal-sector}  \end{figure}\end{center}
    \vspace{-1cm}
For any Borel set $\beta\subset \Gamma$ and $\rho>0$, define the local parallel tube around $\beta$ by
\begin{eqnarray*}
    \mathcal T_\rho(\beta)\coloneqq \left\{Y(x,\varphi, t): ~ x\in \beta,  \vartheta(x)\leq\varphi<\t, 0<t\leq \rho\right\},
\end{eqnarray*}
where $Y$ is  given by 
\begin{eqnarray*}
 Y(x,\varphi,t)\coloneqq x+t(u(\varphi)-\cos\t E_{n+1})=x+t \big (\sin\varphi \bar \nu +(\cos\varphi-\cos\t) E_{n+1}\big).
\end{eqnarray*}
Let $\{e_a\}_{a=1}^{n-1}$ be a principal orthonormal frame on $\Gamma$. We use the convention that 
$D_{e_a}\bar\nu=\lambda_a e_a$ for $1\leq a \leq n-1$, so that $\lambda_a \geq 0$.
We have 
\begin{eqnarray*}
    D_{e_a} Y=(1+t\sin\varphi \lambda_a)e_a, \qquad 1\leq a\leq n-1,
\end{eqnarray*}and
\begin{eqnarray*}
  \partial_\varphi Y\coloneqq  t(\cos\varphi  \bar\nu-\sin\varphi E_{n+1}), \quad    \partial_t Y= \sin\varphi \bar \nu+(\cos\varphi-\cos\t) E_{n+1}.
\end{eqnarray*} In the ordered orthonormal basis $\{\bar \nu, E_{n+1}\}$, these two terms satisfy
\begin{eqnarray*}
    \det \begin{pmatrix}
t\cos\varphi & \sin\varphi \\
-t\sin\varphi & \cos\varphi-\cos\t
\end{pmatrix}=t(1-\cos\t \cos\varphi).
\end{eqnarray*}Hence  the Jacobian of $Y$ along the orthonormal basis $\{e_1,\ldots,e_{n-1}, \bar \nu, E_{n+1}\}$ equals
\begin{eqnarray}
 J_{n+1}Y(x,\varphi,t) &=&t(1-\cos\t\cos\varphi)
 \prod_{a=1}^{n-1}(1+t\sin\varphi\lambda_a)  \notag
 \\&=& (1-\cos\t\cos\varphi)\sum_{j=0}^{n-1} \binom{n-1}{j} t^{j+1} \sin^j\varphi H_j^\Gamma(\lambda). \label{eq-edge-tube-Jacobian}
\end{eqnarray}Lemma \ref{lem:capillary-gauge-projection} implies that $Y$ is injective on this
parameter domain. Hence, applying the area formula \cite[Theorem 3.2.22]{Fed} and using \eqref{eq-edge-tube-Jacobian}, we conclude 
\begin{align}
&    \mathcal{L}^{n+1}(\mathcal T_\rho(\beta))= \int_\beta\int_{\vartheta(x)}^\t\int_0^\rho
 J_{n+1}Y(x,\varphi,t)dtd\varphi
 d\mathcal H^{n-1}(x)  \notag
    \\&= \sum_{j=0}^{n-1}\frac{1}{j+2} \binom{n-1}{j} \rho^{j+2} \int_\beta H_j^\Gamma(x) \int_{\vartheta(x)}^\t (1-\cos\t \cos\varphi) \sin^j\varphi d\varphi  d \mathcal H^{n-1}(x) \notag 
    \\&=\sum_{k=1}^{n} \frac 1 {k+1}\binom{n-1}{k-1} \rho^{k+1}\int_\beta H_{k-1}^\Gamma(x)\int_{\vartheta(x)}^\t (1-\cos\t \cos\varphi) \sin^{k-1}\varphi d\varphi d \mathcal H^{n-1}(x). \label{eqn:volume-T-beta-rho}
\end{align}
On the other hand, since \begin{eqnarray*} 
    \mathcal T_\rho (\beta)= M_\rho^c(K, \beta \times \mathbb{S}^n),
\end{eqnarray*} 
we deduce from \eqref{eq-local-steiner-formula}
\begin{eqnarray}\label{eqn:polynomial-2}
     \mathcal{L}^{n+1}(\mathcal T_\rho(\beta))=\rho C_{n,\t}(K,\beta)+\sum_{k=1}^n \frac 1 {k+1}\binom{n}{k} \rho^{k+1} C_{n-k,\t}(K,\beta).
\end{eqnarray}
Since the two polynomial identities \eqref{eqn:volume-T-beta-rho} and \eqref{eqn:polynomial-2} hold for every $\rho>0$, comparison
of their coefficients proves the assertion \eqref{eq-edge-defect-density}.
\end{proof}
\begin{rem}\label{rem-naive-curvature-counterexample}
We give here an explicit example of a family of smooth capillary convex bodies which converges in Hausdorff distance to a set $K \in \mathcal{H}_\t$ with contact angle strictly smaller than $\t$.
Let us fix
$R>0$ and $0<\vartheta<\t<\pi$, and consider
\begin{eqnarray*} 
 K=\overline{B_R(-R\cos\vartheta E_{n+1})}
   \cap\overline{\mathbb R^{n+1}_+}.
\end{eqnarray*}
Its free boundary $\partial_f K$ is a spherical cap of radius $R$ with
contact angle $\vartheta$.  We show that $K \in \mathcal{H}_\t$ by constructing a sequence of smooth, strictly convex approximations with contact angle exactly $\t$. Let \begin{eqnarray*} u=\sin\varphi \omega+\cos\varphi E_{n+1}, \qquad 0\leq\varphi\leq\t, \qquad \omega\in\mathbb{S}^{n-1}\subset E_{n+1}^{\perp}. \end{eqnarray*} 
The restriction of the support function of $K$ to $\Omega_\t$ is a rotationally symmetric function, given by \begin{eqnarray*} h_0(\varphi)= \begin{cases} R(1-\cos\vartheta\cos\varphi), &0\leq\varphi\leq\vartheta,\\[2mm] R\sin\vartheta\sin\varphi, &\vartheta\leq\varphi\leq\theta. \end{cases} \end{eqnarray*} This function belongs to the class $C^1$ and satisfies $h_0''+h_0=R\chi_{[0,\vartheta]}$ almost everywhere. 
Choose smooth nonincreasing functions $q_\varepsilon$ on
$[0,\t]$ such that
\begin{eqnarray*}
 0<q_\varepsilon\leq R,\qquad
 q_\varepsilon\equiv R
       \qquad\text{on }[0,\vartheta/2],\qquad
 q_\varepsilon\to 
 R\chi_{[0,\vartheta]}
       \quad\text{in }L^1(0,\t) \quad \text{ as } \varepsilon \downarrow 0.
\end{eqnarray*}
Define
\begin{eqnarray*}
 h_\varepsilon(\varphi)
   \coloneqq  \cos\varphi \int_0^\t q_\varepsilon(s)\sin s ds
     +\int_0^\varphi q_\varepsilon(s)\sin(\varphi-s) ds.
\end{eqnarray*}
It satisfies
\begin{eqnarray*}
 h_\varepsilon''+h_\varepsilon=q_\varepsilon>0,
 \qquad  h_\varepsilon'(\t) =\cot\t h_\varepsilon(\t).
\end{eqnarray*}
The inverse Gauss map parametrization yields 
\begin{eqnarray*}
 X_\varepsilon =h_\varepsilon u+\bar \n  h_\varepsilon =\rho_\varepsilon(\varphi)\omega +z_\varepsilon(\varphi)E_{n+1},
\end{eqnarray*}
where
\begin{eqnarray*}
 \rho_\varepsilon(\varphi)
   \coloneqq\int_0^\varphi q_\varepsilon(s)\cos s ds,
 \qquad
 z_\varepsilon(\varphi)
   \coloneqq \int_\varphi^\t q_\varepsilon(s)\sin s ds.
\end{eqnarray*}
Due to $q_\varepsilon'\leq0$, integration by parts implies that
\begin{eqnarray*}
 \rho_\varepsilon(\varphi)
   =q_\varepsilon(\varphi)\sin\varphi
      -\int_0^\varphi q_\varepsilon'(s)\sin s ds
   >0
 \qquad (0<\varphi\leq\t).
\end{eqnarray*}
As a result, the principal curvature radii are $q_\varepsilon$ in the meridional direction and 
$\rho_\varepsilon/\sin\varphi$ in the $n-1$ angular directions,
and they are positive. Near $\varphi=0$, the surface is a portion of a sphere of radius $R$; consequently, it is smooth at the pole. Furthermore, for $0<\varphi<\theta$, we have $z_\varepsilon(\theta)=0$ and $z_\varepsilon'=-q_\varepsilon\sin\varphi<0$. Expressing $\rho_\varepsilon$ as a function $r_\varepsilon$ of the height $z_\varepsilon$, we obtain \begin{eqnarray*} r_\varepsilon''(z_\varepsilon(\varphi)) =-\frac{1}{q_\varepsilon(\varphi)\sin^3\varphi}<0. \end{eqnarray*} Thus, the surface, together with its planar base, encloses a convex body $K_\varepsilon$. Its free boundary is smooth and strictly convex; at the contact edge, the vertical component of its unit outward normal vector is $\cos\theta$. It follows that $K_\varepsilon\in\mathcal K_\theta$. The $L^1$ convergence of $q_\varepsilon$ implies that $X_\varepsilon$ converges uniformly to \begin{eqnarray*} X_0(\varphi,\omega)= \begin{cases} R\sin\varphi \omega +R(\cos\varphi-\cos\vartheta)E_{n+1}, &0\leq\varphi\leq\vartheta,\\[2mm] R\sin\vartheta \omega, &\vartheta\leq\varphi\leq\theta. \end{cases} \end{eqnarray*} The image of $X_0$ is precisely a closed spherical cap, with the interval $[\vartheta,\theta]$ collapsing into the contact edge. Since $K_\varepsilon$ and $K$ are the convex hulls of the aforementioned parameterized surfaces, $K_\varepsilon$ converges to $K$ in the sense of the Hausdorff distance. This proves that $K\in\mathcal H_\theta$. 

The example shows that the contact edge contribution in \eqref{eq-edge-defect-density}
is essential for keeping track of the prescribed contact angle in the
weak curvature measure formulation. To see this, let us define the truncated measure by considering only the restrictions on the free boundary: \begin{eqnarray*} C^{\mathrm{free}}_{n-j,\t}(K,\cdot) \coloneqq C_{n-j,\t}(K,\cdot)\llcorner\partial_f K, \qquad 0\leq j\leq n. \end{eqnarray*}
Since $H_k=R^{-k}$ on the free spherical boundary, these
measures satisfy  
\begin{eqnarray*}
 C^{\mathrm{free}}_{n-k,\t}(K,\cdot)
   =R^{-k}C^{\mathrm{free}}_{n,\t}(K,\cdot),
 \qquad 1\leq k\leq n.
\end{eqnarray*}
If $C^{\mathrm{free}}_{n-k,\t}(K,\cdot)$ is replaced by the full measure $C_{n-k,\t}(K,\cdot)$, this is the identity which characterizes the full spherical caps 
$\widehat{\C_{r,\t}}$  with angle $\t$ among all capillary bodies, according to our Theorem \ref{thm2} which we will prove in the following. Here, however, $K$ is a spherical cap with angle $\vartheta$, rather than $\t$.
In fact, we can check that the same equality does not hold for the full measures.
Indeed, the contact edge $\Gamma=\partial_P D_K$ is a round
$(n-1)$-sphere of radius $R\sin\vartheta$. Then 
\eqref{eq-edge-defect-density} provides 
\begin{eqnarray*}
 C_{n-k,\t}(K,\Gamma)=
   \frac{k \mathcal H^{n-1}(\Gamma)}
        {n(R\sin\vartheta)^{k-1}}
   \int_\vartheta^\t
       (1-\cos\t\cos\varphi)
       \sin^{k-1}\varphi d\varphi
   >0,\qquad 
 C_{n,\t}(K,\Gamma)=0.
\end{eqnarray*}
Hence
$$C_{n-k,\t}(K,\cdot)
 \neq R^{-k}C_{n,\t}(K,\cdot).$$
The error would therefore be to interpret the truncated
identity as an identity for the full curvature measures:
by discarding the contact edge contribution, we lose information
about the prescribed contact angle.
\end{rem}

\subsection{Mixed volumes and weak Minkowski formula} \label{subsec3.3-mixed-volume} 

The Steiner formula allows us to identify the total capillary curvature masses with classical mixed volumes, see subsection \ref{subsec-geometric-functionals}. In fact, by comparing identity \eqref{eq-global-capillary-steiner} with the formula which defines the mixed volumes in the standard theory of convex bodies in full space, see \cite[Theorem 5.1.7]{Sch}, we obtain
\begin{eqnarray}\label{eq-curvature-total-mixed volume}
 C_{r,\t}(K)
 =(n+1)V(K[r],\widehat{\C_\t}[n+1-r])
 =(n+1)\cV_{n+1-r,\t}(K), \quad 0\leq r\leq n+1. 
\end{eqnarray}

Therefore, we can apply the classical Minkowski's first inequalities for convex bodies (cf. \cite[Theorem 7.2.1 or Corollary 7.6.11]{Sch}) to obtain
\begin{eqnarray}\label{eq-capillary-Minkowski-first}
 \cV_{1,\t}(K)^{n+1}=V(K[n],\widehat{\C_\t})^{n+1}
 \geq \mathcal L^{n+1}(K)^n\mathcal L^{n+1}(\wh{\C_\t}),
\end{eqnarray}
with equality if and only if $K$ and $\widehat{\C_\t}$ are homothetic.

More generally, for $\theta\in(0,\pi)$, the Alexandrov--Fenchel inequalities, see formula (7.63) in \cite{Sch}, give
\begin{eqnarray}\label{af ineq-three}
 \cV_{j,\t}(K)^{ k-i}
 \geq \cV_{i,\t}(K)^{ k-j}
 \cV_{k,\t}(K)^{ j-i},
 \qquad 0\leq i<j<k\leq n+1.
\end{eqnarray}
In particular
\begin{eqnarray}\label{af ineq-three2}
 \cV_{j,\t}(K)^2
 \geq\cV_{j-1,\t}(K)\cV_{j+1,\t}(K),
 \qquad 1\leq j\leq n.
\end{eqnarray}
In addition, choosing $k=n+1$ in \eqref{af ineq-three} and recalling that $\cV_{n+1,\t}(K)=|\widehat{\C_\t}|=:\btheta$, we obtain
\begin{eqnarray}\label{af ineq-k-l}
 \frac{\cV_{k,\t}(K)}{\btheta}
 \geq
 \left(\frac{\cV_{l,\t}(K)}{\btheta}\right)^{
 \frac{n+1-k}{n+1-l}},
 \qquad 0\leq l<k\leq n.
\end{eqnarray}
For $l=0$, the equality case in \eqref{af ineq-k-l} can be reduced to the corresponding one in
\eqref{eq-capillary-Minkowski-first}. Indeed, set
$a_j\coloneqq \log\mathcal V_{j,\t}(K)$. Inequalities
\eqref{af ineq-three2} imply that $(a_j)_{j=0}^{n+1}$ is a concave sequence.
Equality in \eqref{af ineq-k-l} for $l=0$ and $1\le k\le n$
means that $a_k$ lies on the chord joining $a_0$ and $a_{n+1}$.
Concavity forces every $a_j$ to lie on this chord. In particular,
\begin{eqnarray*}
 \mathcal V_{1,\t}(K)^{n+1}
 =\mathcal L^{n+1}(K)^n \mathcal L^{n+1}(\widehat{\mathcal C_\t}).
\end{eqnarray*}
The equality case of Minkowski's first inequality \eqref{eq-capillary-Minkowski-first} implies that
$K$ is homothetic to $\widehat{\mathcal C_\t}$. Their lowest supporting hyperplanes are both $P=\p\RR^{n+1}_+$, so the translation is horizontal.  This recovers the equality statement
in the smooth case of \cite[Theorem 1.2]{MWWX} and, importantly, applies without a smoothness
assumption to every $K\in\mathcal H_\t$.

We next establish the weak capillary Minkowski formulas for $K\in \mathcal H_\t$, which generalize the ones for smooth capillary hypersurfaces \cite[Proposition 2.6]{WWX22}. We recall that we denote by $C_{r,\t}(K)$ the capillary curvature measures, see \eqref{eq:defn-capillary-curvature measure}--\eqref{eq-C-n-plus-one}, and by $s_K$ the capillary support function, defined by \eqref{eq:defn-general-support function}.
\begin{prop}
Let $K\in\mathcal H_\t$ and $0\leq r\leq n$, then 
\begin{eqnarray}\label{eq-weak-capillary-minkowski}
 C_{r+1,\t}(K) =\int_{\operatorname{Nor}(K)\cap\mathcal A_\t} s_K(x,u) d\Theta_{r,\t}(K,x,u).
\end{eqnarray}
In particular,
\begin{eqnarray*}
    C_{n+1,\t}(K)=(n+1)\mathcal L^{n+1}(K). 
\end{eqnarray*}
\end{prop}

\begin{proof}
\noindent\textbf{Step 1}.
Assume that $K\in \mathcal K_\t$, namely, $\S\coloneqq  \partial K\cap \mathbb{R}^{n+1}_+$ is a smooth capillary hypersurface with contact angle $\t$. For $0\leq r<n$, applying the capillary
Minkowski formula \cite[Proposition 2.6]{WWX22} provides 
\begin{eqnarray*}
 \int_\S\langle x,\nu\rangle H_{n-r}dA
 =\int_\S\g_\t(\nu)H_{n-(r+1)}dA.
\end{eqnarray*}
Together with Proposition \ref{prop-smooth-capillary-curvature measures}, this is exactly
\eqref{eq-weak-capillary-minkowski}.  

For $r=n$, it is the divergence identity
\begin{eqnarray*}
 (n+1)\mathcal L^{n+1}(K)=\int_\S\langle x,\nu\rangle dA. 
\end{eqnarray*}

\noindent\textbf{Step 2}.
For arbitrary $K\in\mathcal H_\t$, by Lemma \ref{lem-relaxed-capillary-class}, we can approximate it by a sequence of $K_j\in \mathcal K_\t$ such that $K_j, K\subset \overline {B_R(0)}  $ for some sufficiently large $R>0$ and  $K_j\to K$ in the Hausdorff sense. Let $\chi\in C_c(\mathbb{R}^{n+1})$ such that $\chi\equiv 1$ on a compact neighborhood region containing $K$ and $K_j$, define
\begin{eqnarray*}
    f(x,u)\coloneqq  \chi (x) \frac{\langle x,u\rangle }{\g_\t(u)} , \qquad (x,u)\in \RR^{n+1}\times \Sph^n,
\end{eqnarray*} which is a compactly supported, continuous function because $\g_\t\geq1-|\cos\t|>0$. Then property \eqref{eq-capillary-support-weak-convergence} implies
\begin{eqnarray*}
    \int f d\Theta_{r,\t}(K_j, \cdot) \to \int f d \Theta_{r,\t}(K,\cdot ),~~\text{ as }\quad j\to +\infty.
\end{eqnarray*}From $K_j\in \cK_\t$, by \textbf{Step 1}, we have
\begin{eqnarray*}
    C_{r+1,\t}(K_j)
 =\int_{\operatorname{Nor}(K_j)\cap\mathcal A_\t} f d\Theta_{r,\t} (K_j, \cdot).
\end{eqnarray*}The same cutoff function equals one on the supports of all the position measures, so weak convergence also yields convergence of their total masses. Together with property \eqref{eq-capillary-curvature-weak-convergence}, this yields precisely \eqref{eq-weak-capillary-minkowski} if $r<n$.

For $r=n$, the same conclusion follows from volume continuity, since 
\begin{eqnarray*}
    C_{n+1,\t}(K_j)=(n+1)\mathcal L^{n+1}(K_j) \to (n+1)\mathcal L^{n+1}(K) =C_{n+1,\t}(K) \qquad \text{ as } ~ j \to+\infty. 
\end{eqnarray*}
\end{proof}
In the context of rigidity arguments, it is necessary to distinguish between the Alexandrov curvature density on the regular free boundary and the curvature concentrated on singular points and contact edges.  The following regular-singular decomposition provides this distinction. It is the tagged convex analogue of the decomposition discussed in \cite[Remark 6.5]{HS2022}; the assumption of convexity ensures that each term in the decomposition is non-negative.

Denote by
$\partial_f^{ 2}K$ the set of points of the free boundary part $\partial_fK$ at which $\partial K$ is
twice differentiable in the Alexandrov sense.  It has full
$\mathcal H^n$-measure in $\partial_fK$. Denote 
\begin{eqnarray*} 
 \mathcal N_0(K)\coloneqq \{(x,u)\in\operatorname{Nor}(K)\cap\mathcal A_\t: ~
 \k _i(x,u)<+\infty\text{ for every }i\}.
\end{eqnarray*}

\begin{lem}\label{lem-capillary-regular-singular}
For $0\leq r\leq n$, there is a positive measure
$C_{r,\t}^{\rm s}(K,\cdot)$ singular with respect to
$C_{n,\t}(K,\cdot)$ such that
\begin{eqnarray}\label{eq-regular-singular-decomposition}
 C_{r,\t}(K,\cdot)
 =H_{n-r} C_{n,\t}(K,\cdot)
 +C_{r,\t}^{\rm s}(K,\cdot).
\end{eqnarray}
On $\partial_f^{ 2}K$,
\begin{eqnarray}\label{eq-top-capillary-measure}
 dC_{n,\t}=\g_\t(\nu) d\mathcal H^n,
\end{eqnarray}
and $H_{n-r}$ is the normalized $(n-r)$-th symmetric polynomial function of the Alexandrov
principal curvatures.
\end{lem}

\begin{proof}
Denote 
\begin{eqnarray*}
M\coloneqq \operatorname{Nor}(K)\cap\mathcal A_\t,\qquad
\mathcal S\coloneqq M\setminus\mathcal N_0(K),
\end{eqnarray*}
and suppress \(K\) in the notation for the measures. All normal bundle
identities below are understood \(\mathcal H^n\)-almost everywhere;
the exceptional null set contributes no mass to any
\(\Theta_{r,\t}\).

At almost every \((x,u)\in M\), the approximate tangent space has the
orthonormal basis $\{V_i\}$ given in \eqref{eq-normal-tangent-basis}.
Then the projection $\pi_x$ given by \eqref{eqn:defn-projection-pi} satisfies
\begin{eqnarray*}
D\pi_x(V_i)=\frac{e_i}{\sqrt{1+\k _i^2}}, \qquad 1\leq i\leq n,
\end{eqnarray*}
and the tangential Jacobian of the position projection is
\begin{eqnarray}\label{eqn:J-n-projection-pi}
J_n\pi_x
=
\prod_{i=1}^n(1+\k _i^2)^{-1/2}
=\psi.
\end{eqnarray}
On \(\mathcal S\), at least one generalized principal curvature is
infinite, hence \(\psi=0\). Since
\(d\Theta_{n,\t}=\g_\t\psi d\mathcal H^n\llcorner M\),
we obtain
\begin{eqnarray}\label{eq-top-support-no-singular-fibre}
\Theta_{n,\t}(\mathcal S)=0.
\end{eqnarray}

For convex bodies, finite generalized principal curvatures correspond
to Alexandrov normal boundary points, see \cite[Lemma 3.1]{Hug1998}
and the discussion in \cite[Section 5.2 and Remark 6.5]{HS2022}.
The selected contact pairs project onto $\partial_P D_K$, which has
$\mathcal H^n$-measure zero. Since $J_n\pi_x=\psi>0$ on $\mathcal N_0(K)$, the area formula implies that the finite-curvature portion of these contact pairs has $\mathcal H^n$-measure zero.
Consequently, up to an $\mathcal H^n$-null set,
\begin{eqnarray*}
 \mathcal N_0(K)=\left\{ (x,\nu(x)): \quad x\in\partial_f^2K \right\}.
\end{eqnarray*}
On these pairs, the generalized principal curvatures coincide with the Alexandrov principal curvatures at \(x\), and the bounded product defined in \eqref{eq-generalized-Hj-density} coincides with the standard expression
\begin{eqnarray*}
[\psi H_{n-r}]=\psi H_{n-r}.
\end{eqnarray*}
Here and below, \(H_{n-r}\) denotes the corresponding function on \(\partial_f^{ 2}K\),
extended measurably outside \(\partial_f^{ 2}K\). Thus
\begin{eqnarray*} 
\Theta_{r,\t}\llcorner\mathcal N_0(K)
=
(H_{n-r}\circ\pi_x)
\left(\Theta_{n,\t}\llcorner\mathcal N_0(K)\right).
\end{eqnarray*}
More explicitly, the weighted area formula for \(\pi_x\llcorner\mathcal N_0(K)\), whose multiplicity is one on the
normal graph, ensures that for any Borel set
\(\beta\subset\mathbb R^{n+1}\) 
\begin{align*}
&\left[(\pi_x)_\#
  (\Theta_{r,\t}\llcorner\mathcal N_0(K))\right](\beta)=
\int_{\mathcal N_0(K)\cap\pi_x^{-1}(\beta)}
\g_\t(u)H_{n-r}(\k (x,u))
J_n\pi_x d\mathcal H^n(x,u)\\
&\quad=
\int_{\beta \cap \partial_f^{ 2}K}
\g_\t(\nu(x))H_{n-r}(x) d\mathcal H^n(x).
\end{align*}
Taking \(r=n\) and using
\eqref{eq-top-support-no-singular-fibre}, we obtain
\begin{eqnarray*}
C_{n,\t}(\beta)
=
\int_{\beta\cap \partial_f^{ 2}K}\g_\t(\nu(x)) d\mathcal H^n(x).
\end{eqnarray*}
This proves \eqref{eq-top-capillary-measure} and shows that
\(C_{n,\t}\) is supported on \(\partial_f^{ 2}K\) and is absolutely continuous with
respect to \(\mathcal H^n\). Consequently,
\begin{eqnarray}\label{eq:regular}
(\pi_x)_\#
\left(\Theta_{r,\t}\llcorner\mathcal N_0(K)\right)
=
H_{n-r} C_{n,\t}.
\end{eqnarray}

It remains to identify the singular part. Applying the area formula
to \(\pi_x\llcorner\mathcal S\) and using
\eqref{eqn:J-n-projection-pi}, we find
\begin{eqnarray*}
0=\int_{\mathcal S}J_n\pi_x d\mathcal H^n=\int_{\mathbb R^{n+1}}
\#\left\{\mathcal S\cap\pi_x^{-1}(\{x\})\right\}
 d\mathcal H^n(x).
\end{eqnarray*}
For each \(x\in\pi_x(\mathcal S)\), the fiber \(\mathcal S\cap\pi_x^{-1}(\{x\})\) is non-empty, and thus its multiplicity is at least 1. It follows that \begin{eqnarray*} \mathcal H^n\left(\pi_x(\mathcal S)\right)=0. \end{eqnarray*} Choose a Borel set \(Z\) containing \(\pi_x(\mathcal S)\) such that \(\mathcal H^n(Z)=0\), and define \begin{eqnarray*} C_{r,\t}^{\rm s} \coloneqq (\pi_x)_\# \left(\Theta_{r,\t}\llcorner\mathcal S\right). \end{eqnarray*} This is a finite, non-negative measure, since \(\g_\t>0\) and each density \([\psi H_{n-r}]\) is non-negative. Furthermore, \begin{eqnarray*} C_{r,\t}^{\rm s}(\mathbb R^{n+1}\setminus Z)=\Theta_{r,\t}\left(\mathcal S\cap\pi_x^{-1}(\mathbb R^{n+1}\setminus Z)\right)=0, \end{eqnarray*} while the absolute continuity established earlier implies that \(C_{n,\t}(Z)=0\). Therefore, \begin{eqnarray*} C_{r,\t}^{\rm s}\perp C_{n,\t}. \end{eqnarray*} Finally, by decomposing \(\Theta_{r,\t}\) on \(M=\mathcal N_0(K)\cup\mathcal S\) and taking the push-forward via \(\pi_x\), we obtain \begin{eqnarray*} C_{r,\t}=(\pi_x)_\#\left(\Theta_{r,\t}\llcorner\mathcal N_0(K)\right)+(\pi_x)_\# \left(\Theta_{r,\t}\llcorner\mathcal S\right)=H_{n-r} C_{n,\t}+C_{r,\t}^{\rm s}, \end{eqnarray*} which is the assertion \eqref{eq-regular-singular-decomposition}. This completes the proof.
\end{proof}
\subsection{Nonsmooth capillary Heintze--Karcher inequality}\label{sec3.4-Heintze--Karcher}\ 

In this subsection we prove a Heintze-–Karcher inequality for bodies $K \in {\mathcal H}_\t$. Apart from its independent interest, it provides a volume estimate which, combined with the weak Minkowski formulas \eqref{eq-weak-capillary-minkowski}, will be the basis for proving the rigidity result of Theorem \ref{thm2} in the next subsection.

As in the smooth case \cite[Section 3, Eq. (33)]{JWXZ}, the idea is to cover the interior of the set by segments issuing from the free boundary in the inward capillary direction, and to estimate the volume of the covered region by the area formula. In the next lemma we extend this construction, in an almost everywhere sense, to sets $K \in \mathcal{H}_\t$, by defining a covering map on the normal bundle. 
Notably, no injectivity condition is required here.
To define our covering, we employ a convex extension of our set $K$, see \eqref{eqn:convex-extension-defn}, and study interior tangent spheres at Alexandrov regular points, showing that the first contact point along each ray always lies on the free boundary. A Lipschitz stratification allows us to exclude irregular contact points and focal endpoints. We recall that integral formulas of a similar type on the normal bundle can be found in \cite[Corollary 3.18 and Theorem 5.15]{HS2022}.
 
\begin{lem}\label{lem-one sided-first-contact-covering}Let $K\in\mathcal H_\t$. For $(x,u)\in\mathcal N_0(K)$, let  $\kappa_{\max}(x,u)\coloneqq\max_i\kappa_i(x,u)$. We define 
\begin{eqnarray*}
 \mathcal Z_K\coloneqq \left\{(x,u,t): \quad (x,u)\in\mathcal N_0(K), ~0<t<\k _{\max}(x,u)^{-1} \right\},
\end{eqnarray*}
with the convention that $1/0\coloneqq +\infty$,
and $\zeta: \mathcal Z_K \to \mathbb{R}^{n+1}$ by
\begin{eqnarray*}
\zeta(x,u,t)\coloneqq x-t(u-\cos\t E_{n+1}).
\end{eqnarray*}
Then
\begin{eqnarray}\label{eq-one sided-covering}
 \mathcal L^{n+1}\big(\operatorname{int}K\setminus  \zeta(\mathcal Z_K)\big)=0.
\end{eqnarray}
At $\mathcal H^{n+1}$-almost every point of $\mathcal Z_K$ the tangential Jacobian is
\begin{eqnarray}\label{eq-inward-normal-Jacobian}
 J_{n+1}\zeta(x,u,t) =\g_\t(u)\prod_{i=1}^n \frac{1-t\k _i(x,u)}{\sqrt{1+\k _i(x,u)^2}}.
\end{eqnarray}
\end{lem}

\begin{proof}
We introduce the closed convex extension
\begin{eqnarray}\label{eqn:convex-extension-defn}
 \wt  K_\t=\bigcap_{u\in \O_\t }\left\{z\in\mathbb R^{n+1}:\langle z,u\rangle\le h_K(u) \right\}.
\end{eqnarray}
By \eqref{eq-capillary-support-representation},
$K=\wt  K_\t\cap\overline{\mathbb R^{n+1}_+}$.
For $y\in\operatorname{int}K$, denote
\begin{eqnarray}\label{eqn:capillary-inner-radius-function}
 \rho_K(y)=\min_{u\in \O_\t } \frac{h_K(u)-\langle y,u\rangle}{\g_\t(u)}.
\end{eqnarray}
The minimum is attained, since $\O_\t $ is compact and
$\g_\t\ge 1-|\cos\t|>0$. Moreover, $\rho_K(y)>0$ and
\begin{eqnarray*}
 y+sW_\t\subset\wt  K_\t  \quad\Longleftrightarrow\quad 0\le s\le\rho_K(y).
\end{eqnarray*}
Since $E_{n+1}\in \O_\t $, there is a finite constant $M$ such that
\begin{eqnarray*}
 0<\rho_K(y) \le\frac{h_K(E_{n+1})-y_{n+1}}{1-\cos\t}<M,~~~~ y\in \operatorname{int}K.
\end{eqnarray*}

Fix a minimizing direction $u$ of \eqref{eqn:capillary-inner-radius-function}, let $t=\rho_K(y)$, and define \begin{eqnarray*}
x=y+t(u-\cos\t E_{n+1}). \end{eqnarray*} For $v\in \O_\t$, from $\<u,v\>\leq |u||v|=1$,  we have \begin{eqnarray*} \langle x,v\rangle =\<y,v\>+t (\<u,v\>-\cos\theta v_{n+1}) \le\langle y,v\rangle+t\g_\t(v)\le h_K(v), \end{eqnarray*} with equality holding when $v=u$. Furthermore, from $u\in \O_\t$, $$x_{n+1}=y_{n+1}+t(u_{n+1}-\cos\t)\geq y_{n+1}>0.$$ Thus, $x\in\partial_fK$, and \begin{eqnarray*} \overline B_t(x-tu)=y+tW_\t\subset\wt K_\t. \end{eqnarray*} This inscribed ball implies that $u$ is the unique unit outward normal vector to $\wt K_\t$ at $x$: if $v$ were another unit outward normal vector to $\wt K_\t$ at $x$, the supporting inequality for this ball would yield $t(1-\langle u,v\rangle)\le0$, which implies $v=u$. In the vicinity of $x$, the convex body $K$ coincides with $\wt K_\t$. 

Next, we exclude the exceptional boundary points as well as focal endpoints. Referring to the proof of Lemma \ref{lem-capillary-regular-singular}, we select a Borel set $G\subset\partial_f^2K$ such that it has full measure with respect to the $\mathcal H^n$ measure (i.e., $\mathcal H^n(\partial_fK \setminus G) = 0$), and such that on this set, the Alexandrov curvature coincides with the generalized curvature of the normal graph. For $m\ge 1$, let \begin{eqnarray*} A_m=\left\{x\in\partial_fK: N_K(x)=\{\nu(x)\},\quad \overline B_{1/m}\left(x-m^{-1}\nu(x)\right)\subset\wt K_\t\right\}. \end{eqnarray*} These sets can be viewed as Borel sets. The normal map on $A_m$ is $m$-Lipschitz continuous. In fact, by applying the supporting inequality—associated with an inscribed ball centered at $x$—at a point $z$, and then swapping the roles of $x$ and $z$, we obtain \begin{eqnarray*} \langle z-x,\nu(z)-\nu(x)\rangle\ge m^{-1}|\nu(z)-\nu(x)|^2, \qquad x,z\in A_m. \end{eqnarray*} Consequently, the mapping \begin{eqnarray*} F_m:A_m\times(0,M)\to \mathbb R^{n+1}, \qquad F_m(x,s)=x-s(\nu(x)-\cos\t E_{n+1}), \end{eqnarray*} is Lipschitz continuous. Since $\partial K$ is countably $n$-rectifiable, it follows from Fubini's theorem (applied in local boundary coordinates) that \begin{eqnarray*} \mathcal H^{n+1}\left((A_m\setminus G)\times(0,M)\right)=0. \end{eqnarray*} Thus, the image of this set under the Lipschitz mapping is an $\mathcal L^{n+1}$-null set. Every first contact above must necessarily belong to some $A_m$; this is because, for $1/m\le t$, the inclusion $\overline B_{1/m}(x-m^{-1}u)\subset\overline B_t(x-tu)$ always holds. It follows that, excluding a set of measure zero, any point of contact must belong to $G$. 

At such a point of contact, by comparing the set with a tangent sphere, we see that for each $i$, $\kappa_i(x) \le t^{-1}$. Consequently, $t \le \kappa_{\max}(x)^{-1}$. For each $m$, we define the set \begin{eqnarray*} T_m = \left\{(x,s) \in (A_m \cap G) \times (0, M) : \kappa_{\max}(x) > 0, \quad s = \kappa_{\max}(x)^{-1}\right\}. \end{eqnarray*} By Fubini's theorem applied in local boundary coordinates, the $\mathcal{H}^{n+1}$-measure of this set is zero. Since $F_m$ is a Lipschitz mapping, $F_m(T_m)$ is also a set of measure zero. In both cases, the excluded image sets have $\mathcal{L}^{n+1}$-measure zero. After discarding the countable union of these null image sets, we obtain \begin{eqnarray*} (x, \nu(x)) \in \mathcal{N}_0(K), \qquad 0 < t < \kappa_{\max}(x)^{-1}, \qquad y = \zeta(x, \nu(x), t). \end{eqnarray*} This proves \eqref{eq-one sided-covering}. 

To compute the Jacobian determinant \eqref{eq-inward-normal-Jacobian}, we utilize the orthonormal tangent vectors $V_i$ of the normal bundle, as given in \eqref{eq-normal-tangent-basis}, along with the unit vector in the $t$-direction. The first $n$ image vectors are \begin{eqnarray*} \frac{1-t\kappa_i}{\sqrt{1+\kappa_i^2}}e_i, \qquad 1 \le i \le n, \end{eqnarray*} while the final vector is $-(u - \cos\theta E_{n+1})$. The absolute value of the normal component of this vector is $\gamma_\t(u)$. On $\mathcal{Z}_K$, all factors $1 - t\kappa_i$ are positive, which leads to \eqref{eq-inward-normal-Jacobian}. The mapping $\zeta$ is Lipschitz on each truncated set $\mathcal{Z}_K \cap \{t \le j\}$; the case $\kappa_{\max} = 0$ can also be handled by applying the area formula in conjunction with the monotone convergence theorem. This completes the proof.
\end{proof}

We can now state the capillary Heintze--Karcher inequality for a general non-smooth capillary convex body $K \in \mathcal{H}_\t$. As before, in the following statement we define $H_1 = n^{-1} \sum_i \kappa_i$ on $\partial_f^2 K$, and if $H_1 = 0$ we adopt the convention $H_1^{-1} = +\infty$.
\begin{thm} \label{thm-nonsmooth-capillary-HK}
Let $K \in \mathcal{H}_\t$. Then, \begin{eqnarray}\label{eq-nonsmooth-capillary-HK} \int_{\partial_f^{2}K} \frac{\gamma_\t(\nu)}{H_1} \, d\mathcal{H}^n \geq (n+1) \mathcal L^{n+1}(K). \end{eqnarray}  
Moreover, if the equality holds in \eqref{eq-nonsmooth-capillary-HK}, then
\begin{eqnarray}\label{eq-HK-equality-characterization}
 \k _1(x)=\cdots=\k _n(x)=H_1  >0  \qquad\text{for }C_{n,\t}\text{-almost every }x.
\end{eqnarray}
\end{thm}
\begin{proof}
Using \eqref{eq-one sided-covering} and \eqref{eq-inward-normal-Jacobian}, we derive 
\begin{eqnarray}
 \mathcal L^{n+1}(K) &\leq & \mathcal L^{n+1}\big(\zeta(\mathcal Z_K)\big) \leq \int_{ \mathcal Z_K} J_{n+1}\zeta
\notag  \\&=& \int_{\partial_f^{ 2}K}\g_\t(\nu)
 \int_0^{1/\k _{\max}(x)}
 \prod_{i=1}^n(1-t\k _i(x)) dt d\mathcal H^n(x).\label{eq-capillary-inner-covering-volume}
\end{eqnarray}
For $0\leq t\leq\k _{\max}^{-1}$ all factors are nonnegative, and the
arithmetic--geometric inequality implies 
\begin{eqnarray}\label{eqn:algebra-estimate}
 \prod_{i=1}^n(1-t\k _i)
 \leq \left(1-t H_1 \right)^n.
\end{eqnarray}
Since $\k _{\max}\geq H_1$, at every point with $H_1>0$, we derive 
\begin{eqnarray} \label{eqn:algebra-integral-estimate}
 \int_0^{1/\kappa_{\max}} \prod_{i=1}^n(1-t\kappa_i) dt \leq \int_0^{1/H_1}(1-tH_1)^n dt =\frac{1}{(n+1)H_1}.
\end{eqnarray}
At points with $H_1=0$, the same inequality holds in the
extended real sense with the convention that $H_1^{-1}=+\infty$.
Inserting \eqref{eqn:algebra-integral-estimate} into \eqref{eq-capillary-inner-covering-volume} yields \eqref{eq-nonsmooth-capillary-HK}. 

\medskip 
Assume that the equality holds in \eqref{eq-nonsmooth-capillary-HK}. Then the left hand side is finite.  The set
$\{H_1=0\}$ has $C_{n,\t}$-measure zero.  Since
$\g_\t>0$, equality in the two successive integral inequalities
forces equality in the arithmetic--geometric inequality for almost every
$t\in(0,\k _{\max}^{-1})$ at $C_{n,\t}$-almost every remaining point.
That interval has positive length, and the equality condition in the
arithmetic--geometric inequality yields 
$\k _1=\cdots=\k _n=H_1>0$.  This is
\eqref{eq-HK-equality-characterization}. Hence we complete the proof. 
\end{proof}
\begin{rem}
For $K\in\mathcal K_\t$, inequality
\eqref{eq-nonsmooth-capillary-HK} is the convex
case of \cite[Theorem 1.1]{JWXZ}. That theorem also applies to smooth embedded strictly mean-convex hypersurfaces whose contact angle is pointwise at most $\t$.

Indeed, the algebraic inequalities \eqref{eqn:algebra-estimate} and \eqref{eqn:algebra-integral-estimate} remain valid when $H_1>0$, even if some principal curvatures are negative. In the nonsmooth setting considered here, the proof of Lemma \ref{lem-one sided-first-contact-covering} uses convexity through the supporting half space representation and the Lipschitz control of the normal on sets admitting interior tangent balls of a fixed radius.
\end{rem}
 
\subsection{Proof of Theorem \ref*{thm2}}\ 

We now prove Theorem \ref{thm2}, which extends to capillary bodies the weak version of Alexandrov theorem 
due to Schneider \cite{Sch1979} and will enable a crucial step in our convergence analysis for the flow,
by allowing us to identify the weak limit of the flow as a spherical cap. We adapt to the capillary setting the proof by Kohlmann \cite{Koh98b}, thanks to Minkowski's first inequalities, the Minkowski formulas and the Heintze-Karcher inequality from the previous sections.

\begin{proof}[Proof of Theorem \ref{thm2}]
Hypothesis \eqref{curv-measure-const} implies that the singular part 
in the decomposition of $C_{n-k,\t}$ given by \eqref{eq-regular-singular-decomposition} is zero, while the density of the regular part satisfies
\begin{eqnarray}\label{eq-Hk-q-ae}
 H_k=\lambda=R^{-k}\qquad C_{n,\t}\text{-almost everywhere}.
\end{eqnarray}
At regular points of the free boundary, we deduce from \eqref{eq:regular} that $d\Theta_{n-k,\t}=H_k d\Theta_{n,\t}$.  The remaining part of $d\Theta_{n-k,\t}$
projects onto the singular measure in
\eqref{eq-regular-singular-decomposition}. Since that singular measure
vanishes and a positive measure has the same total mass as its 
push-forward, the remaining part of $d\Theta_{n-k,\t}$ vanishes as well. Hence the
position-measure equality lifts to the tagged normal bundle:
\begin{eqnarray*}
 \Theta_{n-k,\t}= \lambda \Theta_{n,\t}.
\end{eqnarray*}
The weak Minkowski formula \eqref{eq-weak-capillary-minkowski}, first with $r=n-k$ and then with $r=n$, yields
\begin{eqnarray*}
 C_{n-k+1,\t}(K)= \lambda (n+1)\mathcal L^{n+1}(K).
\end{eqnarray*}

The Newton--Maclaurin inequalities and positivity of the singular part of
$C_{n-k+1,\t}$ give
\begin{eqnarray*}
 \lambda (n+1)\mathcal L^{n+1}(K) =C_{n-k+1,\t}(K) \geq\int H_{k-1} dC_{n,\t} \geq  \lambda^{(k-1)/k} C_{n,\t}(K).
\end{eqnarray*}
Thus
\begin{eqnarray}\label{eq-rigidity-lower-volume}
 (n+1)\mathcal L^{n+1}(K)\geq R C_{n,\t}(K).
\end{eqnarray}
On the other hand, Theorem \ref{thm-nonsmooth-capillary-HK}, and $H_1\geq H_k^{1/k}$ imply
\begin{eqnarray}\label{eq-rigidity-upper-volume}
 (n+1)\mathcal L^{n+1}(K) \leq\int_{\partial^2_f K} H_1^{-1} dC_{n,\t} \leq R C_{n,\t}(K).
\end{eqnarray}
Therefore, all inequalities in \eqref{eq-rigidity-lower-volume} and 
\eqref{eq-rigidity-upper-volume} are equalities.  In particular, equality
holds in the Heintze--Karcher inequality.  Its equality consequence
\eqref{eq-HK-equality-characterization} (which is essential when $k=1$)
and \eqref{eq-Hk-q-ae} give
\begin{eqnarray}\label{eq-rigidity-umbilic-ae}
 (n+1)\mathcal L^{n+1}(K)=R C_{n,\t}(K), \qquad \k _1=\cdots=\k _n=R^{-1} \quad C_{n,\t}\text{-almost everywhere}.
\end{eqnarray}

To conclude the proof, we use  $C_{0,\t}(K)=(n+1)\mathcal L^{n+1}(\widehat{\mathcal C_\t})$ from \eqref{eq-curvature-total-mixed volume} and apply Lemma \ref{lem-capillary-regular-singular} with $r=0$.
\eqref{eq-rigidity-umbilic-ae} implies  
\begin{eqnarray*}
 (n+1)\mathcal L^{n+1}(\wh{\C_\t}) =C_{0,\t}(K) \geq\int H_n dC_{n,\t}=R^{-n} C_{n,\t}(K).
\end{eqnarray*}
Together with $(n+1)\mathcal L^{n+1}(K)=R C_{n,\t}(K)$, this yields
\begin{eqnarray*} 
 \mathcal L^{n+1}(K)\leq R^{n+1}\mathcal L^{n+1}(\wh{\C_\t}).
\end{eqnarray*}
Let us prove the reverse inequality. By \eqref{eq-curvature-total-mixed volume},
\eqref{eq-rigidity-umbilic-ae}, and the Minkowski first inequality
\eqref{eq-capillary-Minkowski-first}, we have 
\begin{eqnarray*}
 \left( \frac{C_{n,\t}(K)} {n+1}\right)^{n+1} =V( K[n],\widehat{\C_\t})^{n+1} \geq \mathcal L^{n+1}(K)^n\mathcal L^{n+1}(\wh{\C_\t}), 
\end{eqnarray*}
and hence 
\begin{eqnarray*}
 \mathcal L^{n+1}(K)\geq R^{n+1}\mathcal L^{n+1}(\wh{\C_\t}).
\end{eqnarray*}
Therefore, we have that equality holds throughout the above formulas.  The equality characterization in Minkowski's first inequality shows that $K$ and $\widehat{\C_\t}$ are homothetic, so
$K=p+a\widehat{\C_\t}$ for some $p\in\RR^{n+1}$ and $a>0$. By $\mathcal L^{n+1}(K)=R^{n+1}\mathcal L^{n+1}(\wh{\C_\t})$, we have $a=R$. Both bodies have $P$ as
their lowest supporting hyperplane; consequently $p_{n+1}=0$, i.e. $p\in P$. This proves \eqref{eq-rigidity-cap-conclusion} and hence Theorem \ref{thm2}.
\end{proof}
\begin{rem}
For a smooth embedded capillary hypersurface
with nonempty boundary and constant $k$-th mean curvature for some $1\le k\le n$, the capillary Alexandrov theorem implies that such a hypersurface must be a spherical cap; see \cite[Corollary 1.2]{JWXZ}. 
Hence Theorem \ref{thm2} extends this rigidity statement, within the convex class, to a capillary curvature measure identity on possibly nonsmooth bodies in $\mathcal H_\t$. 
\end{rem}

Kohlmann obtained the rigidity for nonnegative linear combinations
of Euclidean curvature measures \cite{Koh98b}, and Hug proved
the corresponding anisotropic result for convex bodies in \cite[Theorem 2.43]{Hug}. Under their respective mean convexity assumptions, Hug--Santilli \cite[Theorems 6.15 and 6.16]{HS2022} identify the interior as the union of the interiors of finitely many pairwise disjoint congruent Wulff shapes. Theorem 6.15 assumes proportionality on the normal bundle, whereas Theorem 6.16 assumes proportionality of the position marginals and additionally requires nonnegativity of the corresponding generalized curvature. The following theorem is a natural capillary counterpart of the convex linear combination results of Kohlmann and  Hug. It also extends our Theorem \ref{thm2} above. The proof uses the regular--singular decomposition in Lemma \ref{lem-capillary-regular-singular}, weak Minkowski formulas \eqref{eq-weak-capillary-minkowski}, capillary Heintze--Karcher inequality \eqref{eq-nonsmooth-capillary-HK}, and the equality case of Minkowski's
first inequality \eqref{eq-capillary-Minkowski-first}.

\begin{thm}\label{thm-capillary-linear-combination-rigidity}
Let $K\in\mathcal H_\t$ and let $a_1,\ldots,a_n\ge0$,
with at least one $a_k>0$. If
\begin{eqnarray}\label{eqn:linear-combinination-measure}
 C_{n,\t}(K,\cdot)=\sum_{k=1}^n a_k C_{n-k,\t}(K,\cdot),
\end{eqnarray}
then $$K=p+R\widehat{\mathcal C_\t}$$ for some $p\in \partial \mathbb{R}^{n+1}_+$,
where $R>0$ is the unique solution of
\begin{eqnarray*}
 \sum_{k=1}^n a_kR^{-k}=1.
\end{eqnarray*}
\end{thm}

\begin{proof}
Denote $$ d\mu\coloneqq dC_{n,\t}(K,\cdot).$$ By Lemma \ref{lem-capillary-regular-singular}, it follows from \eqref{eqn:linear-combinination-measure} that 
\begin{eqnarray}\label{eqn:linear-identity-h-k}
 \sum_{k=1}^n a_kH_k=1\quad\mu \text{-almost everywhere}, \qquad C_{n-k,\t}^{\mathrm s}=0\qquad \text{ whenever }a_k>0.
\end{eqnarray}
The normal graph argument in the proof of Theorem \ref{thm2}
therefore lifts the identity to
\begin{eqnarray*}
 \Theta_{n,\t} =\sum_{k=1}^n a_k\Theta_{n-k,\t}.
\end{eqnarray*}
Only indices with $a_k>0$ are involved; no assertion is needed
about the singular part of a term with zero coefficient.
Integrating the relative support function \eqref{eq:defn-general-support function} and using \eqref{eq-weak-capillary-minkowski}, we obtain 
\begin{eqnarray*}
 (n+1)\mathcal L^{n+1}(K)=\sum_{k=1}^n a_k C_{n-k+1,\t}(K).
\end{eqnarray*}
Let $q>0$ be the unique root of the monotone increasing function $$M(q)\coloneqq \sum\limits_{k=1}^n a_kq^k=1.$$
By \eqref{eqn:linear-identity-h-k} and Proposition \ref{prop-newton-macl}, we derive   
$$M(q)=1=\sum_{k=1}^n a_kH_k\le\sum_{k=1}^n  a_kH_1^k=M(H_1),$$ hence $$H_1\ge q.$$
In particular, $H_1^{-1}$ is $\mu$-integrable. Since
$H_1H_{k-1}\ge H_k$ for nonnegative principal curvatures, together with Theorem \ref{thm-nonsmooth-capillary-HK}, we derive 
\begin{eqnarray*}
 (n+1)\mathcal L^{n+1}(K)  \ge  \int  \sum_{k=1}^n a_k H_{k-1} d\mu\ge  \int \frac{\sum_{k=1}^n a_kH_k}{H_1} d\mu =\int H_1^{-1} d\mu \ge(n+1)\mathcal L^{n+1}(K).
\end{eqnarray*}
Thus, equality holds throughout the above line, and its equality consequence yields 
$\k _1=\cdots=\k _n=H_1>0$ almost everywhere. Thus $H_1=q$ almost everywhere. Denote $R\coloneqq q^{-1}$, we then have 
\begin{eqnarray}\label{eqn:volume-R-high-order-mass}
 (n+1)\mathcal L^{n+1}(K)=R C_{n,\t}(K),\qquad H_n=R^{-n}\qquad   \mu\text{-almost everywhere}.
\end{eqnarray}
Consequently,
\begin{eqnarray*}
 (n+1)\mathcal L^{n+1}(\widehat{\mathcal C_\t}) =C_{0,\t}(K) \ge R^{-n}C_{n,\t}(K),
\end{eqnarray*}
together with \eqref{eqn:volume-R-high-order-mass}, we derive $$\mathcal L^{n+1}(K)\le R^{n+1}\mathcal L^{n+1}(\widehat{\mathcal C_\t}).$$

On the other hand, Minkowski's first inequality \eqref{eq-capillary-Minkowski-first} says 
\begin{eqnarray*}
 \left(\frac{\mathcal L^{n+1}(K)}{R}\right)^{n+1}
 =V(K[n],\widehat{\mathcal C_\t})^{n+1}
 \ge \mathcal L^{n+1}(K)^n\mathcal L^{n+1}(\widehat{\mathcal C_\t}).
\end{eqnarray*}
Therefore, equality holds in Minkowski's first inequality \eqref{eq-capillary-Minkowski-first}. Hence
$K=p+R\widehat{\mathcal C_\t}$, and the same supporting hyperplane $\p\RR^{n+1}_+$ ensures that $p\in\p\RR^{n+1}_+$. This completes the proof. 
\end{proof}

\section{A priori estimates and long time existence}\label{sec4}

The remaining part of the paper is devoted to the analysis of the flow \eqref{flow-H_k}, with the contact angle restricted to the range  $\t\in(0,\pi/2)$. We first collect the evolution equations and boundary equations used in deriving the a priori estimates later. 
\subsection{Evolution equations and short time existence}\ 

Let $\S_t$ be a family of smooth, embedded hypersurfaces with capillary boundary in $\ol{ \mathbb{R}^{n+1}_+}$, given by the embeddings $X(\cdot,t): M\to \ol{ \mathbb{R}^{n+1}_+}$, which evolves by the general flow
\begin{eqnarray}\label{flow with normal and tangential}
\p_t X=\ff\nu+\T,
\end{eqnarray}  for some speed function $\ff$ and  tangential vector $\T\in T\S_t$. Similar to \cite[Section 2.1]{SW24}, our flow \eqref{flow-H_k}  can be written in the form \eqref{flow with normal and tangential}  by choosing 
 \begin{eqnarray*}
 && \ff=  \g_\t(\nu)  f, \\
 &&  \T =-f \cos \t E_{n+1}^T = f \cos \t   ( \<\nu,E_{n+1}\> \nu - E_{n+1} ), 
 \end{eqnarray*} where 
 \begin{eqnarray}\label{eqn:defn-f-phi-F}
     f\coloneqq  \phi-F= \phi-H_k^{\frac \a k},
 \end{eqnarray}
 and $E_{n+1}^T$ is the tangential projection of $E_{n+1}$ onto $T\S_t.$

From \eqref{co-normal}, \begin{eqnarray}\label{tangential T}
 \T |_{\p \S_t}=f \sin\t \cos\t \mu=\ff\cot\t \mu,
 \end{eqnarray} see, e.g., \cite[Section 2.5]{WWX22} for more details. 
 
Along the flow \eqref{flow with normal and tangential}, we have the following evolution equations for the induced metric $g_{ij}$, the unit outward normal $\nu$, the second fundamental form $(h_{ij})$, the Weingarten tensor  $\W\coloneqq  (h^i_j)$, the curvature function $F\coloneqq  F(\W)$ and $k$-th mean curvature $\s_k$ of the hypersurfaces $\S_t$; see \cite[Proposition 2.11]{WeX21} for a detailed proof. 
	
\begin{prop}[\cite{WeX21}]\label{basic evolution eqs}
Along the flow \eqref{flow with normal and tangential}, the following holds 
\begin{enumerate} [label=(\arabic*), leftmargin=*, labelindent=0pt]
\item $\p_t g_{ij}=2\ff h_{ij}+\n_i \T_j+\n_j\T_i$.
\item $\p_t\nu =-\n \ff+h(e_i,\T)e_i$.	
\item $\p_t h_{ij}=-\n^2_{ij} \ff +\ff h_{ik}h_{j}^k +\n_\T h_{ij}+h_{j}^k\n_i\T_k+h_{i}^k\n_j \T_k.$ 
\item   $\p_t h^i_j=-\n^i\n_j\ff-\ff h_j^kh^i_k+\n_\T h^i_j
 +h^i_k\n_j\T^k-h^k_j\n_k\T^i$.
\item  $\p_t F= -F^{j}_i\n^i\n_{j} \ff -\ff F^{j}_ih_{j}^kh^{i}_k+\n_\T F$, where $F^i_j\coloneqq  \frac{\p F}{\p h^j_i}$.
 
\item $\p_t \s_k=- \frac{\p \s_k}{\p h_i^j}\n^i\n_{j} \ff - \ff (\s_1\s_k-(k+1)\s_{k+1})+\n_\T \s_k$. 
\end{enumerate}
\end{prop}  
We introduce the linearized operator
along \eqref{flow-H_k} 
\begin{eqnarray*}
 \mathcal L\coloneqq\partial_t-A^{ij}\n_{ij},
\end{eqnarray*}
with coefficients $A^{ij}=\g_\t(\nu)F^{ij}$ as defined in Section \ref{subsec-support-Gauss}. For our choice of $F$, the matrix $F^{ij}$ is positive definite on strictly convex hypersurfaces and the operator $\mathcal L$ is parabolic.

We now compute the evolution equation for the support function \eqref{eq-q-capillary-support}, which will play an important role in deriving the curvature estimates for the solution of flow \eqref{flow-H_k}.
\begin{prop}
Along the flow \eqref{flow-H_k}, the functions $u$ and $\bar u$ satisfy
\begin{eqnarray}\label{evo of u}
\L  u=\g_\t(\nu) \left[ \phi(t)-(1+\a)   H_k^{\frac \a k}+ \frac{ n}{k} \a u H_k^{\frac \a k} H_1- \frac{n-k}{k} \a u H_k^{\frac \a k -1} H_{k+1} \right],
\end{eqnarray}
and 
\begin{eqnarray}\label{evo of bar u}
\L \bar u =\phi -(1+\a) H_k^{\frac \a k} +\frac {n} k  \a\bar u H_1 H_k^{\frac \a k} - \frac{(n-k)\a }{k} \bar u H_k^{\frac \a k-1} H_{k+1} +\frac{2\a}k H_k^{\frac \a k-1}  H_k^{ij}  \n_i \bar u \n_j \g_\t(\nu).\end{eqnarray}
On $\p \S_t$, there hold 
\begin{eqnarray}\label{neumann of u-1}
\n_{\mu} u=\cot\t h(\mu,\mu) u,
\end{eqnarray}  
 and \begin{eqnarray}\label{neumann of bar u-1}
\n_{\mu} \bar u=0.
\end{eqnarray}    
\end{prop}	
	
\begin{proof} Eqs. \eqref{neumann of u-1} and
\eqref{neumann of bar u-1} have been given in
\eqref{neumann of u}.  
We therefore only derive \eqref{evo of u} and
\eqref{evo of bar u} below.  From the Codazzi formula, 	
\begin{eqnarray*}
\n_{ij}  u= h_{ij}+\<X,\n h_{ij}\>-(h^2)_{ij}\<X,\nu\>,
\end{eqnarray*}then
\begin{eqnarray*}
      \p_t u&=& \<\p_t X,\nu\>+\<X,\p_t \nu\>
      =f \g_\t(\nu) +\<X,-\n \ff+h(e_i,\T)e_i\>
      \\&=& f \g_\t(\nu)+  \g_\t(\nu)  \frac \a k H_k^{\frac \a k-1} H_k^{ij}   \<X,\n h_{ij} \>  
      \\&=&  \g_\t(\nu)  \frac \a k H_k^{\frac \a k-1} H_k^{ij} (\n_{ij} u-h_{ij}+(h^2)_{ij} u) +f  \g_\t(\nu),
  \end{eqnarray*}together with the simple fact that (by Proposition \ref{prop-elementary property})
  \begin{eqnarray*}
       H_k^{ij}h_{ij}= k H_k, ~~~~  H_k^{ij}(h^2)_{ij}=n H_1 H_k-(n-k) H_{k+1},
  \end{eqnarray*} it follows \eqref{evo of u}.

Next, we derive \eqref{evo of bar u}. By using the Codazzi formula again, 
\begin{eqnarray}\label{delta nu e}
 \n_{ij} \<\nu,E_{n+1}\> = \<\n h_{ij},E_{n+1}\>-\<\nu,E_{n+1}\>(h^2)_{ij},
 \end{eqnarray}then 
 \begin{eqnarray*}
 \<\n f,E_{n+1}\>= -\frac \a k H_k^{\frac \a k-1}  H_k^{ij}   \left(\n_{ij} \<\nu,E_{n+1}\>+\<\nu,E_{n+1}\> (h^2)_{ij}\right).
 \end{eqnarray*}
From Proposition \ref{basic evolution eqs} (2),  \begin{eqnarray*}
 \p_t \<\nu,E_{n+1}\>&=& -\<\n (f \g_\t(\nu)) ,E_{n+1}\>+h(\T,E_{n+1}^T)
 \\&=&   \g_\t(\nu)  \frac \a k H_k^{\frac \a k-1}  H_k^{ij}\left(\n_{ij} \<\nu,E_{n+1}\> +(h^2)_{ij} \<\nu,E_{n+1}\>\right)  
 \end{eqnarray*}
 which implies that
 \begin{eqnarray*} 
 \L \<\nu,E_{n+1}\>=\frac \a  k  \g_\t(\nu)  \<\nu,E_{n+1}\> H_k^{\frac \a k-1} \left[ nH_1 H_k-(n-k)H_{k+1}\right].
 \end{eqnarray*}Consequently,
  \begin{equation}\label{ev of nu e 1}
      \L  \g_\t(\nu)=-\cos\t  \<\nu,E_{n+1}\>  \g_\t(\nu) \frac \a k H_k^{\frac \a k-1} \left[ nH_1 H_k-(n-k)H_{k+1}\right].  \end{equation}
From \eqref{evo of u} and \eqref{ev of nu e 1}, we derive
 \begin{eqnarray*}
 \L \bar u&=& \frac{1}{\g_\t(\nu)} \L u -\frac{\<X,\nu\>}{ \g_\t(\nu) ^2} \L  \g_\t(\nu)  +2 A^{ij} \n_i \bar u \n_j \log \g_\t(\nu) 
 \\&=& \phi -(1+\a) H_k^{\frac \a k} +\frac {n} k  \a\bar u H_1 H_k^{\frac \a k} - \frac{(n-k)\a }{k} \bar u H_k^{\frac \a k-1} H_{k+1}  \notag
 \\&& +\frac{2\a}k H_k^{\frac \a k-1}  H_k^{ij}  \n_i \bar u \n_j  \g_\t(\nu).
 \end{eqnarray*} This completes the proof of \eqref{evo of bar u}.
	 \end{proof}	
 Next, we derive the evolution equation for the $k$-th mean curvature.
 \begin{prop}
Along the flow \eqref{flow-H_k}, there hold
\begin{eqnarray}\label{evo H_k alpha}
\L H_k^{\frac \a k} =  - \frac \a  k H_k^{\frac \a k-1} (\phi - H_k^{\frac \a k} )  \left[ nH_1H_k- (n-k) H_{k+1}\right] + \frac {2\a} k H_k^{\frac \a k -1}  H_k^{ij} \n_i H_k^{\frac \a k} \n_j \g_\t(\nu),  
  \end{eqnarray} 
and  \begin{eqnarray}\label{neumann of H_k}\n_\mu H_k^{\frac \a k}=0 \qquad \text{ on } \p \S_t. 
\end{eqnarray} \end{prop}
\begin{proof}By a direct computation and using Proposition \ref{basic evolution eqs} (6) and \eqref{delta nu e},
\begin{eqnarray*}
\L H_k & =&  \frac \a k \left(\frac \a k-1\right) \g_\t(\nu)  H_k^{\frac \a  k -2}  H_k^{ij} \n_i H_k \n_j H_k  \\&& -(\phi - H_k^{\frac \a k} ) \left[ nH_1H_k- (n-k) H_{k+1}\right] +2 H_k^{ij} \n_i H_k^{\frac \a k} \n_j \g_\t(\nu), 
\end{eqnarray*} this further implies Eq. \eqref{evo H_k alpha}.

We next prove \eqref{neumann of H_k}. By taking the time derivative of the boundary condition in \eqref{flow-H_k}, and using Proposition \ref{basic evolution eqs} (2), Eqs. \eqref{co-normal} and \eqref{tangential T}, we obtain along $\p\S_t$,  
\begin{eqnarray*}
0&=&\< \p_t \nu, E_{n+1}\>= \<-\n  \ff+h(e_i,\T)e_i, \cos\t \nu-\sin\t \mu \>
\\&=&\sin\t \n_\mu \ff-\cos\t \ff h(\mu,\mu),
\end{eqnarray*}namely, \begin{eqnarray}\label{eqn:neuman-f-gamma} \n_\mu (f \g_\t(\nu))=\cot\t h(\mu,\mu) f \g_\t(\nu),
\end{eqnarray}
where $f=\phi-F=\phi-H_k^{\frac{\alpha}k}$ from  \eqref{eqn:defn-f-phi-F}. Taking into account \eqref{neumann of bar gamma-theta} and $\g_\t(\nu)=\sin^2\t>0$ on  $\p\S_t$, we obtain assertion \eqref{neumann of H_k}  directly from \eqref{eqn:neuman-f-gamma}.
\end{proof}
We first record the short time existence and uniqueness of the flow \eqref{flow-H_k}.
\begin{prop}
\label{short time-existence}
Under the assumptions of Theorem \ref{thm1}, for some $T_0>0$, \eqref{flow-H_k} has a unique smooth strictly convex solution on $[0,T_0]$. Moreover, its  support function belongs to $C^{2+\beta,1+\beta/2}(\O_\t\times[0,T_0])$ for some $\beta\in(0,1)$ and $C^\infty(\O_\t\times[t_0,T_0])$ for $t_0>0$. 
\end{prop} 

\begin{proof}

We adapt the fixed point argument for closed hypersurfaces in \cite[Section 7]{Mc2005} to our Neumann boundary problem
\eqref{eqn:scalar-flow-H-k-intro}. For notational convenience, we first introduce   \begin{eqnarray*}
     w_0 (\cdot) \coloneqq \bar u_z(\cdot,0),\qquad A_0\coloneqq \mathfrak R[w_0]>0,\qquad \text{ and } \quad G(A)
\coloneqq -Q(A)^{-\alpha}
\end{eqnarray*}
Since $H_k=Q(\tau)^{-k}$ and
$dA_t=\det_{\bar g}\tau d\omega$, we can rewrite 
\eqref{phi-area pres} as
$\phi(t)=\mathcal B(\tau(\cdot,t))$, where  
\begin{eqnarray}\label{eqn:defn-B}
     \mathcal B(A)\coloneqq 
 \frac{\int_{\O_\t}\ell Q(A)^{-k-\alpha}\det_{\bar g}A d\omega}
      {\int_{\O_\t}\ell Q(A)^{-k}\det_{\bar g}A d\omega}.
\end{eqnarray}
The denominator is bounded away from zero near $A_0=\mathfrak R[\bar u_z(\cdot,0)]$, hence,  $\mathcal B$ is smooth and locally Lipschitz
in the spatial sup norm. In particular, 
\begin{eqnarray*}
   |\mathcal B(A(\cdot,t))-\mathcal B(A(\cdot,s))|\leq
C\|A(\cdot,t)-A(\cdot,s)\|_{C^0}\leq
C\|A\|_{C^{\beta,\beta/2}(\O_\t\times[0,T])}|t-s|^{\beta/2}, 
\end{eqnarray*}
namely, 
\begin{eqnarray}\label{eqn:B-holder}
    \mathcal B(A(\cdot,t))\in C^{\beta/2}([0,T]).
\end{eqnarray}

For fixed $0<\beta<\gamma<1$ and $0<T\le1$, we  consider the closed ball of symmetric
tensor fields in $C^{\beta,\beta/2}(\O_\t\times[0,T])$ given by $ A(\cdot,0)=A_0$ and 
\begin{eqnarray}\label{eqn:ball-defn}
  \|A-A_0\|_{C^{\beta,\beta/2}(\O_\t\times[0,T])}\le\rho.
\end{eqnarray}
Choose $\rho_0>0$ sufficiently small such that for $\rho\le\rho_0$, all such fields take values in a fixed compact subset of the positive cone. We proceed to define   
\begin{eqnarray*}
     L u  \coloneqq DG(A_0)[\mathfrak R[u]], \quad \text{ and } ~ N(A)\coloneqq G(A)-DG(A_0)[A]. 
\end{eqnarray*}
Consider the linear problem of $w_A$ solving
\begin{eqnarray}\label{eqn:short-time-linear-eq}
\left\{
\begin{array}{llll}
  (\partial_t-L)w_A &= & N(A)+\mathcal B(A)  
 &\hbox{in }(\O_\t\setminus\partial\O_\t)\times(0,T),\\
 \bar\n_\eta w_A&=&0
 &\hbox{on }\partial\O_\t\times(0,T),\\
w_A(\cdot,0)&=&w_0(\cdot)
 &\hbox{on }\O_\t.
\end{array}\right.
\end{eqnarray}
The forcing term $N(A)+\mathcal B(A)$ belongs to $C^{\beta,\beta/2}(\O_\t\times[0,T])$ by smoothness of $G$ 
and \eqref{eqn:B-holder}.  The uniform parabolicity of \eqref{eqn:short-time-linear-eq} follows from
\eqref{principal-radius-linearization}
and the initial data compatibility by  \eqref{support-boundary-and-ell}.
Hence \eqref{eqn:short-time-linear-eq} has a unique
$C^{2+\beta,1+\beta/2}$ solution by the linear
Neumann theory
\cite[Theorems 4.31 and 5.18]{Lie}.
The estimates are uniform in $T$ by extending
the forcing term constantly from $T$ to $1$.

For $A,B$ satisfying \eqref{eqn:ball-defn}, denote 
$d(t)\coloneqq \int_0^t(\mathcal B(A(s))-\mathcal B(B(s))) ds$. Since $\|d'(t)\|_\infty\le C\|A-B\|_\infty$, we derive  \begin{eqnarray}\label{eqn:schauder-estimate}
    \|d\|_{C^{\beta/2}([0,T])}\le CT^{1-\beta/2}\|A-B\|_{C^{\beta,\beta/2}(\O_\t\times[0,T])}.
\end{eqnarray}
The function $v\coloneqq w_A-w_B-d(t)$ satisfies
\begin{eqnarray} \label{eqn:equation-v}
\left\{
\begin{array}{llll}
     (\p_t -L) v &= & N(A)-N(B)+Ld 
 &\hbox{in }(\O_\t\setminus\partial\O_\t)\times(0,T),\\
 \bar\n_\eta v &=&0
 &\hbox{on }\partial\O_\t\times(0,T),\\
v(\cdot,0)&=&0
 &\hbox{on }\O_\t.
\end{array}\right.
\end{eqnarray}   By \eqref{eqn:ell-bdary-interior}, we have 
$\mathfrak R[d(t)]=d(t) \bar g$ and
$Ld(t)=d(t) DG(A_0)[\bar g]$. 
Since $DN(A_0)=0$, Taylor's formula and the
H\"older product estimate imply 
\begin{eqnarray*}
    \|N(A)-N(B)\|_{C^{\beta,\beta/2}(\O_\t\times[0,T])}
 \le C\rho\|A-B\|_{C^{\beta,\beta/2}(\O_\t\times[0,T])}. 
\end{eqnarray*}
Together with \eqref{eqn:schauder-estimate},
and the Schauder estimate for $v$ in \eqref{eqn:equation-v}, we derive 
\begin{eqnarray}
     \|\mathfrak R[w_A]-\mathfrak R[w_B]\|_{C^{\beta,\beta/2}(\O_\t\times[0,T])}
 &\le &  \|\mathfrak R[v]\|_{C^{\beta,\beta/2}(\O_\t\times[0,T])}+\|d(\cdot)   \bar g\|_{C^{\beta,\beta/2}(\O_\t\times[0,T])} \notag \\
 &\le &  C\left(\|N(A)-N(B)\|_{C^{\beta,\beta/2}(\O_\t\times[0,T])}+\|d \|_{C^{\beta/2}([0,T])}\right) \notag\\
 &\le & C \left(\rho+T^{1-\beta/2} \right)\|A-B\|_{C^{\beta,\beta/2}(\O_\t\times[0,T])},  \label{eqn:short-time-contraction}
\end{eqnarray}
 where $C$ is independent of $0<T\le1$ and $0<\rho\le\rho_0$.
 
The linear estimate at exponent $\gamma$ gives
a uniform $C^{\gamma,\gamma/2}$ bound for
$\mathfrak R[w_{A_0}]$. Since
$(\mathfrak R[w_{A_0}])(\cdot,0)=A_0$, interpolation yields  
$$\|\mathfrak R[w_{A_0}]-A_0\|_{C^{\beta,\beta/2}(\O_\t\times[0,T])}\le CT^{(\gamma-\beta)/2}.$$
Choosing first $\rho$ and then $T$ sufficiently small,
we may assume that
\begin{eqnarray*}
     C \left(\rho+T^{1-\beta/2} \right)\leq \frac1 2, \quad \text{ and } 
 \quad \|\mathfrak R[w_{A_0}]-A_0\|_{C^{\beta,\beta/2}(\O_\t\times[0,T])}
 \le\frac{\rho}{2}.
\end{eqnarray*}
It follows from \eqref{eqn:short-time-contraction} and \eqref{eqn:ball-defn} that
\begin{eqnarray*}
     \|\mathfrak R[w_A]-A_0\|_{C^{\beta,\beta/2}(\O_\t\times[0,T])}
& \leq &  \|\mathfrak R[w_A]-\mathfrak R[w_{A_0}]\|_{C^{\beta,\beta/2}(\O_\t\times[0,T])}
     \\&&  +\|\mathfrak R[w_{A_0}]-A_0\|_{C^{\beta,\beta/2}(\O_\t\times[0,T])}\\
 &\le & \frac1 2\|A-A_0\|_{C^{\beta,\beta/2}(\O_\t\times[0,T])}+\frac{\rho}{2}
 \le\rho.
\end{eqnarray*} Therefore, the map $$A\mapsto\mathfrak R[w_A]$$ is a contraction
of the closed ball \eqref{eqn:ball-defn} into itself.
At its unique fixed point $A=\mathfrak R[w_A]$,
the function $w_A$ solves
\eqref{eqn:scalar-flow-H-k-intro}. 
Conversely, given two solutions, choose $\beta$ below both H\"older exponents. By interpolation, their radius tensors $A$ and $B$ belong to the same ball \eqref{eqn:ball-defn} on a sufficiently short time interval. Since both are the fixed points, together with \eqref{eqn:short-time-contraction}, we derive  
\begin{eqnarray*}
     \|A-B\|_{C^{\beta,\beta/2}(\O_\t\times[0,T])} \leq \frac 1 2\|A-B\|_{C^{\beta,\beta/2}(\O_\t\times[0,T])},
\end{eqnarray*}
then we must have $A=B$. The two solutions therefore coincide by the uniqueness for Eq. \eqref{eqn:short-time-linear-eq}. Uniqueness on the entire interval follows by continuation.

\medskip 
Define $b(t)\coloneqq \int_0^t\phi(s)\,ds$ and $\wt w\coloneqq \bar u_z-b(t)$. Then it follows from \eqref{eqn:scalar-flow-H-k-intro} that 
\begin{eqnarray*} 
\left\{
\begin{array}{llll}
 \partial_t\wt w &=& G(\mathfrak R[\wt w]+b\bar g)
 &\hbox{in }(\O_\t\setminus\partial\O_\t)\times(0,T),\\
 \bar\n_\eta  \wt w &=&0
 &\hbox{on }\partial\O_\t\times(0,T),\\
\wt w (\cdot,0)&=&u_z(\cdot,0)/\ell
 &\hbox{on }\O_\t.
\end{array}\right.
\end{eqnarray*} 
Since $b'(t)=\phi(t) \in C^{\beta/2}$, time difference quotients of $\wt w$ solve a linear Neumann problem with uniformly H\"older coefficients and forcing. Away from $t=0$, Schauder estimates yield
$\partial_t \wt w\in C^{2+\beta,1+\beta/2}$.
Thus $\tau_t= \mathfrak R[\partial_t\wt w]+\phi\bar g$ and differentiating \eqref{eqn:defn-B} along $\tau(t)$ implies $\phi'=D\mathcal B(\tau)[\tau_t]\in C^{\beta/2}$.
Iteration, tangential differentiation and recovery of normal derivatives from the equation give smoothness up to the spatial boundary for $t>0$.

\medskip 
Finally, $Y\coloneqq z+\ell \bar u_z\zeta+\bar\n (\ell \bar u_z)$ remains
a strictly convex embedding for small $T$ by
positivity of $\mathfrak R[\bar u_z]$ and $C^1$ closeness to the initial embedding. The Neumann condition keeps its boundary in $\p\RR^{n+1}_+$,
and $\langle \p_t Y,\zeta\rangle=\ell(\phi-F)$.
Therefore,  $Y$ recovers the evolving hypersurface of flow \eqref{flow-H_k} up to tangential reparametrization. This completes the proof. 
\end{proof}

 Let $[0,T^*)$ be the maximal smooth existence interval and denote 
\begin{eqnarray}\label{maximal-convex-time}
 T_c\coloneqq \sup\left\{T\le T^*: \S_t\text{ is strictly convex for all }
 0\le t<T\right\},
\end{eqnarray}
where by ``strictly convex'' we mean that every principal curvature is positive. Short time existence implies $T_c>0$.  Until Proposition \ref{convexity pres} is proved, every estimate below is understood on $[0,T_c)$.  

 \subsection{Quermassintegral preservation and monotonicity}\ \medskip

We now verify that our choice of nonlocal term induces the constancy of the $k$-th quermassintegral under the flow, and that in addition the flow improves the higher order isoperimetric ratio, as described in the introduction.

 \begin{prop}\label{montonicity-prop}
Let $\S_t$ be a smooth strictly convex solution of the flow \eqref{flow-H_k} with $\t\in(0,\pi)$. Then the $k$-th quermassintegral $\V_{k,\t}(\wh\S_t )$ is constant in time. In addition, the volume $\V_{0,\t}(\wh\S_t )$  of the enclosed domain is non-decreasing, while the high-order capillary isoperimetric ratio $\I_{k,\t}(\wh\S_t )$ is non-increasing with respect to time $t>0$. Monotonicity is strict unless $\Sigma_t$ is a spherical cap.
\end{prop}
\begin{proof}
 By the formula for the first variation of $\V_{k,\t}$, cf. \cite[Theorem 2.7]{WWX22},  and the definition of $\phi$,
\begin{eqnarray*} 
    \frac{d}{dt} \V_{k,\t}(\widehat{\S_t}) = \frac{n+1-k}{n+1}  \int_{\S_t} \left(\phi-H_k^{\frac{\a}{k}} \right) H_k \g_\t(\nu)  dA=0.
\end{eqnarray*}
To prove monotonicity of the volume, we consider the quotient $q_k(t)$ introduced in \eqref{eq-qk-convergence-section}, which satisfies by definition
\begin{eqnarray*}
  q_k^{1+\frac \a k} \int_{\S_t} \g_\t(\nu)  dA   - q_k^{\frac \a k} \int_{\S_t} H_k  \g_\t(\nu)  dA=0,
\end{eqnarray*}
Using again the  definition of $\phi(t)$,  we derive
\begin{eqnarray}\label{time-der}
    \frac{ d}{dt}  \V_{0,\t} (\wh\S_t )=\int_{\S_t} \left(\phi-H_k^{\frac \a k} \right) \g_\t(\nu) dA= \frac 1 {q_k } \int_{\S_t}  (H_k-q_k)\left(H_k^{\frac \a k}-q_k^{\frac \a k} \right)  \g_\t(\nu) dA .
\end{eqnarray}  Since $H_k,q_k>0$ on a strictly convex hypersurface, and the function $z \mapsto z^{\frac \a k}$ is strictly increasing for $z \geq 0$, we conclude
\begin{eqnarray*}
 \frac d {dt} \V_{0,\t}(\wh\S_t)\geq 0,
\end{eqnarray*}
proving that the enclosed volume is nondecreasing. The monotonicity of the $\I_{k,\t}(\wh\S_t )$ follows 
immediately. Finally, we observe that the right-hand side in \eqref{time-der} is strictly positive unless $H_k \equiv q_k$ on $\S_t$, which implies that $\Sigma_t$ is a spherical cap, see our Theorem \ref{thm2} 
or \cite[Corollary 1.2]{JWXZ}.  
\end{proof}

We recall that, from the Alexandrov--Fenchel inequality for convex capillary hypersurface in $\ol{\RR^{n+1}_+}$, see our formula \eqref{af ineq-k-l} or \cite[Theorem 1.2]{MWWX}, we know that for any $\wh\S\in \K_\t$ and  $\t\in(0,\pi)$, there holds
\begin{eqnarray}\label{capillary iso ineq}
    \I_{k,\t}(\wh\S)\geq \I_{k,\t}(\wh{\C_\t}).
\end{eqnarray} 
with equality if and only if $\S$ is a spherical cap.

\subsection{Bounds on the capillary inner/outer radii}\ \medskip

As in \cite{SW24}, the integral control given by the isoperimetric ratio yields bounds 
for the size and the shape of $\widehat\S_t$, since it allows us to estimate the capillary inner and outer radii of our hypersurface; see subsection \ref{subsec-geometric-functionals}.

\begin{prop}\label{bound outer-inner radius}
    Along the flow \eqref{flow-H_k}, if $\t\in(0,  {\pi}/ 2)$, then   the volume $ \V_{0,\t}(\wh\S_t )$, the capillary area $ \V_{1,\t}(\wh\S_t )$, the capillary outer radius $\rho_+(\wh\S_t ,\t)$ and the capillary inner radius $\rho_-(\wh\S_t ,\t)$ are uniformly bounded from above and below. In particular, there exist positive constants $R_0$ and $r_0$, depending only on the initial datum, such that
    \begin{eqnarray}\label{inn-out radius}
        0<r_0\leq \rho_-(\wh\S_t ,\t)\leq \rho_+(\wh\S_t ,\t) \leq R_0.
    \end{eqnarray}
   
\end{prop}

\begin{proof}
By Proposition \ref{montonicity-prop} and \eqref{capillary iso ineq},  
\begin{eqnarray*} 
 \I_{k,\t}(\wh{\C_\t})\leq \I_{k,\t}(\wh\S_t ) \leq \I_{k,\t}(\wh\S_0 ),
\end{eqnarray*}for all $t>0$.

From Proposition \ref{montonicity-prop}, we have  \begin{eqnarray}\label{c0est ineq 1}
    \V_{0,\t}(\wh\S_t ) \geq  \V_{0,\t}(\wh\S_0 ) \qquad \text{ and } \qquad   \V_{k,\t}(\wh\S_0 )= \V_{k,\t}(\wh\S_t ), 
\end{eqnarray}for all $t\geq 0$. Together with the Alexandrov--Fenchel inequality \eqref{af ineq-k-l}, we have
\begin{eqnarray*}
  \V_{k,\t}(\wh\S_t ) &\geq & \bt^{\frac {k-1} n}  \V_{1,\t}(\wh\S_t ) ^{\frac {n-k+1} n}\geq \bt^{\frac {k} {n+1}}  \V_{0,\t}(\wh\S_t ) ^{\frac {n-k+1} {n+1}}
 \\&\geq &\bt^{\frac {k} {n+1}}  \V_{0,\t}(\wh\S_0 ) ^{\frac {n-k+1} {n+1}},
\end{eqnarray*}together with \eqref{c0est ineq 1}, then this yields the uniform bounds on $ \V_{0,\t}(\wh\S_t )$ and $ \V_{1,\t}(\wh\S_t )$. Moreover, it also yields a uniform upper bound on the standard capillary isoperimetric ratio, namely
\begin{eqnarray*}
    \I_{1,\t}(\wh\S_t ) \coloneqq  \frac{ \V_{1,\t}(\wh\S_t)^{n+1}}{ \V_{0,\t}(\wh\S_t)^{n} }\leq c,
\end{eqnarray*}for some constant $c>0$, depending only on the initial datum. Thus by applying \cite[Proposition 2.4]{SW24}, we have 
$$\rho_+(\wh\S_t ,\t)\leq c\rho_{-} (\wh\S_t ,\t),$$ for some uniform constant $c>0$.  Therefore, 
\begin{eqnarray}\label{shape ineq}
    \V_{0,\t}(\wh\S_t ) &\leq & \mathcal L^{n+1} \left(  \wh{ \C_{\rho_+({\wh\S_t },\t),\t} } \right) =(\rho_+({\wh\S_t ,\t} )) ^{n+1} \mathcal L^{n+1}(\wh{\C_\t}) \\& \leq  & (c\rho_{-}({\wh\S_t ,\t}) )^{n+1} \mathcal L^{n+1}(\wh{\C_\t}) \leq c^{n+1} \V_{0,\t}(\wh\S_t ). \notag
\end{eqnarray} 
Hence, the uniform bounds on $\rho_{\pm}(\widehat{\S_t}, \t)$ in \eqref{inn-out radius} follow directly from the uniform bound of $\mathcal{V}_{0,\t}(\widehat{\S}_t)$ and from \eqref{shape ineq}.
\end{proof}
Proposition \ref{bound outer-inner radius} implies the existence of a capillary spherical cap with radius $r_0$ contained within $\wh\S_t $ for any $t\in[0, T_c)$. The center of the spherical cap, however, may a priori vary with time. For our later application in the proof of Proposition \ref{H-k upper bdd prop}, we need to show that we can also find a spherical cap with a fixed center point having the same property over a suitable fixed time interval. To this purpose, we use a technique introduced in \cite{A01, Mc2004}.

 \begin{lem}\label{lower bdd bar u}
If $\t\in (0,  \pi/ 2)$, for any $s\in [0,T_c)$, let $z_*\in \wh{\S_s} \cap \p \RR^{n+1}_+$ such that $\wh{\C_{r_0,\t}(z_*)} \subset \wh{\S_s}   $ for some $r_0$, given in \eqref{inn-out radius}. Then there exists some $\tau_0>0$, which only depends on the initial datum, such that the solution $\S_t$ of \eqref{flow-H_k} satisfies
     \begin{eqnarray}\label{inner cap enclose}
        \wh{\C_{\frac{r_0}2,\t}(z_*)} \subset   \wh\S_t  
     \end{eqnarray}for all $t\in [s,\min\{s+\tau_0,T_c\})$.
     \end{lem}
The proof is essentially the same as that of \cite[Lemma 3.5]{SW24}, with only a few minor modifications. For the reader’s convenience, we include the full proof below.
\begin{proof} The idea of the proof is to compare $\S_t$ with the spherical cap  in $\RR^{n+1}_+$ centered at $z_*-r(t)\cos\t E_{n+1}$ with shrinking radius $r(t)$, where the radius $r(t)$ is 
 \begin{eqnarray}\label{defr-0}
 r(t)\coloneqq \left[
  \left({99r_0}/{100}\right)^{\alpha+1}
   -(\alpha+1)(t-s)
 \right]^{1/(\alpha+1)}.
\end{eqnarray}
Choose
\begin{eqnarray}\label{def-tau-0}
 \tau_0\coloneqq\frac{ (99r_0/100)^{\alpha+1}-(r_0/2)^{\alpha+1}} {\alpha+1}>0.
\end{eqnarray}
Then $r(t)\ge r_0/2$ for $t \in [s,\min\{s+\tau_0,T_c\})$. We claim that $\tau_0$ introduced above satisfies the assertion of the lemma.  We define
 \begin{eqnarray*}
 \mathcal H(p,t)\coloneqq \frac12 \left(|X(p,t)-z_*+r(t)\cos\t E_{n+1}|^2-r(t)^2 \right),
 \qquad G(t)\coloneqq\min_{p\in M}\mathcal H(p,t).
\end{eqnarray*}
Positivity of $G(t)$ is equivalent to the inclusion  $\wh{\C_{r(t),\t}(z_*)} \subset   \wh\S_t $. 
Our hypothesis implies that $G(s) > 0$, and if we show that $G(t)>0$ for $t \in [s,\min\{s+\tau_0,T_c\})$, the conclusion \eqref{inner cap enclose} will follow.
 
Suppose on the contrary that there exists a first time $t_0>s$ such that $G(t)=0$, and let $p_0 \in M$  be a minimizing point of 
 $$
 |X(p_0,t_0)-(z_*-r(t_0)\cos\t E_{n+1})|=\min_M |X(\cdot,t_0)-(z_*-r(t_0)\cos\t E_{n+1})|=r(t_0).
 $$ Next we divide the proof into two cases: (1) $p_0\in \mathring M$ and (2) $p_0\in \p M$. 
\begin{enumerate}[label=(\arabic*), leftmargin=*, labelindent=0pt]
\item $p_0 \in \mathring M$. In this case, at $p_0$, we have
 \begin{eqnarray}\label{normalpzero 0}
\nu=\frac{X-(z_*-r\cos\t E_{n+1})}{|X-(z_*-r\cos\t E_{n+1})|}=\frac{X-(z_*-r\cos\t E_{n+1})}{r(t_0)},
 \end{eqnarray}
 which also implies
\begin{eqnarray}\label{nutildepzero 0}
  \wt \nu = \nu-\cos\t E_{n+1}=\frac{X(p_0,t_0)-z_*}{r(t_0)}.
\end{eqnarray}
Moreover, the spherical cap $\C_{r(t_0),\t}(z_*)$ is tangent to $\S_{t_0}$ at $X(p_0,t_0)$ from the interior. It follows that the principal curvatures $\k_i$ of $\S_{t_0}$ satisfy 
\begin{eqnarray*}
    \k_i(p_0,t_0) \leq  \frac  1 {r(t_0)}, \qquad \forall ~1\leq i \leq n.
\end{eqnarray*} Then
\begin{eqnarray}\label{H compare}
    H_k^{\frac 1 k} (p_0,t_0)\leq \frac  1 {r(t_0)}.
\end{eqnarray}

\item $p_0 \in \partial M$. The constant contact angle condition implies $h(\mu,e_a)=0$ for $1\leq a\leq n-1$.
We choose the tangential frame to diagonalize the restriction of the second fundamental form $h$
to $T\partial\S_t$. From \cite[Proposition 2.4 (2)]{WWX22}, we know  
\begin{eqnarray}\label{kappa-hat}
    \k_a=\sin \t \wh{\k}_a,
\end{eqnarray} where $\{\wh\k_a\}_{a=1}^{n-1}$ are the principal curvatures of $\p\S_t$ in $\p\RR^{n+1}_+=\RR^n$.

Firstly, we observe that  $$|X(\cdot,t)-z_*+r(t)\cos\t E_{n+1}|^2=|X(\cdot,t)-z_*|^2+r^2(t)\cos^2\t,$$ for all $X \in \p \S_{t}$ and therefore at $p_0$, 
 \begin{eqnarray*}
 r^2(t_0) & =& 2G(t_0)+r^2(t_0) = \min_{M} |X(\cdot,t_0)-z_*+r(t_0)\cos\t E_{n+1}|^2 \\& = &\min_{\partial M} |X(\cdot,t_0)-z_*|^2+r^2(t_0)\cos^2\t  \\&= &  |X(p_0,t_0)-z_*|^2+r^2(t_0)\cos^2\t. 
 \end{eqnarray*}
 It follows that $p_0$ attains the minimal value of $\min\limits_{\p M}|X(\cdot, t_0)-z_*|^2$. Then we have that the horizontal component of $\nu$ is parallel to $X-z_*$ at $p_0$ and that the $n$-dimensional ball $B_{|X(p_0,t_0)-z_*|}^n(z_*)\subset \p\RR^{n+1}_+$ (which is centered at $z_*\in \RR^n$ with radius $|X(p_0,t_0)-z_*|$)  is tangent to $\S_{t_0}\cap \p\RR^{n+1}_+$ from inside at $X(p_0,t_0)\in \p\S_{t_0}$. This yields
 \begin{eqnarray}\label{wh kappa}
     \wh{\k}_a \leq \frac 1 {|X(p_0,t_0)-z_*|}, \quad \forall ~ 1\leq a \leq n-1,
 \end{eqnarray}and 
\begin{eqnarray*}
    \wt \nu=\frac{|\wt \nu|}{|X-z_*|} (X-z_*)= \frac{| \nu - \cos\t E_{n+1}|}{r(t_0) \sin \t}(X-z_*) = \frac{X-z_*}{r(t_0)},
\end{eqnarray*}
where the last equality used \eqref{eq-defn-contact angle}. Thus $X-z_*+r\cos\t E_{n+1}=r\nu$ at the contact point.
In particular, $\n _\mu\mathcal H=0$. Restricting
$\mathcal H(\cdot,t_0)$ to a geodesic starting at $p_0$ in the
inward conormal direction, its one sided minimum and vanishing first
derivative imply
\begin{eqnarray*}
 0\le\n ^2_{\mu\mu}\mathcal H
   =1-r(t_0)h(\mu,\mu).
\end{eqnarray*}
Hence  
\begin{eqnarray}\label{h nn}
 h(\mu,\mu) \leq \frac 1{r(t_0)}.
\end{eqnarray}In view of \eqref{wh kappa}, \eqref{kappa-hat} and $|X(p_0,t_0)-z_*|=r(t_0)\sin\t$, we have
\begin{eqnarray*}
    \k_a \leq \frac 1 {r(t_0)}, ~~ \forall~ 1\leq a\leq n-1,
\end{eqnarray*}together with \eqref{h nn}, we know \eqref{H compare} also holds in this case.

 \end{enumerate}
 Since $\mathcal H(p_0,t)>0$ for $s\le t<t_0$ and
$\mathcal H(p_0,t_0)=0$, we have
$\partial_t\mathcal H(p_0,t_0)\le0$. On the other hand, using \eqref{normalpzero 0}, \eqref{nutildepzero 0}, \eqref{H compare} and \eqref{defr-0}, we compute
 \begin{align*}
  \left. \partial_t \mathcal H(p_0,t) \right|_{t=t_0} &=\< X-z_*+r\cos\t E_{n+1}, \p_tX+r'(t) \cos\t E_{n+1}\>-rr'(t_0)
\\ &=  \left\<r\nu, \left(\phi-H_k^{\frac \a k} \right) \frac{X-z_*}{r}+r'(t_0)  \left(\nu-\frac{X-z_*}{r}\right) \right \>-rr'(t_0)
     \\&=r(t_0)\g_\t(\nu)
   \left(\phi-F+r(t_0)^{-\alpha}\right)>0.
 \end{align*}
because $F\le r(t_0)^{-\alpha}$ and $\phi>0$.
This is a contradiction with our choice of $t_0$. Thus, we have shown that $G(t)$ remains positive for $t\in [s,\min\{s+\tau_0, T_c\})$, which implies \eqref{inner cap enclose}. Note that, by \eqref{def-tau-0}, $\tau_0$ only depends on the initial datum. This completes the proof.
\end{proof}
 \subsection{Upper bound for \texorpdfstring{$H_k$}{}}\ \medskip

With the help of Lemma \ref{lower bdd bar u}, we show that the $k$-th mean curvature is uniformly bounded from above along the flow \eqref{flow-H_k}. To this end, we adopt Tso's trick \cite{Tso} by introducing a modified test function that incorporates the capillary boundary condition, following the idea in \cite[Proposition 3.6]{SW24}, see also the earlier work by McCoy in \cite[Section 4]{Mc2004} for the closed hypersurface setting.

\begin{prop}\label{H-k upper bdd prop}
Let $\S_t$ be a smooth strictly convex capillary hypersurface and a solution of flow \eqref{flow-H_k}. If $\t\in(0,  \pi /2)$, then there exists a positive constant $C_H$, depending only on the initial datum, such that
\begin{eqnarray}\label{H-k upper bdd}
H_k \leq C_H, \qquad~\forall ~ t\in [0, T_c).
\end{eqnarray}
\end{prop}
\begin{proof} 
For any given $s\in[0, T_c)$,  let $z_*$ and $\tau_0$ be chosen as in Lemma \ref{lower bdd bar u}. From \eqref{inner cap enclose}, we know that 
\begin{eqnarray*}
    \bar u\coloneqq  \frac{\<X-z_*,\nu\>}{1-\cos\t \<\nu, E_{n+1}\>} \geq \frac {r_0} 2>0, \qquad \forall ~t\in [s,\min\{s+\tau_0, T_c\}).
\end{eqnarray*}Now we introduce the function  
\begin{eqnarray*}
    \Phi\coloneqq  \frac{H_k^{\frac \a k}}{ \bar u-\varepsilon}, \qquad \forall ~t\in [s,\min\{s+\tau_0, T_c\}),
\end{eqnarray*}where $\ve\coloneqq  \frac {r_0} 4$.  
 Combining \eqref{evo of bar u} and \eqref{evo H_k alpha}, we obtain
\begin{eqnarray*}
 \L \Phi&= &  \frac{\L H_k^{\frac \a k}}{\bar u-\ve} -\frac{H_k^{\frac \a k} \L \bar u}{(\bar u-\ve)^2}+\frac{2\a   \g_\t(\nu)}{k(\bar u-\ve)} H_k^{\frac \a k-1} H_k^{ij} \n_i \Phi \n_j  \bar u
\\&=& -\frac{\phi }{\bar u-\ve}\Phi+(1+\a)\Phi^2+ \frac{\a \ve}{k} \left((n-k)\frac{H_{k+1}}{H_k} -nH_1\right) \Phi^2  \\&& +\frac \a k \phi\left( (n-k)\frac{H_{k+1}}{H_k} -nH_1\right) \Phi + \frac{2\a}{k} H_k^{\frac \a k-1}  H_k^{ij} \n_i \Phi \n_j \g_\t(\nu) \\&&+\frac{2\a   \g_\t(\nu)}{k(\bar u-\ve)} H_k^{\frac \a k-1} H_k^{ij} \n_i \Phi \n_j  \bar u.
\end{eqnarray*}
By Proposition \ref{prop-newton-macl}, we have 
$$(n-k)\frac{H_{k+1}}{H_k} -nH_1 \leq -k H_1,~~~ \text{ and } ~~~ H_1\geq H_k^{\frac 1 k} = (\bar u-\ve)^{\frac 1 \a} \Phi^{\frac 1 \a}, $$ 
then it follows
\begin{eqnarray}\label{L Phi}
    \L \Phi \leq -\ve \a \Phi^{2+\frac 1 \a} (\bar u-\ve)^{\frac 1 \a}+(1+\a)\Phi^2 
 ~~~\text{ mod } \n \Phi,
\end{eqnarray}  for all $t\in [s, \min\{s+\tau_0,T_c\})$.
On the other hand, on $\p M$, by \eqref{neumann of H_k} and \eqref{neumann of bar u-1},
\begin{eqnarray*}
 \n_\mu \Phi=\frac{\n_\mu H_k^{\frac \a k}}{\bar u-\varepsilon}-\frac{H_k^{\frac \a k} \n_\mu \bar u}{(\bar u-\varepsilon)^2}= 0.
\end{eqnarray*}
 From the Hopf boundary lemma, we know that $\Phi$ attains its maximum value at some interior point, say $p_0\in M\setminus \p M$. We can then apply \eqref{L Phi} at $p_0$, and follow the proof of  \cite[Proposition 3.6]{SW24} to derive a uniform upper bound for $\Phi$, which in turn implies a bound for $H_k$.
\end{proof}

\subsection{Bounds for the nonlocal term}\ \medskip

The upper bound on the speed controls the positive moments of $H_k$ from above. To obtain a bound from below, we combine the capillary Alexandrov--Fenchel inequality with the area bound in Proposition \ref{bound outer-inner radius}, which prevents the weighted integral of $H_k$ from approaching zero. These estimates provide uniform two-sided bounds for the nonlocal term.

\begin{prop}\label{phi bounds}
Let $\S_t$, $0\le t<T_c$, be the smooth strictly convex
solution of \eqref{flow-H_k}. For every $p>0$, there exists
$b\in(0,1]$, depending only on $p$ and the initial datum, such that
\begin{eqnarray}\label{global term bound}
 b\leq \frac{\int_{\S_t}\g_\t(\nu)H_k^p\,dA_t}
 {\V_{1,\t}(\widehat\S_t)}
 \le b^{-1},\qquad 0\le t<T_c.
\end{eqnarray}
Moreover, there exist positive constants $\phi_\pm$,
depending only on the initial datum, such that
    \begin{eqnarray}\label{phi-global term bound}
\phi_- \leq   \phi(t)\leq \phi_+.
    \end{eqnarray}   In addition, the functions $q_k(t)$ defined in \eqref{eq-qk-convergence-section} satisfy
     \begin{eqnarray}\label{q-k bound}
   \frac b {n+1} \leq  q_k(t)\leq \frac{b^{-1}}{n+1}.
    \end{eqnarray}
\end{prop}
\begin{proof}
We begin by showing \eqref{q-k bound}. For $1\leq k\leq n-1$, by applying \eqref{af ineq-k-l}, we have 
\begin{eqnarray*}
 \V_{k+1,\t}(\wh\Sigma_t)  \geq  \btheta^{k/n}
 \V_{1,\t}(\wh\Sigma_t)^{(n-k)/n}.
\end{eqnarray*}
For the case $k=n$, the same conclusion holds with equality, due to $\V_{n+1,\t}(\wh\Sigma_t)=\btheta$ by
\eqref{eq-relative-quermassintegrals-mixed volume}.
As a result, for all $1\leq k\leq n$,
\begin{eqnarray*}
 q_k(t)= \frac{\mathcal V_{k+1,\t}(\widehat\S_t)} {\mathcal V_{1,\t}(\widehat\S_t)} \geq \btheta^{k/n}\V_{1,\t}(\wh\Sigma_t)^{-k/n}.
\end{eqnarray*}
Hence the uniform upper bound for
$\V_{1,\t}(\wh\Sigma_t)$ in
Proposition \ref{bound outer-inner radius} ensures
a uniform positive lower bound for $q_k$ in \eqref{q-k bound}.
On the other hand, using \eqref{H-k upper bdd}, it is easy to see that $q_k(t)\leq C_H$.

\medskip
We next proceed to prove \eqref{global term bound}. 
For every $p>0$, by using \eqref{H-k upper bdd} again,  we have 
\begin{eqnarray*}
 \frac{ \int_{\Sigma_t} \gamma_\t(\nu)H_k^p dA_t} {\V_{1,\t}(\wh\Sigma_t)}\leq  C_H^p  \frac{ \int_{\Sigma_t} \gamma_\t(\nu) dA_t} {\V_{1,\t}(\wh\Sigma_t)} =(n+1)C_H^p,
\end{eqnarray*}this yields the upper bound in \eqref{global term bound}. 
To show the lower bound in \eqref{global term bound}, we split the proof into two cases: $p\geq 1$ and $0<p<1$. If $p\geq1$, applying Jensen's inequality with respect to the weighted area element $\gamma_\t(\nu)dA_t$, we derive 
\begin{eqnarray*}
 \frac{ \int_{\Sigma_t} \gamma_\t(\nu)H_k^p dA_t} {\V_{1,\t}(\wh\Sigma_t)}\geq  (n+1) \left( \frac{ \int_{\Sigma_t} \gamma_\t(\nu)H_k dA_t} { \int_{\Sigma_t} \gamma_\t(\nu) dA_t} \right)^p =(n+1)q_k(t)^p.
\end{eqnarray*}
For $0<p<1$, using \eqref{H-k upper bdd}, we get
$H_k^p\geq C_H^{p-1}H_k$, and hence
\begin{eqnarray*}
 \frac{ \int_{\Sigma_t} \gamma_\t(\nu)H_k^p dA_t} {\V_{1,\t}(\wh\Sigma_t)} \geq  C_H^{p-1} \frac{ \int_{\Sigma_t} \gamma_\t(\nu)H_k dA_t} {\V_{1,\t}(\wh\Sigma_t)} = (n+1)C_H^{p-1}q_k(t).
\end{eqnarray*}
Therefore, together with the uniform positive lower bound for $q_k$ in \eqref{q-k bound}, this proves
\eqref{global term bound} for all $p>0$. 

\medskip 
Finally, we prove \eqref{phi-global term bound}. Indeed,  \eqref{H-k upper bdd} implies   $$H_k^{1+\alpha/k}\leq C_H^{\alpha/k}H_k.$$ Together with applying Jensen's inequality with exponent $1+\frac {\alpha} k$, we get 
\begin{eqnarray*}
 q_k(t)^{1+\alpha/k}\leq  \frac{ \int_{\Sigma_t} \gamma_\t(\nu)H_k^{1+\alpha/k} dA_t} { \int_{\Sigma_t} \gamma_\t(\nu) dA_t} = \phi(t)q_k(t) \leq C_H^{\alpha/k}q_k(t),
\end{eqnarray*}
which yields 
\begin{eqnarray}\label{boundphi}
 q_k(t)^{\alpha/k}\leq\phi(t)\leq C_H^{\alpha/k}.
\end{eqnarray}
Hence \eqref{phi-global term bound} follows by combining the above inequalities with \eqref{q-k bound}.  This completes the proof.
\end{proof}
\subsection{Principal curvature radii estimate}\ \medskip

In order to justify the convexity assumption in the previous estimates, we need to show that the principal curvatures of our hypersurface remain larger than some positive constant. Following the argument of Andrews--Wei \cite[Section 5]{AW21}, we now prove an equivalent bound from above on the curvature radii by means of the Gauss map parameterization. The capillary setting requires additional analysis to control the derivatives of the functions involved and the boundary behaviour of the largest eigenspace.

In addition to proving convexity, the result can be combined with the boundedness of $H_k$ from Proposition \ref{H-k upper bdd prop} to show that the curvatures are also bounded from above. We point out that at this stage we can only give a bound on any finite time interval, but not a uniform one as time goes to infinity. The result will therefore suffice to prove large time existence of the flow, but not to study the smooth asymptotic convergence. Curvature estimates which are uniform in time will be obtained in the next section, as the final step of a more elaborate analysis.

In the next result, we denote by $\lambda_{\max}(\tau(\zeta,t))$ the largest eigenvalue of the tensor $\tau_{ij}(\zeta,t)$ introduced in \eqref{principal-radius-tensor}, that is, the largest principal curvature radius of $\S_t$ at the point $\nu^{-1}(\zeta,t)$, for $\zeta \in {\O}_\t$.

\begin{lem}\label{principal-radius-estimate}
Let $\S_t$, $0\le t<T_c$, be a strictly convex solution
of \eqref{flow-H_k}. Let
$R(t)\coloneqq \max\limits_{{\O}_\t}
\lambda_{\max}(\tau(\cdot,t))$.  Then
\begin{eqnarray}\label{finite-time-radius}
 R(t)\le R(0)+ C_H^{\alpha/k} t, \qquad  0\le t<T_c,
\end{eqnarray}
where $C_H$ is the upper bound on $H_k$ given from Proposition \ref{H-k upper bdd prop}.

If, in addition, $H_k\ge c_H>0$ on $[t_0,T_c)$ for some $c_H>0$, then
\begin{eqnarray}\label{uniform-radius}
 R(t)\le \max\left\{R(t_0), \frac{(1+\alpha)C_H^{\alpha/k}} {\alpha(1-\cos\t)c_H^{(\alpha+1)/k}} \right\}, \qquad t_0\le t<T_c.
\end{eqnarray}
\end{lem}
\begin{proof}
We introduce the function
\begin{eqnarray*}
    v(\zeta)\coloneqq \langle \zeta,E_{n+1}\rangle,\qquad \zeta\in \O_\t.
\end{eqnarray*}
By \eqref{normal-cap-support}--\eqref{def-ell}, we have
$\ell=1-\cos\t v$ and $u=\ell\bar u$.
Accordingly, \eqref{principal-radius-tensor} can be written as
\begin{eqnarray*}
 \tau_{ij}=\bar\n _i\bar\n _j u+u\bar g_{ij}.
\end{eqnarray*}
Since
\begin{eqnarray*}
\bar\n  v=E_{n+1}-v\zeta, \qquad |\bar\n  v|_{\bar g}^2=1-v^2, \qquad \bar\n ^2v=-v\bar g,
\end{eqnarray*}
together with \eqref{eqn:ell-bdary-interior}, we have
\begin{eqnarray*}
\bar\n ^2\ell=\cos\t v\bar g=(1-\ell)\bar g,\qquad\bar\n ^2\ell+\ell\bar g=\bar g.
\end{eqnarray*}
By \eqref{principal-radius-tensor} and \eqref{eqn:scalar-flow-H-k-intro}, we have
$\partial_t u=\ell(\phi-F)$. Consequently, 
\begin{eqnarray} \partial_t\tau_{ij} &=&\bar\n _i\bar\n _j\left(\ell(\phi-F)\right) +\ell(\phi-F)\bar g_{ij} \notag \\ &=&(\phi-F)\bar g_{ij} -\ell\bar\n _i\bar\n _j F-\ell_i\bar\n _j F-\ell_j\bar\n _i F.
\label{eq:tau-preliminary-evolution}
\end{eqnarray}
A direct computation shows 
\begin{eqnarray*}
 \bar\n _i F=-\alpha Q^{-\alpha-1}Q^{pq}\bar\n _i\tau_{pq}
\end{eqnarray*}
and
\begin{eqnarray*}
\bar\n _i\bar\n _j F&=&-\alpha Q^{-\alpha-1}Q^{pq} \bar\n _i\bar\n _j\tau_{pq}-\alpha Q^{-\alpha-1}Q^{pq,rs} \bar\n _i\tau_{pq}\bar\n _j\tau_{rs}\\&&+\alpha(\alpha+1)Q^{-\alpha-2}\left(Q^{pq}\bar\n _i\tau_{pq}\right) \left(Q^{rs}\bar\n _j\tau_{rs}\right).
\end{eqnarray*}

We next record the commutation formulae for the tensor
$\tau=\bar\n ^2u+u\bar g$, which is Codazzi on the unit sphere:
\begin{eqnarray*}
\bar\n _k\tau_{ij}=\bar\n _i\tau_{kj},
\end{eqnarray*}
and 
\begin{eqnarray*}
\bar\n _i\bar\n _j\tau_{pq}=\bar\n _p\bar\n _q\tau_{ij} +\bar g_{ij}\tau_{pq}-\bar g_{pq}\tau_{ij}-\bar g_{pj}\tau_{iq}+\bar g_{iq}\tau_{jp}.
\end{eqnarray*}
It follows \begin{eqnarray}\label{eqn:commutation-formula-tau-ij}
a^{pq}\bar\n _i\bar\n _j\tau_{pq} =a^{pq}\bar\n _p\bar\n _q\tau_{ij} -(a^{pq}\bar g_{pq})\tau_{ij} +(a^{pq}\tau_{pq})\bar g_{ij}.
\end{eqnarray}

Recall from \eqref{principal-radius-linearization} that $a^{pq}=\alpha\ell Q^{-\alpha-1}Q^{pq}$, the one-homogeneity property in \eqref{dual-Q-properties} yields 
\begin{eqnarray*}
Q^{pq}\tau_{pq}=Q,\qquad a^{pq}\tau_{pq}=\alpha\ell Q^{-\alpha}=\alpha\ell F.\end{eqnarray*}
Substituting the preceding identities into
\eqref{eq:tau-preliminary-evolution}, and using \eqref{eqn:commutation-formula-tau-ij}, we get     
\begin{eqnarray}
\partial_t\tau_{ij}&=&a^{pq}\bar\n _p\bar\n _q\tau_{ij} +\alpha\ell Q^{-\alpha-1}Q^{pq,rs} \bar\n _i\tau_{pq}\bar\n _j\tau_{rs} \notag \\&&-\alpha(\alpha+1)\ell Q^{-\alpha-2}Q^{pq}Q^{rs}
\bar\n _i\tau_{pq}\bar\n _j\tau_{rs} \notag\\&&+\alpha Q^{-\alpha-1}
\left(\ell_iQ^{pq}\bar\n _j\tau_{pq}+\ell_jQ^{pq}\bar\n _i\tau_{pq}\right) \notag \\ &&-(a^{pq}\bar g_{pq})\tau_{ij} +\left[\phi+(\alpha\ell-1) F\right]\bar g_{ij}.\label{eq:tau-exact-evolution}
\end{eqnarray} 
We next derive from \eqref{eq:tau-exact-evolution} a pointwise inequality needed at an interior spatial maximum point of $\lambda_{\max}$. To this purpose, at such a point, let $e_1$ be any unit eigenvector of $\tau$ corresponding to its largest eigenvalue, i.e., such that $\tau_{11} = \lambda_{\max}(\tau)$, and extend it to an orthonormal basis in which both $\tau$ and $a$ are diagonal.  This remains possible when the largest eigenvalue has multiplicity, because $DQ(\tau)$ is a scalar on each
eigenspace of $\tau$.  Denote 
\begin{eqnarray*}
Z\coloneqq Q^{pq}\bar\n _1\tau_{pq}.
\end{eqnarray*}
The concavity in \eqref{dual-Q-properties} implies
\begin{eqnarray*}
 Q^{pq,rs}\bar\n _1\tau_{pq}\bar\n _1\tau_{rs}\leq0.
\end{eqnarray*}
Moreover, when $i=j=1$, the first derivative terms in the second and third line of \eqref{eq:tau-exact-evolution} can be written in terms of $Z$ in the form
\begin{eqnarray*}
& &-\alpha(\alpha+1)\ell Q^{-\alpha-2}Z^2  +2\alpha\ell_1Q^{-\alpha-1}Z\\ &=&-\alpha(\alpha+1)\ell Q^{-\alpha-2}  \left(Z-\frac{Q\ell_1}{(\alpha+1)\ell}\right)^2+\frac{\alpha}{\alpha+1}\frac{\ell_1^2}{\ell} F \leq \frac{\alpha}{\alpha+1}\frac{\ell_1^2}{\ell} F.
\end{eqnarray*}
Together with
\begin{eqnarray*}
 \alpha\ell F=   \sum_p a^{pp}\tau_{pp},
\end{eqnarray*}
we obtain from \eqref{eq:tau-exact-evolution} that, in the direction
$e_1$,
\begin{eqnarray}
(\partial_t-a^{pq}\bar\n _p\bar\n _q )\tau_{11} \leq\sum_p a^{pp}(\tau_{pp}-\tau_{11})+\phi -\left(1-\frac{\alpha}{\alpha+1}\frac{\ell_1^2}{\ell}\right) F.
\label{eq:tau-max-direction}
\end{eqnarray}

We now consider the case of a boundary maximum point, including the case of possible multiple largest eigenvalues.  On $\partial\O_\t$, by \eqref{eqn:defn-eta-boundary}, the unit outward conormal is
\begin{eqnarray*}
    \eta=\frac{\cos\t \zeta-E_{n+1}}{\sin\t},
\end{eqnarray*}
and, for all tangential unit vector $\{e_a\}_{a=1}^{n-1}$ of $\partial\O_\t$, we have
\begin{eqnarray}\label{eqn:eta-bdry-weigarten-formula}
    \bar\n _{e_a}\eta=\cot\t e_a.
\end{eqnarray}
Together with \eqref{support-boundary-and-ell}, \eqref{eqn:eta-bdry-weigarten-formula} yields
\begin{eqnarray}\label{eqn:eta-mixed-radii-vanished}
\tau_{a\eta}=\bar\n ^2u(e_a,\eta)=e_a(u_\eta)-\langle\bar\n  u, \bar\n _{e_a}\eta\rangle=0.
\end{eqnarray}
 Differentiating $\tau(\eta,e_b)=0$ in the direction $e_a$
therefore yields 
\begin{eqnarray*}
0&=& (\bar\n _a\tau)_{\eta b} +\tau(\bar\n _{e_a}\eta,e_b) +\tau(\eta,\bar\n _{e_a}e_b)\\ &=& (\bar\n _a\tau)_{\eta b} +\cot\t \tau_{ab} -\cot\t \delta_{ab}\tau_{\eta\eta}.
\end{eqnarray*}
Using the Codazzi formula, we conclude that
\begin{eqnarray}
\tau_{a\eta}=0, \qquad\bar\n _\eta\tau_{ab} =\cot\t\left(\tau_{\eta\eta}\delta_{ab}-\tau_{ab}\right).
\label{eq:tau-boundary-tangential}
\end{eqnarray}

By taking the time derivative of the boundary condition in \eqref{eqn:scalar-flow-H-k-intro} and using the first equation, we obtain $\bar\n _\eta F=0$. Hence we get 
$$\bar\n _\eta Q=0 \qquad \text{ on } \p \O_\t,$$ which implies 
\begin{eqnarray*}
0=Q^{\eta\eta}\bar\n _\eta\tau_{\eta\eta} +\sum_{a=1}^{n-1}Q^{aa}\bar\n _\eta\tau_{aa}.
\end{eqnarray*}
Together with \eqref{eq:tau-boundary-tangential} and $Q^{\eta\eta}>0$, we derive 
\begin{eqnarray}
\bar\n _\eta\tau_{\eta\eta} =\cot\t\sum_{a=1}^{n-1}\frac{Q^{aa}}{Q^{\eta\eta}}\left(\tau_{aa}-\tau_{\eta\eta}\right).
\label{eq:tau-boundary-normal}
\end{eqnarray}
 
Suppose that $x_0\in\partial\O_\t$ is a spatial
maximum point of $\lambda_{\max}(\tau)$.  Let $E_R$ denote the eigenspace of $\tau(x_0)$ corresponding to $R=\lambda_{\max}(\tau(x_0))$.  We {claim} that,
as a quadratic-form inequality on the full largest eigenspace,
\begin{eqnarray}
(\bar\n _\eta\tau)\big|_{E_R}\leq 0.
\label{eq:tau-boundary-max-eigenspace}
\end{eqnarray}
In fact, if
$e\in E_R$ is a unit tangential vector, \eqref{eq:tau-boundary-tangential} implies
\begin{eqnarray*}
    (\bar\n _\eta\tau)(e,e) =\cot\t(\tau_{\eta\eta}-R) \leq0.
\end{eqnarray*}
If $\eta\in E_R$, it follows from \eqref{eq:tau-boundary-normal} that 
\begin{eqnarray*}
 (\bar\n _\eta\tau)(\eta,\eta) =\cot\t\sum_{a=1}^{n-1}\frac{Q^{aa}}{Q^{\eta\eta}} (\tau_{aa}-R)\leq0.
\end{eqnarray*}
It remains only to control the mixed block when both $e_a$ and $\eta$ lie in $E_R$.  In that case the function
\begin{eqnarray*}
 x\mapsto\tau_x(\eta,\eta),\qquad x\in\partial\O_\t,
\end{eqnarray*}
has a local maximum at $x_0$.  Furthermore, the connection term in its
tangential derivative vanishes, due to \eqref{eqn:eta-bdry-weigarten-formula} and \eqref{eqn:eta-mixed-radii-vanished}. 
Thus the Codazzi formula and tangential maximality imply 
\begin{eqnarray*}
 (\bar\n _\eta\tau)_{a\eta}=(\bar\n _a\tau)_{\eta\eta}=0.
\end{eqnarray*}
This proves \eqref{eq:tau-boundary-max-eigenspace}. 

\medskip 
Define the function
\begin{eqnarray*}
\rho(\zeta)\coloneqq \frac{v(\zeta)-\cos\t}{\sin\t}.
\end{eqnarray*}
It is easy to see that 
\begin{eqnarray*}
\rho=0\qquad\text{on }\partial\O_\t,\qquad \rho>0\qquad\text{in } \mathring{\O}_\t,
\end{eqnarray*}
and a direct calculation shows 
\begin{eqnarray}\label{eqn:rho-equation}
\bar\n _\eta\rho=-1 \qquad\text{on }\partial\O_\t, \qquad \bar\n ^2\rho=-\frac{v}{\sin\t}\bar g \qquad \text{ in } \O_\t. 
\end{eqnarray}
For $\varepsilon>0$, we define 
\begin{eqnarray*}
 S^\varepsilon\coloneqq \tau+\varepsilon\rho\bar g \qquad \text{ and } \quad  R_\varepsilon(t)\coloneqq \max_{{\O}_\t }\lambda_{\max}(S^\varepsilon(\cdot,t)).
\end{eqnarray*}
We \textbf{claim}: 
\begin{center}
every spatial maximum defining $R_\varepsilon(t)$ lies in the
interior.
\end{center} Indeed, if such a maximum occurred at a boundary point, say $x_0\in \partial \O_\t$, then
$\rho\geq0$ and $\rho(x_0)=0$ would imply
\begin{eqnarray*}
\lambda_{\max}(\tau(y,t))\leq\lambda_{\max}(S^\varepsilon(y,t)) \leq R_\varepsilon(t)=\lambda_{\max}(\tau(x_0,t))
\end{eqnarray*}
for every $y\in {\O}_\t$.  Thus $x_0$ would also be a spatial
maximum point of $\lambda_{\max}(\tau)$, and $S^\varepsilon$ and $\tau$ would have
the same largest eigenspace there.  For every unit vector $e$ in this eigenspace, \eqref{eq:tau-boundary-max-eigenspace} would imply 
\begin{eqnarray*}
(\bar\n _\eta S^\varepsilon)(e,e)=(\bar\n _\eta\tau)(e,e)-\varepsilon\leq-\varepsilon.
\end{eqnarray*}
This contradicts its maximality at $x_0$, and the
\textbf{claim} follows.

\medskip 
On the compact unit tangent sphere bundle, consisting of pairs
$x\in{\O_\t}$ and $e\in T_x\mathbb S^n$ with $|e|_{\bar g}=1$, we define
\begin{eqnarray*}
F_\varepsilon(x,e,t)\coloneqq S^\varepsilon_x(e,e).
\end{eqnarray*}
Then $R_\varepsilon(t)=\max F_\varepsilon(\cdot,\cdot,t)$ and it is well-known that the Dini derivative of $R_\varepsilon$ satisfies
\begin{eqnarray*}
D^+R_\varepsilon(t)=\limsup_{h\downarrow0}\frac{R_\varepsilon(t+h)-R_\varepsilon(t)}{h}\leq\max_{ \left\{F_\varepsilon(\cdot,\cdot,t)=R_\varepsilon(t) \right\}} \partial_tF_\varepsilon.
\end{eqnarray*}

Let $(x,e_1)$ be any maximizing pair for $R_{\varepsilon}$ at time $t$.  By the preceding \textbf{claim},
$x\in \mathring \O_\t$, and $e_1$ is a largest eigenvector of both
$S^\varepsilon$ and $\tau$.  Extend $e_1$ locally as a unit vector field with
$\bar\n  e_1=0$ at $x$. Then the scalar function
$S_{11}^\varepsilon =\tau_{11}+\varepsilon \rho$ has a spatial maximum value at $x$. Consequently,
\begin{eqnarray*}
a^{pq}\bar\n _p\bar\n _q S^\varepsilon_{11}\leq0.
\end{eqnarray*}
From \eqref{eqn:rho-equation}, we have 
\begin{eqnarray}\label{eqn:S-11-tau-11}
\left(\partial_t-a^{pq}\bar\n _p\bar\n _q \right)
S^\varepsilon_{11}=\left(\partial_t-a^{pq}\bar\n _p\bar\n _q \right)\tau_{11}+\varepsilon\frac{v}{\sin\t}\text{tr}_{\bar g}a,
\end{eqnarray}
and
\begin{eqnarray}\label{eqn:tau-pp-negative}
\tau_{pp}-\tau_{11}=S^\varepsilon_{pp}-S^\varepsilon_{11}\leq0.
\end{eqnarray}
We now estimate the coefficient in the last term of
\eqref{eq:tau-max-direction}.  Since
$v\in[\cos\t,1]$,
\begin{eqnarray*}
 \frac{|\bar\n \ell|^2}{\ell} =\frac{\cos^2\t(1-v^2)}{1-\cos\t v} \leq\cos^2\t.
\end{eqnarray*}
 Hence
\begin{eqnarray}
1-\frac{\alpha}{\alpha+1}\frac{\ell_1^2}{\ell}\geq\frac{1+\alpha\sin^2\t}{1+\alpha}>0.
\label{eq:ell-coefficient-positive}
\end{eqnarray}
Fix any $\widehat T<T_c$ and denote by $C_{\widehat T}$ an upper bound on the function $\frac{v}{\sin\t}\text{tr}_{\bar g}a$ on $\Omega_\t$ for $t \leq \widehat T$.
Taking into account \eqref{boundphi}, \eqref{eqn:S-11-tau-11},  \eqref{eqn:tau-pp-negative} and \eqref{eq:ell-coefficient-positive}, we obtain from
\eqref{eq:tau-max-direction} that  
\begin{eqnarray*} 
D^+R_\varepsilon(t)\leq C_H^{\alpha/k}+C_{\widehat T}\varepsilon, \qquad 0\leq t\leq\widehat T,
\end{eqnarray*}
which implies, for
$0\leq t\leq\widehat T$,
\begin{eqnarray*} 
R_\varepsilon(t) \leq R_\varepsilon(0)+ (C_H^{\alpha/k}+C_{\widehat T}\varepsilon)t.
\end{eqnarray*}
Since
\begin{eqnarray*}
0\leq R_\varepsilon(t)-R(t)\leq\varepsilon\|\rho\|_{C^0({\O}_\t)},
\end{eqnarray*}
by letting $\varepsilon \to 0$ we obtain \eqref{finite-time-radius}, by the arbitrariness of ${\widehat T}<T_c$.   

\medskip 
It remains to prove the second assertion \eqref{uniform-radius}.  Suppose that
$H_k\geq c_H>0$ everywhere on
${\O_\t}\times[t_0,T_c)$. For simplicity, we set
$F_-\coloneqq c_H^{\alpha/k}$ and $F_+\coloneqq C_H^{\alpha/k}$ to denote the bounds on the speed.
At a point where $\tau$ is diagonal, write
$Q^{pp}=\partial Q/\partial\tau_{pp}$.  By the concavity and one-homogeneity of
$Q$ and the normalization $Q(I)=1$, all recorded in
\eqref{dual-Q-properties},
\begin{eqnarray*}
1=Q(I)\leq Q(\tau)+DQ(\tau)\cdot (I-\tau)=\sum_pQ^{pp}.
\end{eqnarray*}
Since $1-\cos\t\leq\ell\leq1$ 
and $Q^{-\alpha-1}=H_k^{(\alpha+1)/k}$, it follows that
\begin{eqnarray}
 \sum_p a^{pp} =\alpha\ell Q^{-\alpha-1}\sum_pQ^{pp}\geq\alpha(1-\cos\t)F_-^{(\alpha+1)/\alpha} =\alpha(1-\cos\t)c_H^{(\alpha+1)/k}\eqqcolon \lambda_0>0.
\label{eq:trace-a-lower}
\end{eqnarray}
At a maximum point for $R_\varepsilon$, we have
\begin{eqnarray*}
    \tau_{11}=R_\varepsilon-\varepsilon\rho,
\end{eqnarray*}
and therefore
\begin{eqnarray*}
    \sum_pa^{pp}(\tau_{pp}-\tau_{11})
=\alpha\ell F-\tau_{11}\sum_pa^{pp}=\alpha\ell F-R_\varepsilon\sum_pa^{pp}
      +\varepsilon\rho\sum_pa^{pp}.
\end{eqnarray*}
Since $\tau>0$ and $\rho\geq0$, one has $R_\varepsilon>0$.
Dropping the favourable last term in \eqref{eq:tau-max-direction}, using
$\ell\leq1$, $\phi\leq F_+$, and
\eqref{eq:trace-a-lower}, and absorbing all
perturbation terms into $C'_{\widehat T}\varepsilon$, we obtain
\begin{eqnarray*}
D^+R_\varepsilon\leq (1+\alpha)F_+-\lambda_0R_\varepsilon+C'_{\widehat T}\varepsilon
\end{eqnarray*}
on every compact time interval $[t_0,\widehat T]\subset[t_0,T_c)$.
 It follows 
\begin{eqnarray*}
R_\varepsilon(t) \leq  e^{-\lambda_0(t-t_0)}R_\varepsilon (t_0) +\frac{(1+\alpha)F_++C'_{\widehat T}\varepsilon}{\lambda_0}\left(1-e^{-\lambda_0(t-t_0)}\right).
\end{eqnarray*}
Since $\widehat T<T_c$ is arbitrary, letting $\varepsilon\to 0 $
provides the sharper estimate
\begin{eqnarray*}
 R(t)\leq e^{-\lambda_0(t-t_0)}R(t_0)+\frac{(1+\alpha)F_+}{\lambda_0} \left(1-e^{-\lambda_0(t-t_0)}\right),
\end{eqnarray*}
and therefore
\begin{eqnarray*}
    R(t)\leq \max\left\{ R(t_0),\frac{(1+\alpha)F_+}{\lambda_0}\right\}.
\end{eqnarray*}
This proves \eqref{uniform-radius}, by definition of $\lambda_0$ and $F_+$.
\end{proof}

\begin{prop}\label{convexity pres}
The solution remains strictly convex throughout its maximal existence
interval $[0,T^*)$. Equivalently, $T_c=T^*$.
\end{prop}

\begin{proof}
On $[0,T_c)$, Lemma \ref{principal-radius-estimate} implies 
\begin{eqnarray*}
 \k _i(\cdot,t)\ge\frac1{R(0)+F_+t}.
\end{eqnarray*}
If $T_c<T^*$, smoothness at $T_c$ and the preceding positive lower bound
would preserve strict convexity on a longer interval, contradicting
\eqref{maximal-convex-time}.  Hence $T_c=T^*$.
\end{proof}
\begin{cor}\label{curvature bound}
For every $T<T^*$ there are constants
$0<\lambda_T\le\Lambda_T<\infty$ such that
\begin{eqnarray*}
 \lambda_T\le\k _i(\cdot,t)\le\Lambda_T, \qquad 0\le t\le T,~ 1\le i\le n.
\end{eqnarray*}
Indeed, one may take 
\begin{eqnarray*}
 \lambda_T\coloneqq \left(R(0)+F_+T \right)^{-1},\qquad \Lambda_T\coloneqq \frac{n}{k}C_H\lambda_T^{1-k}.
\end{eqnarray*}
If $F$ has a uniform positive lower bound, the constants can be chosen
independently of $T$.
\end{cor}

\begin{proof}
The lower bound follows from \eqref{finite-time-radius}.  If
$M=\max_i\k _i$ and $\k _i\ge\lambda_T$, positivity shows 
\begin{eqnarray*}
 H_k\ge\binom nk^{-1}\binom{n-1}{k-1} M\lambda_T^{k-1} =\frac{k}{n}M\lambda_T^{k-1}.
\end{eqnarray*}
Together with \eqref{H-k upper bdd}, this bounds $M$ from above.  If $F\ge F_->0$,
then \eqref{uniform-radius} yields a time-independent lower bound, and the same argument ensures a time-independent upper bound.
\end{proof}
\subsection{Long time existence}\ 

The preceding curvature estimates exclude curvature degeneration on any finite time interval. To rule out a finite maximal existence time, we use again the inverse Gauss map parametrisation. In these coordinates, the operator is concave with respect to the second derivatives, so Evans-Krylov's results give the Hölder estimates up to the boundary required to apply Schauder theory and to continue the solution.

\begin{thm}\label{unif est}
The smooth strictly convex solution of \eqref{flow-H_k} exists for all time $ t\ge 0$. 
\end{thm}

\begin{proof}
Suppose, to the contrary, that $T^*<\infty$.  Estimate
\eqref{finite-time-radius} implies 
\begin{eqnarray*}
 \k _i(\cdot,t)\ge\lambda_*\coloneqq (R(0)+F_+T^*)^{-1}>0, 
 \qquad  0\le t<T^*.
\end{eqnarray*}
The proof of Corollary \ref{curvature bound}, with $\lambda_T$ replaced
by $\lambda_*$, and Tso's bound  yields a uniform upper bound for every
principal curvature.  Thus the principal curvatures remain in a compact
subset of $\Gamma_+$ on $[0,T^*)$.

By the inverse Gauss map parametrization domain \eqref{normal-Gauss-domain}, $\bar u\coloneqq u/\ell$ satisfies 
\begin{eqnarray}\label{uniformly-parabolic-q-equation}
\left\{
\begin{array}{llll}
\partial_t \bar u &=&\phi-
 \left[Q\left(\bar\n ^2(\ell \bar u)+\ell \bar u\bar g\right)\right]^{-\alpha}   \quad &
\hbox{ in } \quad  \O_\t\times [0,T^*),\\
 \bar\n _\eta \bar u  &=& 0
\quad  & \hbox{ on } 
\quad \partial \O_\t \times [0,T^*),\\
  \bar u (\cdot,0)  &=&  u_0(\cdot) /\ell 
\quad  & \hbox{ in } \quad   \O_\t .
\end{array} \right.
\end{eqnarray}
The two-sided principal curvature bounds and $\ell\ge1-\cos\t>0$ imply that
the linearisation \eqref{principal-radius-linearization} is uniformly
elliptic.  The right-hand side is concave in the radius tensor because
$Q$ is concave and the scalar function $r\mapsto-r^{-\alpha}$ is
increasing and concave.  Also $$|\partial_t \bar u|=|\phi-F|\le2F_+,$$ so $ \bar u$ has a
finite $C^0$ bound up to $T^*$.  Since
$\tau=\bar\n ^2(\ell \bar u)+\ell \bar u\bar g$ is uniformly bounded, the
$C^0$ bound of $\bar u$ and interpolation yield a uniform $C^2$
bound for $\bar u$.

Denote
\begin{eqnarray*}
 b(t)\coloneqq \int_0^t\phi(s) ds,
 \qquad \wt  u \coloneqq  \bar u-b(t).
\end{eqnarray*}
By \eqref{eqn:ell-bdary-interior}, 
\begin{eqnarray*}
 \bar\n ^2(\ell \bar u)+\ell \bar u\bar g =\bar\n ^2(\ell\wt  u )+\ell\wt  u \bar g  +b(t)\bar g.
\end{eqnarray*}
It follows that $\wt  u $ satisfies the scalar equation with a homogeneous Neumann boundary condition
\begin{eqnarray*}
\left\{
\begin{array}{llll}
\partial_t  \wt  u &=&-\left[Q\left(
 \bar\n ^2(\ell\wt  u )+\ell\wt  u \bar g
 +b(t)\bar g\right)\right]^{-\alpha}  \quad &
\hbox{ in } \quad   \O_\t\times [0,T^*),\\
\bar\n _\eta \wt  u  &=& 0
\quad  & \hbox{ on } \quad \partial \O_\t \times [0,T^*),\\
  \wt u (\cdot,0)  &=&  u_0(\cdot) /\ell 
\quad  & \hbox{ in } \quad   \O_\t .
\end{array} \right.
\end{eqnarray*}
Since $0<\phi\le F_+$, the coefficient $b(t)$ is uniformly Lipschitz on
$[0,T^*)$.  The transformed operator therefore has controlled time dependence, while retaining concavity and the same ellipticity constants as \eqref{uniformly-parabolic-q-equation}.

Applying the global boundary Evans--Krylov estimate for
uniformly parabolic concave equations with a uniformly oblique boundary condition, see \cite[Theorems 6.1, 6.4 and 6.5]{Dong} and \cite[Theorem 5]{Ura}, yields a uniform $C^{2,\beta}$ estimate. Parabolic oblique Schauder estimates \cite[Theorem 14.23]{Lie}, followed by differentiation of the equation,
then yield bounds of every order.  The term $\phi(t)$ is constant in space and, by the $C^{2,\beta}$ estimate, it is H\"older continuous in time, hence the original equation may be used in the Schauder bootstrap. Passing to the limit as $t\nearrow T^*$ and applying short time existence extends the solution beyond $T^*$; we reach a contradiction.
\end{proof}
\section{Hausdorff and smooth convergence}
\label{sec-convergence}

In this section we conclude the proof of our main theorem by showing that the smooth strictly convex solution of \eqref{flow-H_k}, which remains convex and exists globally by the results of the previous section, converges smoothly to a spherical cap as $t \to +\infty$. As explained in the introduction, our strategy will be to first prove weak convergence along a sequence of times, then to show that the weak limit is a spherical cap and finally that the convergence holds for the whole flow and is smooth. The procedure is similar to the one in \cite{AW21} in the case of closed hypersurfaces: we will need some adaptations to the capillary setting, and in particular we will make essential use of the capillary rigidity statement in Theorem \ref{thm2} to identify the weak limit.

\subsection{Vanishing curvature oscillation}\ \medskip

We first extract quantitative information from the monotonicity of $\mathcal I_{k,\t}$ in \eqref{cap iso ratio}. We recall that $q_k$ is given by \eqref{eq-qk-convergence-section}.
\begin{lem}\label{lem-vanishing-dissipation}
There is a sequence $t_j\to\infty$ such that
\begin{eqnarray}\label{eq-L2-Hk-qk}
 \int_{\S_{t_j}}(H_k-q_k(t_j))^2 dA_{t_j}\to 0.
\end{eqnarray}
\end{lem}

\begin{proof}
Denote $p\coloneqq \alpha/k$.  The monotonicity formula in the proof of Proposition \ref{montonicity-prop} yields 
\begin{eqnarray}\label{eq-I-dissipation}
 -\frac{d}{dt}\cI_{k,\t}(\wh\S_t) =a(t)\int_{\S_t}\g_\t(\nu)  (H_k-q_k) \left(H_k^p-q_k^p \right) dA_t,
\end{eqnarray}
where
\begin{eqnarray*}
 a(t) \coloneqq(n+1-k) \frac{\cV_{k,\t}(\wh\S_t)^{n+1}}      {\cV_{0,\t}(\wh\S_t)^{n-k+2}q_k(t)}.
\end{eqnarray*}
The two-sided estimate \eqref{q-k bound}, the volume bounds supplied by
Proposition \ref{bound outer-inner radius}, and the preservation of
$\cV_{k,\t}(\wh\S_t)$ by Proposition \ref{montonicity-prop} yield constants $a_-,a_+>0$ such that
\begin{eqnarray}\label{eq-a-two-sided}
 a_-\leq a(t)\leq a_+, \qquad 0<q_-\leq q_k(t)\leq q_+.
\end{eqnarray}
Since $\cI_{k,\t}(\wh\S_t)$ is non-increasing and bounded from below by \eqref{capillary iso ineq}, the right-hand side of
\eqref{eq-I-dissipation} is integrable in time.  Hence there are times
$t_j\to\infty$ for which
\begin{eqnarray}\label{eq-dissipation-to-zero}
 \int_{\S_{t_j}}\g_\t(\nu)
 (H_k-q_k)(H_k^p-q_k^p) dA_{t_j}\to 0.
\end{eqnarray}

By Proposition \ref{H-k upper bdd prop}, $0\leq H_k\leq C_H$.  On the compact
set $(x,y)\in [0,C_H]\times[q_-,q_+]$, the quotient
\begin{eqnarray*}
 \frac{(x^p-y^p)(x-y)}{(x-y)^2},
\end{eqnarray*}
extended by $py^{p-1}$ on the diagonal, has a strictly positive minimum.
Consequently,
\begin{eqnarray*}
 (x^p-y^p)(x-y)\geq c_p(x-y)^2
 \qquad\text{ for } (x,y)\in[0,C_H]\times [q_-,q_+].
\end{eqnarray*}
Combining this inequality with \eqref{eq-dissipation-to-zero} and the
positive lower bound for $\g_\t$ proves \eqref{eq-L2-Hk-qk}.
\end{proof}
\subsection{Hausdorff convergence}\  \medskip

We now combine the vanishing curvature oscillation from the preceding subsection with weak continuity and rigidity of the capillary curvature measures.  Let $d_{\mathrm H}$ denote the Euclidean Hausdorff distance.

\begin{prop}\label{prop-subsequential-cap-convergence}
Let $t_j$ be the sequence in Lemma \ref{lem-vanishing-dissipation}.  After
passing to a subsequence, there are $z_j\in\partial\RR^{n+1}_+$ such that
\begin{eqnarray}\label{eq-subsequence-Hausdorff-cap}
 \wh\S_{t_j}-z_j\to 
 \wh{\C_{R,\t}}
 \qquad\text{ in }d_{\mathrm H},
\end{eqnarray}
where
\begin{eqnarray}\label{eq-limit-radius}
 R\coloneqq \left(\frac{\cV_{k,\t}(\wh\S_0)}{\btheta}\right)^{\!1/(n+1-k)}.
\end{eqnarray}
\end{prop}

\begin{proof}
Choose $y_j\in\partial\RR^{n+1}_+$ to be the centre of an inscribed spherical cap of
$\wh\S_{t_j}$.  Proposition \ref{bound outer-inner radius} provides a fixed positive lower bound for the radius of this cap and a fixed upper bound for
the diameter of $\wh\S_{t_j}$.  Thus the translated capillary convex bodies
\begin{eqnarray*}
 K_j\coloneqq \wh\S_{t_j}-y_j
\end{eqnarray*}
contain a fixed spherical cap and are contained in a fixed Euclidean ball. Blaschke's
selection theorem implies, after passing to a subsequence,
\begin{eqnarray*} 
 K_j\to  K_\infty,
\end{eqnarray*}
in Hausdorff distance, where $K_\infty$ has non-empty interior.  By
Lemma \ref{lem-relaxed-capillary-class}, $K_\infty\in\mathcal H_\t$.

Passing to a further subsequence, assume $q_k(t_j)\to q_\infty$.  The two-sided estimate in \eqref{eq-a-two-sided} yields  $q_\infty>0$.  For every
$f\in C_b(\ol{\RR^{n+1}_+})$, property 
\eqref{eq-cap-curv-smooth-density} and the Cauchy--Schwarz inequality imply 
\begin{align*}
 &\left|\int_{\RR^{n+1}_{+}} f dC_{n-k,\t}(K_j)   -q_k(t_j)\int_{\RR^{n+1}_{+}} f dC_{n,\t}(K_j)\right|  \leq \|f\|_{L^\infty} \int_{\S_{t_j}}\g_\t|H_k-q_k(t_j)| dA_{t_j} \notag\\ &\quad\leq \|f\|_{L^\infty} \left(\int_{\S_{t_j}}\g_\t dA_{t_j}\right)^{1/2} \left(\int_{\S_{t_j}}\g_\t \left(H_k-q_k(t_j) \right)^2 dA_{t_j}\right)^{1/2} \to 0.                  
\end{align*}
Here the first factor is uniformly bounded because it equals
$(n+1)\cV_{1,\t}(\wh\S_{t_j})$.  The weak continuity of the capillary
curvature measures, Proposition \ref{prop-cap-curv-weak-continuity}, now
implies
\begin{eqnarray}\label{eq-limit-curvature measure-relation}
 C_{n-k,\t}(K_\infty,\cdot) =q_\infty C_{n,\t}(K_\infty,\cdot).
\end{eqnarray}
We recall that the weak continuity property depends crucially on the way we have defined the weak capillary curvature measures on the relaxed class $\mathcal H_\t$, so that the contribution of possible contact edge defect mass is retained in the limit.

Applying Theorem \ref{thm2} 
to \eqref{eq-limit-curvature measure-relation}, yields
\begin{eqnarray*}
 K_\infty=z_*+q_\infty^{-1/k}\wh\C_\t,
\end{eqnarray*}
for some $z_*\in \partial\mathbb{R}^{n+1}_+$.  Finally, the continuity and homogeneity
of mixed volumes and $\cV_{k,\t}(\wh\S_t)=\cV_{k,\t}(\wh\S_0)$ yield 
\begin{eqnarray*}
 \cV_{k,\t}(\wh\S_0)=\cV_{k,\t}(K_\infty) =\btheta q_\infty^{-(n+1-k)/k}.
\end{eqnarray*}
Thus $q_\infty=R^{-k}$ with $R$ as in \eqref{eq-limit-radius}.  Replacing
$y_j$ by $z_j\coloneqq y_j+z_*$ now yields 
\eqref{eq-subsequence-Hausdorff-cap}.
\end{proof}

We next show that the convergence to a spherical cap, possibly up to translations, occurs along the whole flow $\S_t$ as $t \to +\infty$ and not just along a subsequence. The property is an easy consequence of the monotonicity of the isoperimetric ratio and of the Alexandrov-Fenchel inequalities.

Define the distance to the horizontal translation orbit of the limiting spherical cap by
\begin{eqnarray*}
 \delta_\t(K)\coloneqq  \inf_{z\in\partial\RR^{n+1}_+}d_{\mathrm H} \left(K,z+\wh{\C_{R,\t}}\right).
\end{eqnarray*}

\begin{lem}\label{lem-convergence-mod-translations}
There holds
\begin{eqnarray}\label{eq-mod-translation-convergence}
 \delta_\t(\wh\S_t)\to 0 \qquad\text{as }t\to+\infty.
\end{eqnarray}
\end{lem}
\begin{proof}
Proposition \ref{prop-subsequential-cap-convergence} and continuity of mixed volumes show that along the sequence $t_j$ the capillary isoperimetric ratio
converges to its sharp lower bound.  Since this ratio is non-increasing,
\begin{eqnarray}\label{eq-I-to-sharp-value}
 \cI_{k,\t}(\wh\S_t)\to  \cI_{k,\t}(\wh{\C_{R,\t}}).
\end{eqnarray}
We argue by contradiction to prove \eqref{eq-mod-translation-convergence}.
If not, there would be
$s_j\to\infty$ and $\varepsilon_0>0$ such that
$\delta_\t(\wh\S_{s_j})\geq\varepsilon_0$.  Translate each
$\wh\S_{s_j}$ by the centre of an inscribed spherical cap.  The same Blaschke argument as above yields a Hausdorff limit $K$.  By continuity of mixed volumes and
\eqref{eq-I-to-sharp-value}, $K$ attains equality in the capillary
Alexandrov--Fenchel inequality \eqref{af ineq-k-l} with $l=0$.  Its equality characterization implies 
$K=z+\wh{\C_{R,\t}}$, contradicting
$\delta_\t(\wh\S_{s_j})\geq\varepsilon_0$. Hence the assertion \eqref{eq-mod-translation-convergence} follows.
\end{proof}

We now want to show that our hypersurfaces converge to a spherical cap with fixed centre, with no need to compose with horizontal translations. To this purpose, similarly to \cite[Theorem 6.4]{AW21} and \cite[Theorem 3.9]{SW24}, we use the technique introduced by Chow--Gulliver \cite{Chow1997} based on Alexandrov reflection. To deal with capillary hypersurfaces, we only consider reflections across vertical hyperplanes. For a horizontal unit vector
$e\in \SS^n\cap \p\RR^{n+1}_+$ and $\lambda\in\RR$, let $\mathscr R_{e,\lambda}$ be the reflection across the
vertical hyperplane $\{x:\langle x,e\rangle=\lambda\}$.  For a capillary convex body $K$, we define
\begin{eqnarray*}
 && \lambda^+(e,K)\coloneqq \inf \left\{\lambda: \mathscr R_{e,\lambda}\left(K\cap \{\langle x,e\rangle>\lambda\}\right)\subset K\right\},\\&&  \lambda^-(e,K)\coloneqq -\lambda^+(-e,K),
\end{eqnarray*}
and abbreviate $$\lambda^\pm(e,t)\coloneqq \lambda^\pm(e,\wh\S_t)\qquad \text{ for } t\geq 0.$$

A fundamental property of hyperplane reflection, see \cite[Theorem 2.2]{Chow1997}, is that it is preserved for later times by a parabolic curvature flow under very general hypotheses, so that the above defined quantities $\lambda^\pm(e,t)$ are monotone. We give here a detailed proof of the analogous property in the capillary setting, which takes into account the presence of the boundary.
\begin{lem}
\label{lem-capillary-reflection-comparison}
For every horizontal unit vector $e$, $\lambda^+(e,t)$ is non-increasing
and $\lambda^-(e,t)$ is non-decreasing.
\end{lem}
\begin{proof}
For any horizontal unit vector $e$ and $\zeta \in \RR^{n+1}$, we define
\begin{eqnarray*}
 S_e\zeta\coloneqq\zeta-2\langle\zeta,e\rangle e,
 \qquad q_e(\zeta)\coloneqq\langle\zeta,e\rangle,
 \qquad \O_\t^e\coloneqq\O_\t\cap\{q_e>0\}.
\end{eqnarray*}
Thus $$\mathscr R_{e,\lambda}x=S_ex+2\lambda e.$$ We first express
reflected inclusion in terms of support functions. Let $\pi_e$ be the
orthogonal projection onto $e^\perp$ and write the chord of \(K\) parallel to \(e\) as 
\begin{eqnarray*}
 K\cap(y+\RR e)= \left\{y+se: a(y)\leq s\leq b(y) \right\}, \qquad y\in\pi_eK.
\end{eqnarray*}
Reflected inclusion is equivalent to $a(y)+b(y)\leq2\lambda$ for every
$y$. Indeed, if $b(y)>\lambda$, this is exactly the condition that the
reflected right endpoint remains in the parallel chord; if $b(y)\leq\lambda$,
the inequality is automatic. Equivalently, with
$L_-\coloneqq\{-se:s\geq0\}$,
\begin{eqnarray*}
 K+L_-\subset\mathscr R_{e,\lambda}K+L_-.
\end{eqnarray*}
Taking support functions yields
$h_K(\zeta)\leq h_K(S_e\zeta)+2\lambda q_e(\zeta)$ for $q_e(\zeta)\geq0$.

For $K\in\mathcal K_\t$, it suffices to check this inequality on
$\O_\t$. To see this, write $\zeta_\varphi=\sin\varphi \omega+\cos\varphi E_{n+1}$, with $\omega\in P\cap\SS^n$. For $\t\leq\varphi\leq\pi$,
\begin{eqnarray}\label{eq:reflection-support-extension}
 h_K(\zeta_\varphi) =\frac{\sin\varphi}{\sin\t}h_K(\zeta_\t).
\end{eqnarray}
In fact,
$\zeta_\varphi=(\sin\varphi/\sin\t)\zeta_\t
+(\sin(\t-\varphi)/\sin\t)E_{n+1}$, and a supporting point
with normal $\zeta_\t$ lies in $P$. Since $K\subset\overline{\RR^{n+1}_+}$,
this proves \eqref{eq:reflection-support-extension}. The same factor relates $q_e(\zeta_\varphi)$
to $q_e(\zeta_\t)$. Consequently,
\begin{eqnarray}\label{eq-reflection-support-criterion}
 \mathscr R_{e,\lambda}(K\cap\{\langle x,e\rangle>\lambda\})\subset K
 \quad\Longleftrightarrow\quad
 h_K(S_e\zeta)+2\lambda q_e(\zeta)-h_K(\zeta)\geq0
 \quad(\zeta\in\O_\t^e).
\end{eqnarray}

We now use the inverse Gauss map parametrization and the notation of
Section \ref{subsec-support-Gauss}. For a fixed $\lambda$, set
\begin{eqnarray*}
 u_0^\lambda(\zeta,t)\coloneqq u_0(S_e\zeta,t)+2\lambda q_e(\zeta),  \qquad \bar u_0^\lambda\coloneqq\frac{u_0^\lambda}{\ell}, \qquad w\coloneqq\bar u_0^\lambda-\bar u_0.
\end{eqnarray*}
Horizontal reflection preserves $\ell$ and $\O_\t$, while
\begin{eqnarray*}
 \bar\n ^2q_e+q_e\bar g=0 \qquad \text{ in } \Omega_\t,  \qquad\quad  \bar\n _\eta q_e=\cot\t q_e \quad\hbox{on }\partial\O_\t.
\end{eqnarray*}
Thus $\bar u_0^\lambda$ satisfies the same scalar flow  \eqref{eqn:scalar-flow-H-k-intro} and Neumann boundary condition as $\bar u_0$, with the
same function $\phi(t)$. Denote 
\begin{eqnarray*}
 \tau^\lambda\coloneqq\mathfrak R[\bar u_0^\lambda], \qquad \tau_s\coloneqq(1-s)\tau+s\tau^\lambda, \qquad \wt  a^{ij}\coloneqq \alpha\ell\int_0^1Q(\tau_s)^{-\alpha-1}Q^{ij}(\tau_s) ds.
\end{eqnarray*}
The tensors $\tau$ and $\tau^\lambda$ are positive definite. Subtracting
their scalar equations of support functions and using
\eqref{eqn:ell-bdary-interior} implies 
\begin{eqnarray}\label{eq-reflection-difference-equation}
 \partial_tw=\wt  a^{ij}\bar\n _i\bar\n _jw +2\wt  a^{ij}(\bar\n _i\log\ell)\bar\n _jw +c_e w\eqqcolon \mathscr L (w), 
\end{eqnarray}where $c_e\coloneqq\ell^{-1}\wt  a^{ij}\bar g_{ij}$. 
Moreover,
\begin{eqnarray*}
 \bar\n _\eta w=0 \qquad\hbox{on }\partial\O_\t\cap\{q_e>0\} \quad\text{ and } \qquad w=0  \qquad\hbox{on }\O_\t\cap\{q_e=0\}.
\end{eqnarray*}

On every finite interval $[t_0,T]$, the coefficients in
\eqref{eq-reflection-difference-equation} are bounded and uniformly
elliptic. Suppose $w(\cdot,t_0)\geq0$ on $\O_\t^e$ and choose
$M>\sup c_e$. For $\varepsilon>0$, consider
\begin{eqnarray}\label{eqn-defn-V}
V (\zeta,t)\coloneqq e^{-M(t-t_0)}w+\varepsilon.
\end{eqnarray}
It follows from \eqref{eq-reflection-difference-equation} that
\begin{eqnarray}\label{eq-reflection-difference-equation-1}
 \partial_t V =   \mathscr{L} (V) -MV  +\varepsilon(M-c_e),
\end{eqnarray}and $V(\zeta, t_0)\geq \varepsilon>0$. 
Suppose that $V$ first
vanishes at $(p,t_*)$. Then $V\geq0$ for all $t\in [t_0,t_*]$ and
$V(p,t_*)=0$. If $p$ is an interior point, then 
\begin{eqnarray}\label{eqn:V-gradient-Hessian}
\bar\n  V(p)=0, ~~\qquad ~~\bar\n ^2 V(p)\geq 0.
\end{eqnarray}If $p\in  \partial\O_\t\cap\{q_e>0\}$, then \eqref{eqn:V-gradient-Hessian} also holds due to its homogeneous Neumann boundary condition. Such a zero point cannot lie on $\{q_e=0\}$,
including its intersection with $\partial\O_\t$, since
$V=\varepsilon$ there. Eqs. ~\eqref{eq-reflection-difference-equation-1} and \eqref{eqn:V-gradient-Hessian}
therefore imply $$\partial_tV (p, t_*) \geq(M-c_e)\varepsilon>0,$$ a contradiction to $\partial_t V(p,t_*)\leq 0$. Hence $V>0$, and letting $\varepsilon\to 0$ in \eqref{eqn-defn-V} proves $w\geq0$ on $[t_0,T]$.

By \eqref{eq-reflection-support-criterion}, every reflection plane
admissible at $t_0$ remains admissible at later times. Taking the infimum proves that $\lambda^+(e,t)$ is non-increasing. Applying the same argument to $-e$ proves the assertion for $\lambda^-(e,t)$.
\end{proof}
\begin{lem}\label{lem-reflection-threshold-continuity}
Suppose $K_j\in\mathcal K_\t$, $z_j\in \partial\RR^{n+1}_+$, and
\begin{eqnarray*}
 d_{\mathrm H}\left(K_j, \widehat{\mathcal C_{R,\t}} +z_j\right) \to 0.
\end{eqnarray*}
Then, for every horizontal unit vector $e$,
\begin{eqnarray*}
 \lambda^\pm(e,K_j)-\langle z_j,e\rangle\to 0 .
\end{eqnarray*}
\end{lem}

\begin{proof}
By translation, it suffices to take $z_j=0$. For
$K\in\mathcal K_\t$ close to $\widehat{\mathcal C_{R,\t}}$, denote 
\begin{eqnarray*}
 \varepsilon\coloneqq d_{\mathrm H}
 (K,\widehat{\mathcal C_{R,\t}}),
 \qquad \delta\coloneqq\frac{\varepsilon}{1-\cos\t}<\frac R2.
\end{eqnarray*}
Since $\ell\geq1-\cos\t$, support function comparison and
\eqref{eq-capillary-support-representation} yield 
\begin{eqnarray*}
 \widehat{\mathcal C_{R-\delta,\t}}\subset K \subset\widehat{\mathcal C_{R+\delta,\t}}.
\end{eqnarray*}
Using the chord notation from the preceding proof, we have
\begin{eqnarray}\label{eq-reflection-threshold-fibres}
 \lambda^+(e,K)=\sup_{y\in\pi_eK}\frac{a(y)+b(y)}2, \qquad \lambda^-(e,K)=\inf_{y\in\pi_eK}\frac{a(y)+b(y)}2.
\end{eqnarray}
For $y\in\pi_eK$, we denote $h=\langle y,E_{n+1}\rangle\geq 0$ and
\begin{eqnarray*}
 d_\pm(y)\coloneqq(R\pm\delta)^2\sin^2\t -2(R\pm\delta)\cos\t h-|y|^2.
\end{eqnarray*}
The outer spherical cap implies 
$[a(y),b(y)]\subset[-\sqrt{d_+(y)},\sqrt{d_+(y)}]$; if $d_-(y)\geq0$,
the chord also contains
$[-\sqrt{d_-(y)},\sqrt{d_-(y)}]$. Since
\begin{eqnarray*}
 d_+(y)-d_-(y) =4\delta(R\sin^2\t-h\cos\t) \leq4R\delta\sin^2\t,
\end{eqnarray*}
both cases $d_-(y)\geq0$ and $d_-(y)<0$ yield
\begin{eqnarray*}
 \left|\frac{a(y)+b(y)}2\right| \leq 2\sin\t\sqrt{R\delta}.
\end{eqnarray*}
Together with \eqref{eq-reflection-threshold-fibres}, this proves
$|\lambda^\pm(e,K)|\leq2\sin\t\sqrt{R\delta}$. Applying the
estimate to $K_j$ completes the proof.
\end{proof}

\begin{thm}\label{thm-Hausdorff-convergence}
There exists $z_\infty\in \partial\RR^{n+1}_+$ such that the capillary convex bodies $\widehat \Sigma_t$ enclosed by the solution of \eqref{flow-H_k} converge as $t \to +\infty$ in Hausdorff distance to the spherical cap body
\begin{eqnarray*} \widehat{\mathcal C_{R,\t}} + z_\infty, \qquad    R\coloneqq \left(\frac{\mathcal V_{k,\t}(\widehat\S_0)} {\btheta}\right)^{1/(n+1-k)}.
\end{eqnarray*}
\end{thm}

\begin{proof}
By Lemma \ref{lem-convergence-mod-translations}, we can choose $z(t)\in \partial\RR^{n+1}_+$ such
that $$d_{\mathrm H}(\wh\S_t,\widehat{\mathcal C_{R,\t}} + z(t))\to 0.$$
Applying Lemma \ref{lem-reflection-threshold-continuity} yields  
\begin{eqnarray*}
 \lambda^\pm(e,t)-\langle z(t),e\rangle\to 0.
\end{eqnarray*}
In particular, this implies that $\lambda^+(e,t)-\lambda^-(e,t) \to 0$. By definition $\lambda^-(e,t) \leq \lambda^+(e,t)$. In addition, by Lemma \ref{lem-capillary-reflection-comparison} $\lambda^-(e,t)$ and $\lambda^+(e,t)$ are monotone increasing and decreasing respectively. These properties imply that they both converge to some finite limit, and $\langle z(t),e\rangle$ tends to this limit as well. 
Applying this to a horizontal orthonormal basis shows that 
$z(t)\to z_\infty\in \partial\RR^{n+1}_+$. Together with the triangle inequality, this proves 
\begin{eqnarray*}
 d_{\mathrm H}\left(\widehat\S_t,\widehat{\mathcal C_{R,\t}} + z_\infty \right)\to 0 \qquad \hbox{ as } ~t\to+\infty,
\end{eqnarray*}
with $R$ given by \eqref{eq-limit-radius}. This completes our proof.
\end{proof}

\subsection{Uniform positive lower bound for
\texorpdfstring{$H_k$}{Hk}} 
\ \medskip

In this subsection we prove curvature bounds on our solution which are uniform in time, and therefore imply smooth convergence as $t \to +\infty$. The main step is to obtain a positive lower bound on the speed of our flow. To this purpose, we adapt the maximum principle argument by Andrews-Wei \cite[Proposition 7.1]{AW21}, which is in turn inspired by an estimate by Smoczyk \cite[Proposition 4]{smoczyk1998}. A crucial ingredient in \cite{AW21} is the prior knowledge that the solution converges weakly to a round profile. When extending the argument to our setting, we use the property that the capillary support function is constant on the limiting cap and satisfies the Neumann boundary condition, allowing the maximum principle argument to include contact boundary points. All calculations are made on the Gauss map parametrization domain $\O_\t$. For every $z\in \partial\RR^{n+1}_+$, recall that
\begin{eqnarray}\label{eq-q-time}
\left\{
\begin{array}{llll}
\partial_t \bar u_z &=&\phi- \left[Q\left(\bar\n ^2(\ell \bar u_z)+\ell \bar u_z\bar g\right)\right]^{-\alpha}   \quad & \hbox{ in } \quad  \O_\t\times [0,+\infty),\\ \bar\n _\eta \bar u_z  &=& 0\quad  & \hbox{ on }  \quad \partial \O_\t \times [0,+\infty),\\ \bar u_z (\cdot,0)  &=& ( u_0(\cdot)-\<z,\cdot\>) /\ell \quad  & \hbox{ in } \quad   \O_\t .
\end{array} \right.
\end{eqnarray}
\begin{prop}\label{prop-Hk-positive-lower-bound}
There exists a positive constant $c_*$, depending only on  $n,k,\alpha,\t$ and the initial datum, such that
\begin{eqnarray}\label{eq-Hk-positive-lower-bound}
 H_k\geq c_* \qquad\hbox{on }M\times[0,\infty).
\end{eqnarray}
\end{prop}
\begin{proof}
Take $z=z_\infty$ and write $\bar u=\bar u_{z_\infty}$. By
Theorem \ref{thm-Hausdorff-convergence} and the support function
characterization of Hausdorff distance,
\begin{eqnarray}\label{eq-q-C0-to-R}
 \|\bar u(\cdot,t)-R\|_{C^0(\O_\t)} \leq\frac{d_{\mathrm H}(K_t,z_\infty+
 \widehat{\mathcal C_{R,\t}})}{1-\cos\t} \to 0.
\end{eqnarray}
Let $0<\phi_-\leq\phi(t)\leq\phi_+$ be the bounds from
Proposition \ref{phi bounds}. With $a^{ij}$ as in
\eqref{principal-radius-linearization}, define
\begin{eqnarray*}
 b\coloneqq\ell^{-1}a^{ij}\bar g_{ij}>0, \qquad
 \mathscr P\coloneqq\partial_t-a^{ij}\bar\n _i\bar\n _j -2a^{ij}(\bar\n _i\log\ell)\bar\n _j.
\end{eqnarray*}
The identities $\tau=\mathfrak R[\bar u]$ and
$Q^{ij}\tau_{ij}=Q$ yield 
\begin{eqnarray}\label{eq-P-G-q}
 \mathscr PF=-b(\phi-F), \qquad \mathscr P\bar u=\phi-(1+\alpha)F+b\bar u.
\end{eqnarray}
Indeed, $\partial_t\tau=\phi\bar g-\mathfrak R[F]$, so the first
identity follows by differentiating $F=Q(\tau)^{-\alpha}$, while the second follows by expanding $\mathfrak R[\bar u]$. Differentiating the boundary condition in \eqref{eq-q-time} also implies $\bar\n _\eta F=0$ on $\partial\O_\t$.

Choose $t_0$ so large that $\bar u\geq R/2$ for $t\geq t_0$, and denote 
\begin{eqnarray*}
 \delta_*\coloneqq\frac{R}{4(1+\alpha)\phi_+}.
\end{eqnarray*}
For $t_1\geq t_0$ and $t\in[t_1,t_1+\delta_*]$, we denote 
\begin{eqnarray*}
 \delta(t) \coloneqq t-t_1,\qquad \Phi_{t_1}(t)\coloneqq\int_{t_1}^t\phi(s) ds,\qquad \mathcal J\coloneqq(1+\alpha)\delta(t) F-\Phi_{t_1}+\bar u.
\end{eqnarray*}
By \eqref{eq-P-G-q},
\begin{eqnarray*}
 \mathscr P\mathcal J =b \left[ \bar u-(1+\alpha)\delta(t) (\phi-F)\right] \geq0, \qquad \bar\n _\eta\mathcal J |_{\partial\O_\t}=0,
\end{eqnarray*}
because the expression in braces is at least
$R/2-(1+\alpha)\delta_*\phi_+=R/4$. The Neumann minimum principle
therefore yields
\begin{eqnarray}\label{eq-Smoczyk-first}
 (1+\alpha)\delta(t) F(\zeta,t) \geq\Phi_{t_1}(t)-\bar u(\zeta,t) +\min_{\O_\t}\bar u(\cdot,t_1).
\end{eqnarray}
By \eqref{eq-q-C0-to-R}, after increasing $t_0$ we may assume
\begin{eqnarray*}
 \|\bar u(\cdot,t)-R\|_{C^0(\O_\t)} \leq\frac14\phi_-\delta_*, \qquad  t\geq t_0.
\end{eqnarray*}
Taking $t=t_1+\delta_*$ in \eqref{eq-Smoczyk-first} yields 
\begin{eqnarray*}
 (1+\alpha)\delta_* F(\zeta, t_1+\delta_*)  &\geq & \int_{t_1}^{t_1+\delta_*} \phi(s)ds- \bar u (\zeta, t_1+\delta_*)+ \min_{\O_\t} \bar u(\cdot, t_1)    \\&\geq &  \phi_- \delta_* - \frac {\phi_- \delta_*}{2},
\end{eqnarray*}as a result, 
\begin{eqnarray*}
 F(\zeta,t_1+\delta_*)\geq\frac{\phi_-}{2(1+\alpha)},  \qquad t_1\geq t_0.
\end{eqnarray*}
This bounds $H_k=F^{k/\alpha}$ away from zero for all sufficiently
large times. Strict convexity and compactness provide a positive minimum
on the remaining initial finite interval. This concludes the proof of \eqref{eq-Hk-positive-lower-bound}.
\end{proof}
\subsection{Proof of Theorem \ref*{thm1}}\ 
\medskip

The lower bound for $H_k$ makes the principal curvature radii estimate of Section \ref{sec4} uniform in time. We then apply the regularity argument from that section on intervals of fixed length.

\begin{prop}\label{prop-uniform-two-sided-curvature}
There are constants $0<\underline\k \leq\overline\k <\infty$,
depending only on $n,k,\alpha,\t$ and the initial datum, such that
\begin{eqnarray}\label{eq-uniform-two-sided-curvature}
 \underline\k \leq\k _i\leq\overline\k  \qquad\hbox{ on }M\times[0,\infty),\qquad \forall  1\leq i\leq n.
\end{eqnarray}
Consequently, the scalar equation of the support function is uniformly parabolic, with constants independent of time.
\end{prop}
\begin{proof}
Propositions \ref{H-k upper bdd prop} and \ref{prop-Hk-positive-lower-bound} say that  $$c_*\leq H_k\leq C_H.$$
The uniform estimate \eqref{uniform-radius} in
Lemma \ref{principal-radius-estimate} therefore bounds
$\lambda_{\max}(\tau)$ from above, and hence yields 
$\k _i\geq\underline\k >0$. If
$\k _n=\max_i\k _i$, the terms in $\s_k$ containing
$\k _n$ yield
\begin{eqnarray*}
 H_k\geq\frac{\binom{n-1}{k-1}}{\binom nk} \k _n\underline\k ^{k-1} =\frac{k}{n}\k _n\underline\k ^{k-1}.
\end{eqnarray*}
Thus one may take $\overline\k \coloneqq nC_H/(k\underline\k ^{k-1})$ to conclude the proof of \eqref{eq-uniform-two-sided-curvature}.

Since $Q$ is smooth and strictly increasing on the
positive cone $\Gamma_+$, thus the coefficient matrix
\begin{eqnarray*} a^{ij}\coloneqq \alpha\ell Q(\tau)^{-\alpha-1}Q^{ij}(\tau)
\end{eqnarray*}
has uniform positive lower and upper bounds. This proves the last assertion.
\end{proof}
\begin{thm}\label{thm-smooth-convergence}
Let $1\leq k\leq n$, $\alpha>0$ and $0<\t<\pi/2$. In the inverse Gauss map parametrization, the solution satisfies
\begin{eqnarray}\label{eq-smooth-convergence-cap}
 \S_t\to  z_\infty+\mathcal C_{R,\t}\qquad \hbox{ in } ~ C^\infty\quad\hbox{as }t\to+\infty,
\end{eqnarray}where $R$ is given by \eqref{eq-limit-radius}.
\end{thm}

\begin{proof}
Keep the centre $z_\infty$ fixed.
On $\O_\t$, we write $\bar u\coloneqq \bar u_{z_\infty}$; it satisfies the scalar flow \eqref{eq-q-time} with $z=z_\infty$.   
By Proposition \ref{prop-uniform-two-sided-curvature}, its linearization is uniformly elliptic and $\tau=\mathfrak R[\bar u]$ stays in a fixed compact subset of the positive cone. The operator $-Q^{-\alpha}$ is concave, since $Q$ is concave and $r\mapsto-r^{-\alpha}$ is increasing and concave. Moreover, \eqref{eq-q-C0-to-R} bounds $u=\ell\bar u$ in $C^0$, and $\bar\n ^2u=\tau-u\bar g$ then provides a uniform $C^2$ bound, using interpolation for the first derivatives.

We apply the regularity argument in the proof of Theorem \ref{unif est} on time intervals of fixed length. On $[T,T+2]$, we define  
\begin{eqnarray*}
   \wt  u\coloneqq\bar u_{z_\infty}-\Phi_T, 
\end{eqnarray*} where 
\begin{eqnarray*}
    \Phi_T(t)\coloneqq \int_T^t\phi(s) ds. 
\end{eqnarray*}
Since $\mathfrak R[1]=\bar g$, it follows from \eqref{eq-q-time} that 
\begin{eqnarray*}
\left\{
\begin{array}{llll}
\partial_t \wt u &=& -Q\left(\mathfrak   R[\wt u]+\Phi_T\bar g\right)^{-\alpha}    \quad & \hbox{ in } \quad  \O_\t\times [T,T+2],\\ \bar\n _\eta \wt u   &=& 0\quad  & \hbox{ on }  \quad \partial \O_\t \times [T,T+2]. 
\end{array} \right.
\end{eqnarray*}
The bounds for $\phi$ imply a uniform Lipschitz bound for $\Phi_T$ on this interval. Thus the boundary estimates for concave uniformly parabolic equations with homogeneous Neumann boundary condition, used in Theorem \ref{unif est}, apply with constants independent of $T$. They first yield a uniform $C^{2+\beta,1+\beta/2}$ bound for $\wt  u$ on $\O_\t\times[T+1,T+2]$, for some $\beta\in(0,1)$.

The integral defining $\phi$ in \eqref{phi-area pres} is a smooth functional of the positive radius tensor $\tau$. Indeed, in the inverse Gauss map parametrization, $dA_t=\det_{\bar g}(\tau) d\omega$, and its denominator is bounded away from zero by \eqref{eq-uniform-two-sided-curvature}.
The preceding estimate therefore provides a uniform $C^{\beta/2}$ bound for $\phi$ in time, and hence the same parabolic H\"older estimate for $\bar u$. Applying the oblique Schauder estimates and differentiating the equation, as in the proof of Theorem \ref{unif est}, now implies, for every integer $m\geq0$,
\begin{eqnarray}\label{eq-uniform-Cm}
 \sup_{t\geq1}\|\bar u(\cdot,t)\|_{C^m(\O_\t)}\leq C_m.
\end{eqnarray}
These estimates hold up to $\partial\O_\t$; a fixed initial time interval is covered by the smoothness of the solution.

Combining \eqref{eq-uniform-Cm} with the $C^0$ convergence \eqref{eq-q-C0-to-R}, interpolation yields $\bar u(\cdot,t)\to R$ in $C^\infty(\O_\t)$. Finally, the inverse Gauss map parametrization yields 
\begin{eqnarray*} X(\zeta,t)-z_\infty =\bar\n (\ell\bar u)+\ell\bar u \zeta \to  R(\zeta-\cos\t E_{n+1}) \qquad\hbox{in }C^\infty.\end{eqnarray*} This proves \eqref{eq-smooth-convergence-cap}.
\end{proof}
\medskip 

Finally, we conclude the paper by proving Theorem \ref{thm1}.
\begin{proof}[\textbf{Proof of Theorem \ref{thm1}}]
Proposition \ref{short time-existence} provides the short time existence and uniqueness of the flow \eqref{flow-H_k}, while Theorem \ref{unif est} extends the strictly convex solution for all time $t\geq 0$. The preserved quantity determines $R$ by \eqref{eq-limit-radius}, and Theorem \ref{thm-smooth-convergence} yields the smooth convergence to the spherical cap with the unique horizontal centre $z_\infty$. 
\end{proof}

\medskip 
\printbibliography 
\end{document}